\documentclass[a4paper]{article}

\usepackage{iftex}
\ifPDFTeX
\usepackage{lmodern}
\fi
\usepackage{geometry}
\usepackage{amsmath,amssymb,amsfonts,mathtools}
\usepackage{amsthm}
\usepackage{mathrsfs}

\usepackage{indentfirst}
\usepackage{array}
\usepackage{color}
\usepackage{cite}
\usepackage[expansion=false]{microtype}
\usepackage{enumitem}
\usepackage[colorlinks=true]{hyperref}
\usepackage{bookmark}
\bookmarksetup{depth=2,numbered}

\allowdisplaybreaks[1]
\numberwithin{equation}{section}

\theoremstyle{plain}
\newtheorem{theorem}{Theorem}[section]
\newtheorem{lemma}[theorem]{Lemma}
\newtheorem{proposition}[theorem]{Proposition}
\newtheorem{corollary}[theorem]{Corollary}
\theoremstyle{definition}

\theoremstyle{remark}
\newtheorem{remark}[theorem]{Remark}

\newcommand{\R}{\mathbb R}
\newcommand{\N}{\mathbb N}
\newcommand{\Lop}{\mathcal L}
\newcommand{\eps}{\varepsilon}
\newcommand{\tr}{\operatorname{tr}}
\newcommand{\supp}{\operatorname{supp}}
\newcommand{\HS}{\mathrm{HS}}
\newcommand{\ip}[2]{\langle #1,#2\rangle}
\newcommand{\dd}{\,d}
\newcommand{\Z}{\mathbb Z}
\newcommand{\E}{\mathbb E}
\newcommand{\Prob}{\mathbb P}
\newcommand{\D}{\mathcal D}
\newcommand{\J}{\mathcal J}
\newcommand{\HH}{\mathcal H}
\newcommand{\B}{\mathcal B}
\newcommand{\V}{\mathcal V}
\newcommand{\M}{\mathcal M}
\newcommand{\ind}{\mathbf 1}
\newcommand{\ii}{\mathrm i}
\newcommand{\tp}{\mathsf t}
\newcommand{\ang}[1]{\langle #1\rangle}
\newcommand{\calP}{\mathcal P}
\newcommand{\calR}{\mathcal R}
\newcommand{\calS}{\mathcal S}
\DeclareMathOperator{\diag}{diag}
\DeclareMathOperator{\rank}{rank}
\DeclareMathOperator{\sgn}{sgn}
\DeclareMathOperator{\Rea}{Re}
\DeclareMathOperator{\Ima}{Im}
\setlist[enumerate]{leftmargin=*,itemsep=3pt,topsep=5pt}
\setlist[enumerate,1]{label=\textup{(\roman*)}}
\begin{document}

\title{Sharp spectral multiplier thresholds on two-step stratified Lie groups}
\author{Zhipeng Yang}
\date{}
\maketitle

\AtEndDocument{%
\par
\bigskip
\bigskip
\noindent
\begin{minipage}{\textwidth}
\noindent
\textbf{Zhipeng Yang:}\\[0.2em]
\textsc{Department of Mathematics, Yunnan Normal University, 650500 Kunming, China}\\
\textsc{Yunnan Key Laboratory of Modern Analytical Mathematics and Applications, 650500 Kunming, China}\\[0.3em]
\textit{E-mail address}: \texttt{yangzhipeng326@163.com}%
\end{minipage}
}

\begin{abstract}
On a fixed two-step stratified Lie group of topological dimension $d$, we construct a three-parameter family of horizontal metrics whose sharp spectral multiplier order exceeds $d/2$.
The range of this order consists of a nondegenerate closed interval and an isolated point.
Every level set is dense, so the order is nowhere continuous even though it is maximal almost everywhere.
Outside rational directions it is determined by the uniform Diophantine exponent of a linear form in two variables.
At each order in the interval except its left endpoint, the weak type $(1,1)$ and compactly supported $L^1$ estimates both hold on one dense set and both fail on another with the same uniform exponent.
On every two-step stratified Lie group, the thresholds for these estimates coincide with the simultaneous $L^p$ threshold, $1<p<\infty$, and are given by time averages of localized wave kernels. For the family constructed here we reduce the estimation of these averages to counting lattice points in thin slabs.

\par

\end{abstract}

\section{Introduction}

In the spectral multiplier theorem of M\"uller and Stein \cite{MS1994} for the Heisenberg groups $\mathbb H_\nu$ the order of differentiability required of the multiplier is the same as for radial Fourier multipliers on $\R^{2 \nu + 1}$. Their theorem applies to every operator of the form
\[
 -\sum_{j = 1}^\nu a_j(X_j^2 + Y_j^2), \qquad a_j > 0,
\]
where $X_j, Y_j$ are the usual left-invariant vector fields with $[X_j, Y_k] = \delta_{jk} U$ and $U$ generates the centre. In the orthonormal frame $\sqrt{a_j} X_j, \sqrt{a_j} Y_j$ the matrix of the bracket relative to $U$ has singular values $a_1, \dots, a_\nu$, each counted twice. An orthogonal change of frame preserves these values and a change of central generator rescales them by a common factor. Thus a graded automorphism can reduce the operator to the standard sub-Laplacian only if $a_1 = \dots = a_\nu$.

In this paper we show that the analogue of the above multiplier theorem fails on certain two-step groups. By varying the metric on just three horizontal planes of a single group of dimension $d$, we obtain a whole interval of sharp orders strictly above $d/2$. We determine these orders explicitly. The endpoint estimates may hold for one sub-Laplacian and fail for another with the same sharp order.

Let $G$ be a connected and simply connected Lie group. Suppose that as a real vector space its Lie algebra $\mathfrak g$ is the direct sum of $\mathfrak g_1$ and $\mathfrak g_2$, where
\[
 [\mathfrak g_1, \mathfrak g_1] = \mathfrak g_2 \ne \{0\}, \quad [\mathfrak g, \mathfrak g_2] = \{0\}.
\]
In exponential coordinates $(x, z) \in \mathfrak g_1 \times \mathfrak g_2$ the dilations on $G$ are given by $\delta_r(x, z) = (rx, r^2z)$ and we can take $dx\dd z$ as Haar measure. We let $n = \dim \mathfrak g_1$, $m = \dim \mathfrak g_2$, so that $d = n + m$, $Q = n + 2m$ are the topological and homogeneous dimensions, respectively. Given a horizontal metric, i.e., a scalar product on $\mathfrak g_1$, we form the (homogeneous) sub-Laplacian
\[
 \Lop = -\sum_{j = 1}^n X_j^2
\]
where the $X_j$ are the left-invariant vector fields associated to an orthonormal basis of $\mathfrak g_1$. For a bounded Borel function $F$ on $\R$ we define $F(\Lop)$ by the spectral theorem for the nonnegative self-adjoint operator $\Lop$ on $L^2(G)$. We denote the convolution kernel by $K_F$, so that $F(\Lop) f = f*K_F$. Since the $L^p$ operator norms of $F(a \Lop)$ do not depend on $a > 0$, we impose a dilation-invariant condition on $F$. For $s \ge 0$ we use the localized Sobolev norms
\[
 N_s(F) = \sup_{a \ge 0} \|\eta F(a\,\cdot)\|_{H^s(\R)}, \qquad
 \mathscr B_s(F) = \sup_{a \ge 0} \|\mathscr J^s[\eta F(a\,\cdot)]\|_\infty ,
\]
where $\eta$ is a fixed real-valued, nontrivial $C^\infty$ function with compact support in $(0, \infty)$, $\mathscr J = (1 - \partial_E^2)^{1/2}$ and $\|f\|_{H^s(\R)} = \|\mathscr J^s f\|_2$. We allow either norm to be infinite. Functions given on $(0, \infty)$ are extended by zero. Concerning the choice of $\eta$ and the value of $F$ at the origin see Section \ref{Sub2.1}.

By the sharp order $s_* = s_*(\Lop)$ we mean the infimum of the $s \ge 0$ for which one has the weak type $(1, 1)$ inequality
\begin{equation}\label{eq1.1}
 \|F(\Lop)\|_{L^1 \to L^{1, \infty}} \le C_s N_s(F)
\end{equation}
for all bounded Borel functions $F$. Following Martini and M\"uller \cite{MMdim}, we also consider the inequalities
\begin{equation}\label{eq1.2}
 \sup_{a > 0} \|F(a \Lop)\|_{L^1 \to L^1} \le C_s \|F\|_{H^s},
 \qquad \supp F \subset [-1, 1],
\end{equation}
and
\begin{equation}\label{eq1.3}
 \|F(\Lop)\|_{L^p \to L^p} \le C_{p, s} \mathscr B_s(F),
 \qquad 1 < p < \infty .
\end{equation}
We denote by $\varsigma_+$ the infimum of the $s \ge 0$ for which \eqref{eq1.2} holds for all bounded Borel functions $F$ with the indicated support. Similarly $\varsigma_-$ is the infimum of the $s \ge 0$ for which \eqref{eq1.3} holds for all bounded Borel functions $F$ and all $1 < p < \infty$. Here $s$ is to be independent of $p$, although the constant in \eqref{eq1.3} may depend on $p$. By \cite[Theorem 3]{MMdim} one has for every two-step stratified group
\begin{equation}\label{eq1.4}
 \frac d2 \le \varsigma_- \le s_* \le \varsigma_+ < \frac Q2 .
\end{equation}

In Euclidean space the smoothness condition in \eqref{eq1.1} goes back to H\"ormander's annular $L^2$ condition \cite[Theorem 2.5]{Hormander1960}. For the Sobolev formulation and sharpness of $d/2$ see \cite[Theorem 1]{MMdim}. On stratified groups of any step Christ \cite{Christ} and Mauceri and Meda \cite{MauMeda} proved \eqref{eq1.1} for $s > Q/2$, and Martini, M\"uller and Nicolussi Golo \cite{MMNG} proved the necessary condition $s \ge d/2$.

Independently of the work of M\"uller and Stein mentioned above, Hebisch \cite{Hebisch} obtained \eqref{eq1.1} for $s > d/2$ on groups of Heisenberg type. The question whether $s > d/2$ suffices for \eqref{eq1.1} on all two-step stratified groups has been raised in \cite{MMfree,Martini,MMlow}. An affirmative answer was given for the free two-step group on three generators in \cite{MMfree} and for certain sub-Laplacians on Heisenberg-Reiter groups in \cite{Martini}. Martini and M\"uller \cite{MMlow} proved \eqref{eq1.1} as well as the kernel estimate leading to \eqref{eq1.2} for $s > d/2$ whenever $m \le 2$ or $d \le 7$. For M\'etivier groups \eqref{eq1.1} for $s > d/2$ follows from their estimates for the wave equation \cite{MMwave}. Our Theorem \ref{Thm1.2} gives a negative answer in general.

Before describing our counterexample we show that the three indices in \eqref{eq1.4} coincide on every two-step stratified group. We shall express their common value in terms of time averages of the localized wave kernel.

We recall that on a compact Riemannian manifold the results of Seeger, Sogge and Stein \cite{SSS1991} on Fourier integral operators give $L^p$ estimates for the wave operator at fixed time. Wang, Yang and Zhang \cite{WYZ} obtained sharp estimates of this kind on the free two-step group $N_{3,2}$. For an application of space-time estimates for the wave equation to spectral cluster multipliers on compact surfaces with periodic geodesic flow we refer to Mockenhaupt, Seeger and Sogge \cite{MSS1993}.

In our case we integrate the convolution kernel of $\chi(\Lop) e^{\ii Tt \sqrt{\Lop}}$ against a function $h$ of $t$, $1 < t < 2$, and ask how large the $L^1(G)$ norm of the integral can be if $\|h\|_2 = 1$. The supremum over $h$ is taken after integration in the space variables. Thus we must use the same $h$ at every point of $G$.

More precisely, let $0 \le \chi \in C_c^\infty((0, \infty))$, $\chi \not \equiv 0$. For $T \ge 2$ and $h \in L^2(1, 2)$ put
\begin{equation}\label{eq1.5}
\begin{split}
 F^\chi_{T, h}(E) &= \chi(E) \int_1^2 h(t) e^{\ii Tt \sqrt E} \dd t, \qquad E > 0, \\
 K^\chi_{T, h} &= K_{F^\chi_{T, h}}, \qquad
 A_\chi(T) = \sup_{\|h\|_2 = 1} \|K^\chi_{T, h}\|_1 .
\end{split}
\end{equation}
Thus $A_\chi(T)$ is the norm of the operator $h \mapsto K^\chi_{T, h}$ from $L^2(1, 2)$ to $L^1(G)$. Its rate of growth as $T \to \infty$ determines the common value of the three indices.

\begin{theorem}\label{Thm1.1}
Let $\Lop$ be any homogeneous sub-Laplacian on a two-step stratified group. Then
\begin{equation}\label{eq1.6}
 \varsigma_- = s_* = \varsigma_+ =
 \frac 1 2 + \limsup_{T \to \infty} \frac{\log A_\chi(T)}{\log T}.
\end{equation}
Moreover, given $0 \le s < s_*$ there is a bounded real-valued $F \in C^\infty(\R)$ with $N_s(F) + \mathscr B_s(F) < \infty$ such that $F(\Lop)$ is not of weak type $(1, 1)$ and is unbounded on $L^p(G)$ for every $p \in (1, \infty)$ for which
\begin{equation}\label{eq1.7}
 s + Q \min \Big\{\frac 1 p, 1 - \frac 1 p \Big\} < s_* .
\end{equation}
\end{theorem}

To describe our example take $\nu = 3$ in the Heisenberg group considered above and relabel the six vector fields as $Y_1, \ldots, Y_6$ so that $[Y_{2j}, Y_{2j-1}] = U$ for $1 \le j \le 3$. We adjoin $n - 6$ vector fields $X_i$ commuting with the $Y_j$, in such a way that $U$ belongs also to the span of the $[X_i, X_j]$ (see Section \ref{Sec3}). We are going to vary only the Heisenberg part of the operator and put
\[
 \Lop_A = -\sum_{i = 1}^{n - 6} X_i^2 - \sum_{j = 1}^3 A_j(Y_{2 j - 1}^2 + Y_{2 j}^2), \quad
 A \in (0, \infty)^3, \qquad s_*(A) = s_*(\Lop_A).
\]
In other words, in the orthogonal basis consisting of the $X_i$ and the $Y_j$ we give the $X_i$ length one and the two vectors $Y_{2j - 1}, Y_{2j}$ squared length $1/A_j$.

Recall that on the three-dimensional Heisenberg group the part of the joint spectrum of $-(Y_{2j - 1}^2 + Y_{2j}^2)$ and $-\ii U$ off the axis $\tau = 0$ is given by the rays
\[
 \big((2 l + 1) |\tau|, \tau \big), \qquad l = 0, 1, 2, \dots, \quad \tau \ne 0
\]
(cf.\ M\"uller, Ricci and Stein \cite{MRS1995}). As there is just one $U$ for all three pairs we have to add the first coordinates, with weights $A_j$, at a common value of $\tau$. This gives the numbers
\[
 |\tau| A \cdot k', \qquad k' = (k_1, k_2, k_3), \quad k_j = 1, 3, 5, \dots .
\]
Consider, for example, the triples with $R \le k_j \le 2R$. For $A = (1, 1, 1)$ there are only $O(R)$ distinct sums $A \cdot k'$, whereas for $A_1, A_2, A_3$ linearly independent over $\mathbb Q$ their number is comparable to $R^3$. In estimating the wave kernel we have to determine how many of these sums can be chosen at mutual distances of at least $R^{-9/4}$. This leads us to consider differences $v$ of two triples of odd integers, including the difference zero. For real $R \ge 1$ put
\begin{equation}\label{eq1.8}
\begin{split}
 R_A(R) &= \#\{v \in (2 \Z)^3: |v| \le R,\ |A \cdot v| \le R^{-9/4}\}, \\
 \calP_A(R) &= \frac{R^3}{R_A(R)}, \qquad
 \jmath(A) = \limsup_{R \to \infty} \log_R \calP_A(R).
\end{split}
\end{equation}
Section \ref{Sec3} shows that any maximal separated set of these sums has size comparable to $\calP_A(R)$.

Write $A = A_1(1, x, y)$. We say that $A$ has rational direction if both $x$ and $y$ are rational. We shall need the uniform exponent $\widehat \omega(x, y)$, i.e., the supremum of the $\omega > 0$ for which the inequalities
\[
 0 < |q| \le X, \qquad |p + xq_1 + yq_2| \le X^{-\omega}
\]
have a solution $p \in \Z$, $q = (q_1, q_2) \in \Z^2$ for every sufficiently large $X$. By the pigeonhole principle $\widehat \omega(x, y) \ge 2$. Clearly $\widehat \omega(x, y) = \infty$ if $1, x, y$ are linearly dependent over $\mathbb Q$. We use the convention $1/\infty = 0$.

\begin{theorem}\label{Thm1.2}
There exist a two-step stratified group $G$ and a basis of its Lie algebra in which the structure constants are integers and the horizontal basis vectors are $X_1, \dots, X_{n - 6}, Y_1, \dots, Y_6$ as above. For the corresponding family of operators $\Lop_A$ there is a constant $C_3 > d/2$ such that for every $A = A_1(1, x, y) \in (0, \infty)^3$ we have
\begin{equation}\label{eq1.9}
 s_*(A) = C_3 + \frac{\jmath(A)}{52}, \qquad
 \jmath(A) =
 \begin{cases}
  1,& x, y \in \mathbb Q, \\
  2 + \min \big\{1, \frac 9 {4 \widehat \omega(x, y)} \big\},&\text{otherwise}.
 \end{cases}
\end{equation}
The range of $\jmath$ is $\{1\} \cup [2, 3]$. Each of these values is assumed on a dense subset of $(0, \infty)^3$ and $\jmath(A) = 3$ for almost every $A$.
\end{theorem}

Both $A = (1, 1, 1)$ and $A = (1, 1, \sqrt2)$ give $\widehat \omega(x, y) = \infty$. In the first case we get the isolated value $C_3 + 1/52$ and in the second the left endpoint $C_3 + 2/52$ of the interval. The entire range of $s_*$ is attained on every nonempty open subset of $(0, \infty)^3$. In particular $s_*$ is nowhere continuous. For the value of $C_3$ see \eqref{eq3.5} and for the dimensions of the level sets see Remark \ref{Rem7.3}.

There is also a consequence for the multiplier problem with $p$ fixed. Martini, M\"uller and Nicolussi Golo \cite{MMNG} showed that a necessary condition for \eqref{eq1.3} is $s \ge d |1/p - 1/2|$ and asked whether the strict inequality suffices. For positive results in certain ranges of $p$ on groups of Heisenberg type and on M\'etivier groups see Niedorf \cite{NiedorfH,NiedorfM}, and for some groups with degenerate commutator forms see also \cite[Theorem 1.1]{Niedorf2026}.

Now fix $A$ and choose $d/2 < s < s_*(A)$. Then $s > d |1/p - 1/2|$ for every $1 < p < \infty$. The left hand side of \eqref{eq1.7} tends to $s$ as $p$ tends to one or to infinity. Hence \eqref{eq1.3} fails for $p$ sufficiently close to one or sufficiently large. In fact the functions $G_{N_i}$ used in the proof of Theorem \ref{Thm1.1} in Section \ref{Sub2.5} are smooth and supported in a fixed compact subinterval of $(0, \infty)$, and for these $p$ we have
\[
 \sup_i \mathscr B_s(G_{N_i}) < \infty, \qquad
 \lim_{i \to \infty} \|G_{N_i}(\Lop_A)\|_{L^p \to L^p} = \infty .
\]

In view of \eqref{eq1.6} it is natural to ask whether \eqref{eq1.1} or \eqref{eq1.2} holds at $s = s_*$. For the operators of Theorem \ref{Thm1.2} the answer can vary even among parameters with the same sharp order $s_*(A)$ and the same uniform exponent $\widehat \omega(x, y)$. For either estimate to hold, the suprema of $\calP_A(R)/R^{\jmath(A)}$ over successive dyadic intervals must be summable.

\begin{theorem}\label{Thm1.3}
Let $\Lop_A$ be as in Theorem \ref{Thm1.2} and let $s = s_*(A)$.
\begin{enumerate}
\item If $\jmath(A) = 1$ or $\jmath(A) = 2$, then \eqref{eq1.1} and \eqref{eq1.2} both fail.
\item A necessary condition for either \eqref{eq1.1} or \eqref{eq1.2} to hold is that
\begin{equation}\label{eq1.10}
 \sum_{l \ge 1}\ \sup_{2^l \le R < 2^{l + 1}}
 \frac{R^{3 - \jmath(A)}}{R_A(R)} < \infty .
\end{equation}
\item Given $2 < j \le 3$ there are two dense subsets of $(0, \infty)^3$ on each of which
\[
 \jmath(A) = j, \qquad \widehat \omega(x, y) = \frac 9 {4(j - 2)}
\]
and the coordinates of $A$ are linearly independent over $\mathbb Q$. On the first set both estimates fail and on the second both hold.
\end{enumerate}
\end{theorem}

Since both sets in (iii) are dense, pairs of parameters with different endpoint behaviour can be taken arbitrarily close to one another. In particular, taking $j = 3$ we see that even at the largest order $C_3 + 3/52$ both alternatives occur with $\widehat \omega(x, y) = 9/4$. On a dense $G_\delta$ set of full measure we have $R_A(2^l) = 1$ for infinitely many $l$ by Remark \ref{Rem7.3}. For such $A$ we get $\jmath(A) = 3$ from \eqref{eq1.8}, and both estimates fail since the series in \eqref{eq1.10} diverges.

The proof of Theorem \ref{Thm1.1} in Section \ref{Sec2} begins with a square function characterization of \eqref{eq1.2} involving kernels of localized imaginary powers of $\Lop$ (Theorem \ref{Thm2.4}). We expand a localized multiplier in a Fourier series in $\log E$, so that $E \mapsto aE$ amounts to a translation by $\log a$ in the argument of the Fourier series. We can thus average over the translations in one direction of the proof. In the other direction we use random signs. A comparison of the square functions for dyadic blocks of frequencies with the averages in \eqref{eq1.5} gives the formula for $\varsigma_+$ (see Proposition \ref{Prop2.6}). The proof that $\varsigma_- \ge \varsigma_+$ requires a little more care with the choice of signs, since we have to estimate an $L^\infty$ Sobolev norm of the multiplier. For this purpose we use the familiar fact that a trigonometric polynomial of degree $N$, with randomly chosen signs attached to its Fourier coefficients, has expected sup norm at most a constant times $\sqrt{\log(2N)}$ times its $L^2$ norm. The logarithmic loss is immaterial here since we can take $s$ strictly less than $\varsigma_+$. The multiplier in Theorem \ref{Thm1.1} is then obtained by adding suitably dilated copies of the real-valued multipliers $G_{N_i}$.

It is convenient to describe the group in Theorem \ref{Thm1.2} by specifying the linear map
\begin{equation}\label{eq1.11}
 \J \colon \mathfrak g_2^* \longrightarrow \mathfrak{so}(\mathfrak g_1), \quad
 \mu \mapsto J_\mu, \qquad \ip{J_\mu x}{y} = \mu([x, y]).
\end{equation}
For example, the part of $J_\mu$ corresponding to the six vector fields $Y_j$ is, in orthonormal coordinates, the direct sum of the three matrices
\[
 A_j \tau\begin{pmatrix} 0&1\\-1&0\end{pmatrix}, \qquad j = 1, 2, 3,
\]
where $\tau = \mu(U)$ is the last coordinate of $\mu$ in Section \ref{Sec3}. Notice that the ranks of the matrices $J_\mu$ do not depend on the choice of $A$. Indeed, for any two metrics we get congruent matrices. The frequencies of $J_\mu$ enter in the expression for the Fourier transform of the heat kernel in the central variables, with a factor for each two-dimensional plane of nonzero frequency and the Euclidean heat kernel on $\ker J_\mu$, cf.\ \eqref{eq2.3} and Gaveau \cite[\S4.3(b), p. 125]{Gaveau1977} for the free two-step group.

In our example two of the blocks of $J_\mu$ occur with large multiplicities. It is the small frequencies of these blocks which force a localization to a thin region in $\mathfrak g_2^*$ and determine how close two of the sums $A \cdot k'$ must be for the associated regions in space to overlap. For $T = R^{26}$ the relevant separation is $R^{-9/4}$. In proving the upper bound in Theorem \ref{Thm3.1} we have to estimate the volume of the union of these regions (Section \ref{Sec4}). At this point we have three simultaneous restrictions on the central coordinates. Two of these involve the same sum $A \cdot k'$. By treating the three coordinates simultaneously we count the separated values of $A \cdot k'$ only once. An application of the Cauchy-Schwarz inequality then gives the factor $\sqrt{\calP_A(R)}$ in the $L^1$ estimate. In view of \eqref{eq1.6} this accounts for the coefficient $1/52$ in \eqref{eq1.9}, as
\[
 \frac{\log \sqrt{\calP_A(R)}}{\log T}
 = \frac1{52} \frac{\log \calP_A(R)}{\log R}.
\]

In the proof of the lower bound in Section \ref{Sec5} we can separate much closer levels by integrating by parts in the time variable. For suitably chosen radii $R$ and irrational directions this leaves us with oscillatory sums over lattice points on lines. We use curvature to estimate fourth moments of these sums. In rational directions we also have to deal with sums over a two-dimensional lattice, for which we use Poisson summation. An application of Parseval's identity and a choice of random signs enable us to use just one function $h$ in \eqref{eq1.5}. At the selected radii the lower bound so obtained agrees with the upper bound up to a factor $T^\eps$, for any $\eps > 0$. In Section \ref{Sec6} we use successive minima to show that the restriction on $R$ does not affect the limsup in \eqref{eq1.8} and to evaluate it in terms of $\widehat \omega(x, y)$.

Finally, the proof of the lower bound gives the requisite $L^1$ mass in regions where the homogeneous quasi-norm of $(x, z)$ is of order $T$ and the length of the projection of $x$ onto the span of $Y_1, \dots, Y_6$ is of order $T^{1/26}$. The ratio of this length to the homogeneous quasi-norm is invariant under group dilations. Thus for sufficiently widely separated times the regions remain disjoint even if we dilate each one separately. We use this observation in Section \ref{Sec7} to prove \eqref{eq1.10}. To obtain the two dense sets in Theorem \ref{Thm1.3}(iii) we prescribe the growth of the vectors in a sequence of integral bases. In one case we keep the growth exponent constant and in the other we let it decrease sufficiently slowly to the same limit.

\section{The wave kernel formula}\label{Sec2}

\subsection{Heat kernels and localized imaginary powers}\label{Sub2.1}

We begin with a few facts about the functional calculus. In exponential coordinates we have
\[
(x, z)(y, w) = (x + y, z + w + \frac{[x, y]}{2}), \qquad dg = dx\dd z .
\]
Our convention for the Fourier transform on $\R^l$ is $\widehat f(\xi) = \int e^{-\ii x \cdot \xi} f(x) \dd x$. Thus a factor $(2 \pi)^{-l}$ occurs in the inversion formula.
We denote by $f^\mu$ the Fourier transform in $z$ alone and use the following notation for skew-symmetric matrices.
\[
\ip{B}{C}_\wedge = \frac 1 2 \tr(B^\tp C), \qquad
\|B\|_{\HS}^2 = \tr(B^\tp B).
\]
Since $[\mathfrak g_1, \mathfrak g_1] = \mathfrak g_2$, the map $\J$ in \eqref{eq1.11} is one-to-one,
so that we may choose coordinates on $\mathfrak g_2^*$ for which
\begin{equation}\label{eq2.1}
|\mu|^2 = \ip{J_\mu}{J_\mu}_\wedge
 = \frac 1 2 \|J_\mu\|_{\HS}^2 .
\end{equation}
Thus the length of a vector in $\mathfrak g_2^*$ is $\tfrac 1 {\sqrt2}$ times its length in \cite{MMdim}, where the full Hilbert-Schmidt norm is used.
We use the dual coordinates on $\mathfrak g_2$. For the group constructed in Section \ref{Sec3} we shall keep the original coordinates throughout.

We use the homogeneous quasi-norm $r(g) = (|x|^4 + |z|^2)^{1/4}$. It is unchanged by inversion, and $r(gh) \lesssim r(g) + r(h)$ follows from the formula for the product.
By homogeneity the measure of a ball of radius $r$ is $c r^Q$.
We shall write $\ang{u} = (1 + |u|^2)^{1/2}$. By rapid decay in $N$ we mean a bound of the form $O_D(N^{-D})$ for each $D > 0$.

We denote by $\Lop$ the nonnegative self-adjoint operator associated with the closure of the quadratic form $\sum_j \|X_j f\|_2^2$ on $C_c^\infty(G)$.
If $V_a f = a^{Q/2} f \circ \delta_a$, then $V_a^{-1} \Lop V_a = a^2 \Lop$. Conjugating the spectral multiplier by the same unitary operator and changing variables in the convolution we get
\begin{equation}\label{eq2.2}
K_{F(a\,\cdot)} = \D_a K_F, \qquad
\D_a K = a^{-Q/2} K \circ \delta_{\frac 1 {\sqrt a}}, \qquad a > 0 .
\end{equation}
The spectrum contains a positive point and, being closed and invariant under dilations, equals $[0, \infty)$. Moreover, if $\Lop f = 0$, the vanishing of the form implies that each $X_j$ annihilates $f$ in the sense of distributions. The same is then true of their commutators. Together these fields span every tangent space, so $f$ is constant and hence zero in $L^2(G)$.
We next show that the spectral projection of a Borel null set $S \subset (0, \infty)$ vanishes. Let $\mu_f$ be the spectral measure of $f \in L^2(G)$. Each positive energy is carried into the null set by a set of dilation parameters of measure zero. Hence by Fubini's theorem
\[
\int_1^2 \|\ind_S(\Lop) V_a f\|_2^2\,\frac{da}{a}
 = \int_{[0, \infty)} \int_1^2\ind_S(a^2 E)\,\frac{da}{a} \dd \mu_f(E) = 0 .
\]
By strong continuity the integrand on the left vanishes everywhere, in particular at $a = 1$. Thus the operator is unchanged if we alter the multiplier on a null set. The term $a = 0$ in $N_s$ and $\mathscr B_s$ can be dropped on choosing $F(0) = 0$.

Given $\varphi \in C_c^\infty((0, \infty))$, we cover its support by finitely many dilates of an interval where $\eta$ does not vanish. To compare the localized Sobolev norms we split $\varphi$ by a smooth partition of unity on this cover and divide each piece by the corresponding dilate of $\eta$, obtaining
$\varphi(E) = \sum_j q_j(E) \eta(c_j E)$, with $c_j > 0$ and $q_j \in C_c^\infty((0, \infty))$.
The boundedness of fixed dilations and smooth cutoffs on $H^s$ gives $\sup_{a \ge 0} \|\varphi F(a\,\cdot)\|_{H^s} \lesssim N_s(F)$. For $\varphi \ne 0$ the reverse estimate follows on interchanging the cutoffs.

Write $b_j = b_j(\mu)$, $1 \le j \le \lfloor \tfrac n 2\rfloor$, for the frequencies of $J_\mu$, arranged in nonincreasing order and counted with multiplicities, zeros included.
Thus $A_\mu = \ii J_\mu$ has eigenvalues $\pm b_j$ and an extra zero if $n$ is odd.

\begin{lemma}\label{Lem2.1}
For $\Rea \zeta > 0$ the convolution kernel $p_\zeta$ of $e^{-\zeta \Lop}$ satisfies
\begin{align}
p_\zeta^\mu(x) &= (4 \pi)^{-n/2} a_\zeta(\mu)
\exp \Bigl(-\frac{x^\tp C_\zeta(\mu) x}{4}\Bigr),\label{eq2.3}\\
D_\zeta &= \frac{\sinh(\zeta A_\mu)}{A_\mu}, \qquad
C_\zeta = \cosh(\zeta A_\mu) D_\zeta^{-1}, \nonumber\\
a_\zeta &= \zeta^{-\frac{n\bmod 2}{2}}
\prod_{j = 1}^{\lfloor \frac n 2\rfloor} \frac{b_j}{\sinh(\zeta b_j)} .
\nonumber
\end{align}
We always take the square root positive on the positive axis and define the quotients at zero by continuity.
Thus $D_\zeta = \zeta I$ and $C_\zeta = \zeta^{-1} I$ on the null space of $A_\mu$, and each plane of frequency zero contributes $\tfrac 1 {\zeta}$ to the product.
For real $t > 0$ we have $p_t = \D_t p_1$, where $p_1$ belongs to the Schwartz class.
We shall use the notation $\HH_p(\mu, x) = p_{1 - \ii p}^\mu(x)$. If $F \in C_c^\infty(\R)$, then
\begin{equation}\label{eq2.4}
K_F(x, z) = (2 \pi)^{-m - 1} \iint
\widehat{e^{(\cdot)} F}(p) \rho(\mu) e^{\ii \mu(z)}\HH_p(\mu, x) \dd \mu \dd p ,
\end{equation}
where $\rho \in C_c^\infty(\mathfrak g_2^*)$ is equal to one on $|\mu| \le \sup_{\supp F} |E|$.
\end{lemma}

\begin{proof}
For real $t > 0$, \eqref{eq2.3} is the Mehler formula of Martini and M\"uller \cite[Proposition 4]{MMdim} in coordinates adapted to the invariant planes of $J_\mu$.
To pass to complex time notice that on a plane of frequency $b > 0$ the real part of $C_\zeta$ is given by $\tfrac{b \sinh(2b\Rea \zeta)}{2 |\sinh(b \zeta)|^2} > 0$. At $b = 0$ we get $\Rea \big(\tfrac 1 {\zeta} \big) > 0$ by passage to the limit.
Pairing with smooth functions of compact support, we can thus extend \eqref{eq2.3} to the right half-plane by analytic continuation.

We give the details of the Schwartz estimate at time one. The functions $z \coth z$ and $\log \bigl(\tfrac{\sinh z}{z}\bigr)$, with the logarithm taken to be zero at the origin, are holomorphic and grow at most polynomially in a neighbourhood of the strip $|\Ima z| \le 1$.
To apply these bounds to $A_\mu$ and its derivatives in $\mu$ we use Cauchy's formula on the boundary of the rectangle $|\Ima z| \le 1,\ |\Rea z| \le \|A_\mu\| + 1$. At every point of this contour the norm of the resolvent is at most one, by the distance to the spectrum. One may use the same rectangle in a neighbourhood of the given matrix. Each differentiation then inserts a constant matrix and an extra resolvent, so the growth is still at most polynomial.
By $\sum_j b_j^2 = |\mu|^2$, at least one frequency is comparable to the length of the covector, so $a_1 = \exp \bigl[-\tfrac 1 2 \tr \log \bigl(\tfrac{\sinh A_\mu}{A_\mu}\bigr)\bigr]$ decreases exponentially, as do its derivatives by the bounds just obtained. In view of $C_1 \ge I$ the Gaussian takes care of the powers of the horizontal variable. This proves the assertion at time one, and dilation follows from \eqref{eq2.2}.

For the cutoff in \eqref{eq2.4} we need a lower bound for the spectrum at each central frequency. After Fourier transformation in the second layer the group law gives for $e^{-t \Lop}$ the family
\[
T_t^\mu u(x) = \int_{\mathfrak g_1} e^{-\frac{\ii \ip{J_\mu x}{y}}{2}} u(x - y) p_t^\mu(y) \dd y .
\]
The convolution identity for heat kernels and Hermitian symmetry give a self-adjoint semigroup, and on taking absolute values and applying Young's inequality we obtain
$\|T_t^\mu\|_{2 \to 2} \le \|p_t^\mu\|_1 = \prod_j \cosh(tb_j)^{-1}$,
where we have evaluated the Gaussian integral in \eqref{eq2.3}.
As $t \downarrow 0$ the Gaussians concentrate at the origin with mass tending to one, so the strong continuity of twisted translations gives $T_t^\mu u \to u$ in $L^2$.
We can now write $T_t^\mu = e^{-t \Lop^\mu}$. To estimate the bottom of the spectrum we take logarithms in the norm bound, divide by $t$ and let $t \to \infty$. By the spectral theorem this yields
\begin{equation}\label{eq2.5}
\sigma(\Lop^\mu) \subseteq [\textstyle \sum_j b_j, \infty) \subseteq [|\mu|, \infty).
\end{equation}
For polynomials $F$ in $e^{-E}$ the semigroup identity gives $(F(\Lop) f)^\mu = F(\Lop^\mu) f^\mu$ almost everywhere. The formula extends to bounded Borel functions $F$ by dominated convergence in $L^2(dx\dd \mu)$ and the monotone class theorem.

For each $\mu$ the Gaussian bound shows that \eqref{eq2.3} is holomorphic on $\Rea \zeta > 0$ with values in $L^2(\mathfrak g_1)$.
We may therefore extend the identity $p_t^\mu = T^\mu_{t - \frac 1 2} p_{\frac 1 2}^\mu$ to $\Rea \zeta > \tfrac 1 2$. In particular $p_{1 - \ii p}^\mu = e^{\ii p \Lop^\mu} p_1^\mu$.
This argument applies to any collection of invariant planes, including planes of frequency zero.

To prove the kernel identity let $F$ be bounded, Borel and of compact support and put $F^\flat(E) = e^E F(E)$.
For any test function $f$ we have $F^\flat(\Lop)(f*p_1) = f*(F^\flat(\Lop) p_1)$, as $F^\flat(\Lop)$ commutes with the left translations occurring in the convolution integral.
We get in particular $K_F = F^\flat(\Lop) p_1$ and by partial Fourier transformation $K_F^\mu = F^\flat(\Lop^\mu) p_1^\mu$. Inserting the cutoff makes no difference, since the last expression vanishes off the stated ball by \eqref{eq2.5}.
For smooth $F$, Fourier inversion in $E$ followed by inversion in the central variables gives \eqref{eq2.4}, with absolute convergence in view of $|\sinh((1 - \ii p) b_j)| \ge \sinh b_j$ and the rapid decay of $\widehat{F^\flat}$.
\end{proof}

In restricting the central frequencies of the wave kernel to a set $S$ we shall average over dilations, so the bound will involve the measure of $S^+ = \{a \mu:\mu \in S,\ \frac 1 2 \le a \le 2\}$.
The measurability of $S$ and $S^+$ will be understood, and is automatic in our applications where $S$ is compact.

\begin{lemma}\label{Lem2.2}
If $F$ is bounded and supported in a fixed compact interval, then $\|K_F\|_2 + \|K_F\|_\infty \lesssim \|F\|_\infty$.
For the wave kernels of \eqref{eq1.5} we have in addition
\begin{equation}\label{eq2.6}
\|K^\chi_{T, h}\|_2^2 \lesssim T^{-1} \|h\|_2^2, \qquad
\int_S \|(K^\chi_{T, h})^\mu\|_{L^2(\mathfrak g_1)}^2 \dd \mu
 \lesssim |S^+|\,T^{-1} \|h\|_2^2 .
\end{equation}
The second estimate holds for any fixed choice of linear coordinates on $\mathfrak g_2^*$.
\end{lemma}

\begin{proof}
The $L^2$ estimate follows from $K_F = F^\flat(\Lop) p_1$. Applying it to $F^\flat$ and using the Cauchy-Schwarz inequality in $K_F = K_{F^\flat}*p_1$ gives the supremum bound.
For the proof of \eqref{eq2.6} we use the corresponding formula after Fourier transformation in the centre. Thus for almost all $\mu$ we have $\|K_F^\mu\|_2^2 = \int |F(E)|^2 \dd \nu_\mu(E)$, where $\nu_\mu$ is obtained by multiplying the spectral measure of $p_1^\mu$ with respect to $\Lop^\mu$ by $e^{2E}$.
On any fixed compact interval these measures have uniformly bounded mass, in view of the bound $\|p_1^\mu\|_2 \lesssim 1$ which follows from \eqref{eq2.3}.

The point is now to average in the dilation parameter. In fact, by taking the partial Fourier transform in \eqref{eq2.2} we get
\[
(K_{F(a\,\cdot)})^\mu(x) = a^{-n/2} K_F^{a \mu} \Big(\frac{x}{\sqrt a} \Big).
\]
Hence, making a change of variables in both $\mu$ and $x$, we have for each $1 \le a \le 2$
\[
\int_S \|K_F^\mu\|_2^2 \dd \mu
 = a^{m + \frac n 2} \int_{a^{-1} S} \int |F(aE)|^2 \dd \nu_\mu(E) \dd \mu .
\]
Since the left hand side is independent of the dilation parameter we may take $F = F^\chi_{T, h}$ and integrate in $a$. Using $a^{-1} S \subset S^+$ we obtain as an upper bound
\[
C \int_{S^+} \int \int_1^2 |F^\chi_{T, h}(aE)|^2 \dd a \dd \nu_\mu(E) \dd \mu .
\]
By the support condition on the cutoff we need only consider $E$ in a fixed compact subinterval of $(0, \infty)$.
In the inner integral we may thus use $\sqrt{aE}$ as variable and apply Plancherel's theorem to the Fourier transform in time. This gives the bound $C T^{-1} \|h\|_2^2$, uniformly on the interval in question.
The second inequality in \eqref{eq2.6} now follows from the bound on the mass of $\nu_\mu$. Clearly a fixed linear change of coordinates only affects the constant in this estimate.
Taking for $S$ the ball given by \eqref{eq2.5} and using Plancherel's theorem once more, this time in the central variables, we obtain the first inequality.
\end{proof}

For pointwise bounds we shall integrate by parts in the central frequency variables. Since the rank of the commutator matrix may change, it is important to differentiate the matrix functions in \eqref{eq2.3} without differentiating individual frequencies or spectral projections.
Let $\zeta = 1 - \ii p$, $H_p = 1 + |p|$ and write $D = D_\zeta,\ C = C_\zeta,\ a = a_\zeta$. We claim that for $\mu$ in a fixed box we have
\begin{align}
\|D\|& \lesssim H_p, \qquad \|D^{-1}\| \le 1, \qquad \|\cosh(\zeta A_\mu)\| \lesssim 1,
\label{eq2.7}\\
\Rea(x^\tp C x)& \asymp |D^{-1} x|^2 \gtrsim \frac{|x|^2}{H_p^2} .
\label{eq2.8}
\end{align}
To check these two estimates we may for the moment choose real orthonormal coordinates in the invariant planes so that both $C$ and $D$ are diagonal.
For a coordinate of frequency $b$ we have $|\sinh(\zeta b)|^2 = \sinh^2 b + \sin^2(pb)$. Moreover the corresponding diagonal entries of $\Rea C$ and $|D|^2$ have product $\tfrac{\sinh(2b)}{2b}$, which is bounded above and below by positive constants on the box.

Returning to the original coordinates we have, for $|\alpha| = j \ge 1$,
\begin{align*}
\|\partial_\mu^\alpha D\|& \lesssim_j H_p^{j + 1},&
\|\partial_\mu^\alpha \cosh(\zeta A_\mu)\|& \lesssim_j H_p^j,&
\|D(\partial_\mu^\alpha C) D\|& \lesssim_j H_p^{2 j}.
\end{align*}
For the first two estimates we use $D = \zeta \int_0^1 \cosh(v \zeta A_\mu) \dd v$ and expand the hyperbolic cosine in exponentials.
Differentiating a matrix exponential $j$ times gives a sum of integrals over simplices in which $j$ first derivatives of the exponent alternate with exponential factors.
Each first derivative is $O(H_p)$. The exponential factors are uniformly bounded as $A_\mu$ is Hermitian and bounded on the box.
Differentiating $CD = \cosh(\zeta A_\mu)$ and multiplying on the left by $D$ gives the third estimate by induction. Indeed, we have already estimated the resulting right hand side. On the left we keep the term in which all derivatives fall on the first factor.
If only $i < j$ derivatives fall on $C$, we use $DC = \cosh(\zeta A_\mu)$ when $i = 0$. For positive orders we insert the undifferentiated second factor and its inverse between the differentiated factors and use the induction hypothesis and $\|D^{-1}\| \le 1$. This gives in either case $O(H_p^{2i + j - i + 1})$, which is $O(H_p^{2j})$.

The individual frequencies need not be smooth at crossings, but the product in \eqref{eq2.3} gives continuity of $a$ and $|a| \le 1$.
As $a^2 = (\det D)^{-1}$ is smooth and never zero, its continuous square root $a$ is smooth as well.
Differentiating this identity repeatedly gives the scalar factor times sums of products of traces involving the inverse matrix and derivatives of the matrix. The first bound above and $\|D^{-1}\| \le 1$ give $|\partial_\mu^\alpha a| \lesssim_j H_p^{2j}$.
Finally, on writing a differentiated quadratic form in $x$ as a form in $D^{-1} x$, its matrix acquires a factor of the symmetric matrix $D$ on either side, just as required for the third estimate.
By \eqref{eq2.8} we can absorb any fixed power of the length of $D^{-1} x$ into the Gaussian at the expense of decreasing the constant in the exponent. We have thus proved that
\begin{equation}\label{eq2.9}
|\partial_\mu^\alpha\HH_p(\mu, x)| \lesssim_j H_p^{2 j} e^{-c \frac{|x|^2}{H_p^2}}.
\end{equation}
Observe also that $\|C\| \lesssim 1$ and $|Cx| \lesssim |D^{-1} x|$ by \eqref{eq2.7}.
If we differentiate only in $x$ we therefore get the Gaussian bound in \eqref{eq2.9} without the factor involving $H_p$ in front of the exponential, again with a possibly smaller $c$. For mixed derivatives we lose at most a power of $H_p$.

We apply \eqref{eq2.9} to the integral in $\mu$ in \eqref{eq2.4}, leaving out the scalar Fourier transform. After integration by parts this integral is majorized by
\begin{equation}\label{eq2.10}
C_{D_1} e^{-c \frac{|x|^2}{H_p^2}}(1 + \frac{|z|}{H_p^2})^{-D_1}
 \lesssim_{D_1} (1 + \frac{r(g)}{H_p})^{-D_1},
\end{equation}
for every $D_1 > 0$. Without integration by parts all spatial derivatives of the integral are uniformly bounded. Indeed each derivative in $z$ simply introduces a linear function of $\mu$.
We may also integrate by parts after taking these derivatives, with at most a polynomial loss in $H_p$ by the estimates for mixed derivatives.
Thus for smooth $F$ of fixed compact support, integration in $p$ gives a Schwartz kernel $K_F$ with each seminorm controlled by finitely many derivatives of $F$.
In using \eqref{eq2.4} without integration by parts in $\mu$ we can take for $\rho$ the characteristic function of any box containing the ball of Lemma \ref{Lem2.1}, by \eqref{eq2.5}.

We apply the kernel bounds first to localized imaginary powers.

\begin{lemma}\label{Lem2.3}
For real $k \ge 1$ and $\phi \in C_c^\infty((0, \infty))$ let $P_k^\phi = K_{\phi(E) E^{\ii k}}$.
Then for every $L > 0$,
\begin{equation}\label{eq2.11}
|P_k^\phi(g)| \lesssim_L k(1 + \frac{r(g)}{k})^{-L}.
\end{equation}
\end{lemma}

\begin{proof}
The scalar Fourier integral in \eqref{eq2.4} now has phase $k \log E - pE$. Taking absolute values gives a uniform bound.
In the range $|p| > C_0 k$, where the choice of $C_0$ depends only on the support of the cutoff, the phase derivative has size comparable to $|p|$. Integration by parts as often as we please gives rapid decrease.
It now suffices to integrate the bound in \eqref{eq2.10} in $p$ against the absolute value of the Fourier transform, observing that
$(1 + \tfrac{r}{H_p})^{-L} \le \max\{1, \frac{H_p}{k}\}^L(1 + \tfrac r k)^{-L}$.
\end{proof}

\subsection{A square function for compactly supported multipliers}

We now form a square function using imaginary powers with a common cutoff. Choose a real nonnegative function $\psi \in C_c^\infty((0, \infty))$ with
\begin{equation}\label{eq2.12}
\psi = 1\ \text{near } 1, \qquad \supp \psi \subset \{E: |\log E| < \frac 1 {10}\},
 \qquad \ell_0 = \int_\R \psi(e^w)^2 \dd w.
\end{equation}

For real $k$ write $P_k = K_{\psi(E) E^{\ii k}}$. Since the vector fields are real, $P_{-k} = \overline{P_k}$.
Put $I_N = [N, 2N) \cap \Z$ for dyadic $N \ge 2$.
For comparison with wave kernels we allow real exponents. For any finite nonempty $I \subset [1, \infty)$ set
\begin{equation}\label{eq2.13}
R_s(I) = \max_{\pi} \int_G \left(\sum_{k \in I} \pi_k k^{-2 s} |P_k(g)|^2\right)^{1/2} \dd g ,
 \qquad R(N) = R_0(I_N).
\end{equation}
Here we take the maximum over the probability vectors on $I$. It is attained by continuity. Moreover $R(N) > 0$ since $\psi(1) = 1$ and $1$ is in the spectrum of $\Lop$.
For the moment we restrict attention to integer exponents. Let $\calR_s = \sup_I R_s(I)$, the supremum being taken over all finite nonempty sets of positive integers, and let
\[
\sigma_0 = \limsup_{N \to \infty,\ N\ \mathrm{dyadic}} \log_N R(N).
\]
In sums involving $R(N)$ we always take $N$ dyadic, $N \ge 2$.

\begin{theorem}\label{Thm2.4}
Let $s \ge 0$. The following two conditions are each equivalent to \eqref{eq1.2}.
\begin{enumerate}
\item For every compact $K \subset (0, \infty)$,
\begin{equation}\label{eq2.14}
\|K_F\|_1 \le C_{s, K} \|F\|_{H^s}
 \qquad (F \in C_c^\infty(\R),\ \supp F \subset K).
\end{equation}
\item $\calR_s < \infty$.
\end{enumerate}
In particular, $\varsigma_+ = \sigma_0$.
\end{theorem}

\begin{proof}
Assume (ii). We use the invariance of the kernel norm under dilations to introduce an integration in the logarithm of the dilation parameter.
By a partition of unity and finitely many fixed dilations it suffices to prove \eqref{eq2.14} for $F$ supported in a sufficiently small neighbourhood of $1$.
We choose this neighbourhood and $0 < c_0 < 1$ so that $\psi = 1$ on the support of $F(e^{-2u}\,\cdot)$ whenever $|u| \le c_0$.
Now let $z_k$ denote the Fourier coefficients of $F(e^w)$ on $[-\pi, \pi]$.
Evaluate the series at $\log E - 2u$ and multiply by $\psi(E)$. This gives exactly $F(e^{-2u} E)$, as none of the other translates by a period meets $\supp \psi$ in the spectral variable.
By \eqref{eq2.2} the corresponding identity for the kernels is
\begin{equation}\label{eq2.15}
e^{Qu} K_F(\delta_{e^u} g) = \sum_{k \in \Z} z_k e^{-2 \ii ku} P_k(g)
 \qquad (|u| \le c_0).
\end{equation}
The bound in Lemma \ref{Lem2.3} is polynomial, so the rapid decay of the $z_k$ ensures absolute convergence in $L^1(G)$.

We use the Fourier series estimate $\sum_k(1 + |k|)^{2s} |z_k|^2 \lesssim \|F\|_{H^s}^2$. Conversely, given a trigonometric polynomial, the weighted sum of the squared moduli of its coefficients bounds the square of its $H^s$ norm after evaluation at $\log E$ and multiplication by a fixed smooth annular cutoff.
Both estimates follow for integral orders from the chain rule and Parseval's identity, and for the remaining orders by interpolation with the cutoffs fixed.

As the $L^1$ norm on the left of \eqref{eq2.15} is independent of $u$, we can estimate it by averaging over $[-c_0, c_0]$.
For a finite sum on the right we apply Cauchy-Schwarz in $u$ pointwise and extend the square integral to a full period, obtaining by Parseval's identity the upper bound
\begin{equation}\label{eq2.16}
C \int_G \left(\sum_k |z_k|^2 |P_k(g)|^2\right)^{1/2} \dd g .
\end{equation}
The sum over the positive indices is of the form in (ii) on taking $\pi_k$ proportional to $k^{2s} |z_k|^2$, unless these coefficients all vanish.
On passage to the limit their contribution is at most $C \calR_s(\sum_{k > 0} k^{2s} |z_k|^2)^{1/2}$.
Conjugation gives the same estimate for the negative indices, and the constant term contributes at most $C |z_0| \|P_0\|_1$, so that (i) follows by the first Sobolev estimate.

Conversely, given a finite set $I$ of positive integers and a probability vector $\pi$ on $I$, we randomize the coefficients.
With independent signs $\epsilon_k = \pm 1$, each value having probability one half, we apply (i) to
\begin{equation}\label{eq2.17}
F(E) = \psi(E) \sum_{k \in I} \epsilon_k \sqrt{\pi_k}\,k^{-s} E^{\ii k}.
\end{equation}
The second Sobolev bound gives $\|F\|_{H^s} \lesssim 1$ for all signs since the weights sum to one.
For a sum $Z = \sum_k\epsilon_k a_k$ with Hilbert space coefficients, independence and symmetry of the signs imply that only terms in which the indices can be paired contribute to the second and fourth moments. The three possible pairings in the fourth give, by the Cauchy-Schwarz inequality,
\[
\E \|Z\|^2 = \sum_k \|a_k\|^2, \qquad \E \|Z\|^4 \le 3(\E \|Z\|^2)^2 .
\]
By the Paley-Zygmund inequality,
$\Prob\{\|Z\|^2 \ge \frac 1 2 \E \|Z\|^2\} \ge \tfrac 1 {12}$,
and hence $\E \|Z\| \gtrsim (\E \|Z\|^2)^{1/2}$.
For the kernel of the multiplier in \eqref{eq2.17} the square root of the second moment at each point is just the integrand in \eqref{eq2.13}. Its integral in $g$ is consequently bounded by $C \E \|K_F\|_1$.
By (i) this bound is uniform in $I$ and $\pi$, proving (ii).

By \eqref{eq2.11}, $R(N)$ grows at most polynomially.
Taking $I_N$ in the supremum gives the first bound below.
\begin{equation}\label{eq2.18}
(2 N)^{-s} R(N) \le \calR_s \le \|P_1\|_1+
\sum_{N\ \mathrm{dyadic}} N^{-s} R(N).
\end{equation}
To obtain the second inequality we apply the triangle inequality to the dyadic blocks in \eqref{eq2.13}. Blocks of zero mass disappear. On each remaining block we divide the weights by their sum, which can only increase the contribution.
By \eqref{eq2.18}, (i) holds for $s > \sigma_0$ and fails for $s < \sigma_0$.
Before treating intervals containing the origin, we check that (i) fails at $s = \tfrac 1 2$. In fact, taking $F(E) = \psi(E) \sum_{k = 1}^l \tfrac{E^{\ii k}}{k}$, we get from the Fourier series estimate an $H^{1/2}$ norm of $O(\sqrt{1 + \log l})$, while by Young's inequality and the spectral theorem $\|K_F\|_1 \ge |F(1)| \ge \log l$.
In particular $\sigma_0 \ge \tfrac 1 2$ and (i) can hold only for $s > \tfrac 1 2$.

The implication from \eqref{eq1.2} to (i) follows by dilation, since for $F \in C_c^\infty(\R)$ we have $\|F(\Lop)\|_{1 \to 1} = \|K_F\|_1$, by Young's inequality in one direction and by testing on an approximate identity in the other.
Conversely, under (i) we have $s > \tfrac 1 2$, so smooth approximation in the Sobolev norm on a slightly larger annulus gives uniform convergence of the multipliers and convergence of the kernels in $L^1$ by (i). This extends \eqref{eq2.14} to $H^s$ multipliers supported on the given annulus.

To treat $F$ as in \eqref{eq1.2} with finite $H^s$ norm we take its continuous representative and write $V = F - F(0) \zeta$, where $\zeta \in C_c^\infty(\R)$ equals one near zero.
The term subtracted here has the desired kernel bound by Sobolev embedding and the fact that $K_\zeta \in L^1$.
To decompose the remaining multiplier into annular pieces we choose $\varphi \in C_c^\infty((0, \infty))$ so that $\sum_{j \in \Z} \varphi(2^{-j} E) = 1$ for $E > 0$.
We claim that for $a = 2^j < 1$ and any $0 < \theta < \min\{1, s - \frac 1 2\}$ we have
\[
\|\varphi V(a\,\cdot)\|_{H^s} \lesssim (a^\theta + a^{s - \frac 1 2}) \|V\|_{H^s}.
\]
In Fourier inversion we use $V(0) = 0$ to replace $e^{\ii aE \xi}$ by $e^{\ii aE \xi} - 1$.
The gain from this cancellation occurs for $a |\xi| \le 1$, where differentiation gives $\|\varphi(E)(e^{\ii aE \xi} - 1)\|_{H^s_E} \lesssim a |\xi| \le (a |\xi|)^\theta$. Integrating against the absolute value of the Fourier transform we obtain the first term by the Cauchy-Schwarz inequality and our choice of exponent.
For $a |\xi| > 1$ we estimate the two terms separately. The constant contributes $O(a^{s - \frac 1 2} \|V\|_{H^s})$ by the Cauchy-Schwarz inequality, while Plancherel's theorem gives the same bound for the exponential even before multiplication by $\varphi$, as the weight after dilation satisfies $a^{-1}(1 + a^2 \xi^2)^s \lesssim a^{2s - 1} |\xi|^{2s}$ in this range.

Both powers are summable over $j < 0$ and only finitely many terms with $j \ge 0$ occur by the support condition.
Applying \eqref{eq2.14} on the fixed annulus and undoing each dilation by \eqref{eq2.2}, we obtain an absolutely convergent series of kernels in $L^1$, with sum $K_V$ by bounded overlap and the spectral theorem.
Restoring the term at zero gives \eqref{eq1.2} by one more application of \eqref{eq2.2}.
\end{proof}

\subsection{A sufficient condition for weak type}

To sum the contributions of the spectral annuli in the weak type estimate it suffices to gain a logarithmic weight in space.

\begin{proposition}\label{Prop2.5}
For $s > \tfrac 1 2$, the condition
\begin{equation}\label{eq2.19}
\sum_{\substack{N \ge 2\\N\ \mathrm{dyadic}}}(1 + \log N)^4 N^{-2 s} R(N)^2 < \infty
\end{equation}
implies both \eqref{eq1.1} and \eqref{eq1.2}.
\end{proposition}

\begin{proof}
Suppose that \eqref{eq2.19} holds and let $v(t) = \log^2(2 + t)$.
We first show that for $F$ supported in a fixed compact subinterval of $(0, \infty)$ one has
\begin{align}
\int_G v(r(g)) |K_F(g)| \dd g& \lesssim \|F\|_{H^s},\label{eq2.20}\\
\int_G |K_F(y^{-1} g) - K_F(g)| \dd g& \lesssim
\min\{1, r(y)\} \|F\|_{H^s} .\label{eq2.21}
\end{align}
Notice that $v(ar) \asymp v(r)$ uniformly in $r \ge 0$ as long as $a$ varies in a compact subinterval of $(0, \infty)$.
Thus in proving \eqref{eq2.20} we may again localize near $1$ and average in $u$ in \eqref{eq2.15}, just as in the proof of Theorem \ref{Thm2.4}.
Assuming first that $F$ is smooth we obtain \eqref{eq2.16}, now with the additional factor $v(r(g))$ under the integral.
Consider the part of the square function corresponding to a single dyadic block. Where $r \le 4N^2$ we simply use the bound $O((1 + \log N)^2)$ for the weight.
On the complement we estimate the integral of $v(r) \max_{k \in I_N} |P_k|$ by \eqref{eq2.11}, obtaining the bound $C_L N^{1 + 2Q - L}(1 + \log N)^2$ for $L > Q$.
Since we can take the exponent in \eqref{eq2.11} arbitrarily large, the contribution of $I_N$ is at most
\[
C \Big(\sum_{k \in I_N} |z_k|^2 \Big)^{1/2}
\big((1 + \log N)^2 R(N) + O_D(N^{-D}) \big).
\]
The negative indices can be treated by conjugation as before. The three remaining indices $0, \pm 1$ give fixed Schwartz kernels.
In the estimate for each dyadic block we multiply the first factor by $N^s$ and the second by $N^{-s}$. The resulting factors are square summable in $N$, the first by the Sobolev estimate for the Fourier coefficients and the second by \eqref{eq2.19}. The Cauchy-Schwarz inequality now gives \eqref{eq2.20}.
As before we obtain the same bound for $H^s$ functions supported on the annulus by approximation.
Since we may drop the weight we have also proved \eqref{eq1.2}, by Theorem \ref{Thm2.4}.

For \eqref{eq2.21} it is convenient to put the translation entirely on a fixed Schwartz kernel. Indeed $K_F = K_\rho*K_F$ if $\rho \in C_c^\infty(\R)$ is chosen equal to one on $\supp F$.
Write $y = \delta_u \omega$, where $r(\omega) = 1$. For $0 < u \le 1$ we interpolate between the two translates of the first factor by varying $v$ in the expression
$K_\rho(x - v \omega_x, z - v^2 \omega_z - \tfrac{v[\omega_x, x]}{2})$
and differentiate along this path. The derivative is bounded in $L^1$ uniformly for $0 \le v \le u$, since $K_\rho$ is a Schwartz function and the only unbounded coefficient can be expressed in the translated variables by $[\omega_x, x] = [\omega_x, x - v \omega_x]$.
Integrating in $v$ and applying Young's inequality proves \eqref{eq2.21}. For $u > 1$ the unweighted bound in \eqref{eq2.20} suffices, as translation preserves the norm.

For weak type we follow \cite[Proposition 4.5 and Theorem 4.6]{Martini2012}.
Assume $N_s(F) \le 1$ and put $F_j(E) = \varphi(E) F(2^jE)$, with $\varphi$ as in the proof of Theorem \ref{Thm2.4}.
By Sobolev embedding and the change of cutoff justified after \eqref{eq2.2}, $\|F_j\|_\infty \lesssim \|F_j\|_{H^s} \lesssim 1$ with constants independent of $j$.
By the quasi-triangle inequality we can fix $C_0$ large enough to have $r(y^{-1} g) \gtrsim r(g)$ whenever $r(g) > C_0r(y)$.
Returning to the original scale, we obtain for the kernel $K^{(j)} = \D_{2^{-j}} K_{F_j}$ and every $y \ne e$ the estimate
\begin{equation}\label{eq2.22}
\int_{r(g) > C_0 r(y)}
|K^{(j)}(y^{-1} g) - K^{(j)}(g)| \dd g
 \lesssim \min \big\{2^{j/2} r(y), v(2^{j/2} r(y))^{-1} \big\}.
\end{equation}
Here we have rescaled \eqref{eq2.21} to get the first bound and applied \eqref{eq2.20} separately to the two terms for the second. We use the first bound when $2^{j/2} r(y) \le 1$ and sum a geometric series. For the remaining indices the sum of the second bounds is majorized by a constant times $\sum_{l \ge 1} l^{-2}$, uniformly in $y$.
Hence for any sum $K$ of finitely many distinct $K^{(j)}$ we obtain by left translation in \eqref{eq2.22} the integral H\"ormander condition
\[
\int_{r(y_0^{-1} g) > C_0 r(y_0^{-1} y)}
|K(y^{-1} g) - K(y_0^{-1} g)| \dd g \lesssim 1 .
\]
Since the balls defined by $r(x^{-1} y)$ are doubling and bounded overlap of the multiplier supports gives a uniform $L^2$ bound,
the Calder\'on-Zygmund theorem \cite{Stein1993} yields $\|f*K\|_{1, \infty} \lesssim \|f\|_1$ with the same constant for all finite sums.

For $E > 0$ the partition of unity gives $\sum_{j \in \Z} F_j(2^{-j} E) = F(E)$.
The value at zero being immaterial by the argument after \eqref{eq2.2}, bounded overlap and the spectral theorem give strong convergence on $L^2$ to $F(\Lop)$ as the finite sets exhaust $\Z$.
For $f \in L^1 \cap L^2$ we now pass to a subsequence converging almost everywhere. Applying Fatou's lemma to the indicators of the sets where the modulus exceeds a given level gives the weak type bound, first on this dense subspace and hence on $L^1$.
\end{proof}

\subsection{Comparison with wave kernels}

We compare the square function on a dyadic interval with the averages in \eqref{eq1.5} for times comparable to the length of the interval. To recover the imaginary powers we use a nonnegative cutoff $\chi_0 \in C_c^\infty((0, \infty))$ equal to $\tfrac{E^{1/4}}{\sqrt2}$ near the support of $\psi$ in \eqref{eq2.12}.

\begin{proposition}\label{Prop2.6}
For each cutoff $\chi$ as in \eqref{eq1.5} there are constants $0 < c < C$ and finitely many $a_i > 0$ such that, for all sufficiently large $T, N$ and every $D > 0$,
\begin{align}
A_\chi(T)& \lesssim T^{-1/2} \max_{cT \le N \le CT} R(N) + O_D(T^{-D}),\label{eq2.23}\\
\sup_{\substack{\varnothing \ne I \subset [N, 2 N)\\ I\ \mathrm{finite}}} R_0(I)
& \lesssim \sqrt N \max_i A_\chi(a_iN) + O_D(N^{-D}).\label{eq2.24}
\end{align}
Here $N$ ranges over the dyadic integers. In \eqref{eq2.24} the frequencies in $I$ need not be integers.
When $\chi = \chi_0$, it suffices in \eqref{eq2.24} to take $a_1 = \tfrac 7 4,\ a_2 = \tfrac 5 2$, with constants uniform on compact sets of horizontal metrics on a fixed group.
\end{proposition}

\begin{proof}
For \eqref{eq2.23} we split $\chi$ into finitely many smooth pieces $\chi_i$, each supported on an interval short enough to admit a dilation $E \mapsto aE$ for which
\[
H(E) = \chi_i(aE) \int_1^2 h(t) e^{\ii Tt \sqrt{aE}} \dd t, \qquad \|h\|_2 = 1,
\]
is supported in the neighbourhood of $1$ used in the proof of Theorem \ref{Thm2.4}, with the kernel norm unchanged by \eqref{eq2.2}.
Denote as before by $z_k$ the Fourier coefficients of $H(e^w)$ on $[-\pi, \pi]$.
In the square integral given by Parseval's identity put $q = \sqrt{ae^w}$. Since $dw = \tfrac{2 \dd q}{q}$ and the new variable stays in a compact subinterval of the positive half-line, Plancherel's theorem in the time variable gives $\sum_k |z_k|^2 \lesssim T^{-1}$.

To locate the significant coefficients, choose $0 < c_1 < C$ so that outside $c_1T \le k \le CT$ the phase derivative $\tfrac{Tt \sqrt{ae^w}}{2} - k$ has absolute value bounded below by a constant times $T + |k|$ throughout the support.
Integrating by parts in $w$ with $t$ fixed and then integrating in time, we obtain $|z_k| \lesssim_D(T + |k|)^{-D}$ for every $D > 0$.
By \eqref{eq2.11}, conjugation and the fact that $P_0 \in L^1$, the sum of the corresponding terms in \eqref{eq2.15} has rapidly decreasing norm.
The remaining indices lie in a bounded number of dyadic intervals, on each of which we apply \eqref{eq2.16} with weights proportional to $|z_k|^2$ whenever their sum is positive. Summing over intervals and cutoff pieces gives \eqref{eq2.23} with $c = \tfrac{c_1}{2}$.

For the proof of \eqref{eq2.24} take first $\chi = \chi_0$. We shall recover the localized imaginary powers by averaging in time, up to a scalar factor and a small error. To do this we divide the dyadic interval in two, using a single time for each half as follows.
\begin{equation}\label{eq2.25}
[N, \frac{3 N}{2}), \quad T_* = \frac 7 4 N, \qquad
[\frac{3 N}{2}, 2 N), \quad T_* = \frac 5 2 N.
\end{equation}
For $k$ real in either of the intervals in \eqref{eq2.25} let
\begin{equation}\label{eq2.26}
f_k(q) = \sqrt{\frac 2 q}\,\psi(q^2) q^{2 \ii k} \quad (q > 0), \qquad
h_k(t) = \sqrt{\frac{T_*}{2 \pi\ell_0}}\,\widehat f_k(T_* t)
 \quad (1 < t < 2)
\end{equation}
and extend $f_k$ by zero.
We have $e^{-1/20} \le q \le e^{1/20}$ on $\supp f_k$. Thus \eqref{eq2.25} gives on both halves
\[
1 < \frac 8 7 e^{-1/20} \le \frac{2 k}{T_* q} \le \frac{12}{7} e^{1/20} < 2.
\]
Thus outside $[T_*, 2T_*]$ the phase in the Fourier integral has no stationary point on the support, and repeated integration by parts gives $\widehat f_k(\xi) = O_D((N + |\xi|)^{-D})$.
Also $\|f_k\|_2^2 = \int \psi(e^w)^2 \dd w = \ell_0$ by \eqref{eq2.12}, so that $\|h_k\|_2 \le 1$ by Plancherel's theorem.
Making a change of variables we have
\[
\int_1^2 h_k(t) e^{\ii T_*t q} \dd t
 = \frac 1 {\sqrt{2 \pi\ell_0 T_*}} \int_{T_*}^{2 T_*}
\widehat f_k(\xi) e^{\ii \xi q} \dd \xi .
\]
By Fourier inversion the integral on the right, without the prefactor and extended to the whole real line, is $2 \pi f_k(q)$. By the estimate just proved, the error decreases rapidly in $N$, even after any fixed number of differentiations with respect to $q$.
The factor introduced in the definition of the test function is cancelled by the cutoff, namely $\chi_0(q^2) f_k(q) = \psi(q^2) q^{2 \ii k}$ for $q > 0$. The smooth multiplier estimates preceding Lemma \ref{Lem2.3} therefore give
\begin{equation}\label{eq2.27}
K^{\chi_0}_{T_*, h_k} = \left(\frac{2 \pi}{\ell_0 T_*}\right)^{1/2} P_k + e_k, \qquad
|e_k(g)| \le C_D N^{-D}(1 + r(g))^{-Q - 1}.
\end{equation}

Given a finite set $\varnothing \ne I \subset [N, 2N)$, we choose a probability vector attaining the maximum in $R_0(I)$.
We shall use a common time parameter. By subadditivity of the square root, one of the intervals in \eqref{eq2.25} accounts for at least $\tfrac{R_0(I)}{2}$. We keep just this interval and divide the weights there by their sum. The resulting probability vector $\pi$ gives at least the same contribution.
Put $h = \sum_k\epsilon_k \sqrt{\pi_k}\,h_k$ with independent signs as in \eqref{eq2.17}. By orthogonality of the signs and the bound $\|h_k\|_2 \le 1$ we have $\E \|h\|_2^2 = \sum_k \pi_k \|h_k\|_2^2 \le 1$. Applying the moment estimate following \eqref{eq2.17} pointwise to the kernel and the triangle inequality in weighted $\ell^2$ to \eqref{eq2.27} gives
\[
C A_{\chi_0}(T_*) \ge \E \|K^{\chi_0}_{T_*, h}\|_1
 \ge c N^{-1/2} R_0(I) - C_D N^{-D}.
\]
The pointwise majorant in \eqref{eq2.27} is common to all the errors and, as $\sum_k \pi_k = 1$, also bounds their weighted square mean independently of the number or spacing of the exponents.
The construction in \eqref{eq2.26} is independent of the metric, and \eqref{eq2.27} holds uniformly on compact sets of metrics. Indeed, by injectivity of the pencil, the changes to orthonormal horizontal coordinates and to the coordinates in \eqref{eq2.1} and their inverses stay bounded there. The heat kernel and localized imaginary power bounds in Section \ref{Sub2.1} are therefore uniform, and rescaling Haar measure preserves the kernel norm.

For nonzero smooth annular cutoffs $\chi_1, \chi_2$ write as in Section \ref{Sub2.1}
$\chi_1(E) = \sum_j q_j(E) \chi_2(c_j E)$
with finitely many $c_j > 0$ and $q_j \in C_c^\infty((0, \infty))$.
By \eqref{eq2.2},
\begin{equation}\label{eq2.28}
K^{\chi_1}_{T, h} = \sum_j
\big[\D_{c_j} K^{\chi_2}_{\frac{T}{\sqrt{c_j}}, h} \big]*K_{q_j}.
\end{equation}
Taking $\chi_1 = \chi_0,\ \chi_2 = \chi$ in \eqref{eq2.28} and applying Young's inequality to the convolutions with the fixed Schwartz kernels $K_{q_j}$, we obtain \eqref{eq2.24}.
In particular, we may choose the factors $a_i$ from the list $\tfrac 7 {4 \sqrt{c_j}}$, $\tfrac 5 {2 \sqrt{c_j}}$.
\end{proof}

\subsection{Proof of Theorem \ref{Thm1.1}}\label{Sub2.5}

Put $\gamma = \limsup_{T \to \infty} \log_T A_\chi(T)$.
To see that this exponent is nonnegative take $\chi(E_0) > 0$ and $h(t) = e^{-\ii Tt \sqrt{E_0}}$. Evaluating the multiplier at the given point we obtain $A_\chi(T) \ge \chi(E_0)$ by the spectral theorem and Young's inequality.
By the definition of the limsup we have $R(N) \lesssim_\eps N^{\sigma_0 + \eps}$ for every $\eps > 0$. Substitution in \eqref{eq2.23} gives $\gamma + \tfrac 1 2 \le \sigma_0$.
Conversely we may take $I_N$ in \eqref{eq2.24} and use $A_\chi(a_iN) \lesssim_\eps N^{\gamma + \eps}$ to obtain the opposite inequality.
It follows from Theorem \ref{Thm2.4} that $\varsigma_+ = \sigma_0 = \gamma + \tfrac 1 2$. In view of \eqref{eq1.4} it remains to prove that $\varsigma_- \ge \sigma_0$.

Fix $0 \le s < \sigma_0$. We shall prove the remaining inequality by constructing the multiplier in the second assertion of Theorem \ref{Thm1.1}, with $\sigma_0$ in place of $s_*$ in \eqref{eq1.7}. We first carry out the construction on a single annulus.
Given a dyadic integer $N$ let $\pi$ be a probability vector for which the maximum in $R(N)$ is attained.
Let $\epsilon_k = \pm 1$ be independent random signs with equal probabilities and set
\[
P(w) = \sum_{k \in I_N} \epsilon_k \sqrt{\pi_k} e^{\ii kw},
 \qquad H(E) = \psi(E) P(\log E) \quad (E > 0).
\]
As in the proof of Theorem \ref{Thm2.4} we apply the moment estimate following \eqref{eq2.17} at each point and integrate, obtaining $\E \|K_H\|_1 \gtrsim R(N)$. This time we must also control the supremum norm of the trigonometric polynomial.
At a fixed point of the circle we have $\Prob\{|\Rea P| > u\} \le 2e^{-\frac{u^2}{2}}$ for $u > 0$. Indeed, by independence the exponential moment is a product of hyperbolic cosines, to which we apply $\cosh t \le e^{\frac{t^2}{2}}$ and use $\sum_k \pi_k = 1$. The estimate for $\Ima P$ is the same.
On a grid of $N^2$ equally spaced points the maximum differs from the supremum by at most a constant, by $\|P'\|_\infty \le 2N^{3/2}$. To bound the expected maximum we add the tail bounds at the grid points, take the minimum with one and integrate. This gives $\E \|P\|_\infty \lesssim \sqrt{\log(2N)}$.

By Parseval's identity $\|P\|_\infty \ge 1$. For some choice of signs we have $\tfrac{\|K_H\|_1}{\|P\|_\infty} \ge \tfrac{\E \|K_H\|_1}{\E \|P\|_\infty}$, since clearing the denominators and averaging gives equality.
By the triangle inequality either the real or the imaginary part of $H$ has kernel norm at least $\tfrac{\|K_H\|_1}{2}$,
and dividing this part by $N^s \|P\|_\infty$ gives a real multiplier $G_N$ satisfying
\begin{equation}\label{eq2.29}
\|K_{G_N}\|_1 \gtrsim \frac{R(N)}{N^s \sqrt{\log(2 N)}},
 \qquad \|G_N\|_\infty + N_s(G_N) + \mathscr B_s(G_N) \lesssim_s1 .
\end{equation}
For the second estimate we use $g_a = \eta G_N(a\,\cdot)$. The two cutoffs can overlap only for $a$ in a fixed compact subinterval of $(0, \infty)$.
In this range Bernstein's inequality for the trigonometric polynomial and the chain rule give $\|\partial_E^l g_a\|_\infty \lesssim_l N^{l - s}$ for every integer $l \ge 0$.
On the common compact support these bounds give the corresponding $L^2$ and $H^l$ estimates, which on interpolation with $l > s$ yield the desired $H^s$ bound.

To estimate the Bessel potential in the supremum norm for $s > 0$ we use a smooth inhomogeneous dyadic partition $\sum_{j \ge 0} \Delta_j = I$ in the Fourier variable.
For $j \ge 1$, we rescale to a fixed annulus and integrate by parts twice. This bounds the $L^1$ norm of the kernel of $\mathscr J^s\Delta_j$, giving $O(2^{js})$. The same argument gives $O(2^{j(s - l)})$ if we first divide the symbol by $(\ii \xi)^l$.
We use the first bound for $g_a$ and the second for $\partial_E^l g_a$, taking the better of the two on each dyadic interval. Summing we obtain
\[
\|\mathscr J^s g_a\|_\infty
 \lesssim_s N^{-s} \left(1 + \sum_{j \ge 1} \min\{2^{js}, N^l2^{j(s - l)}\}\right)
 \lesssim_s 1 .
\]
For $s = 0$ the supremum bound suffices, completing the proof of \eqref{eq2.29}.

We choose dyadic integers $N_i \to \infty$ with $\log_{N_i} R(N_i) \to \sigma_0$. To exploit the lower bound in \eqref{eq2.29} we test the operators on a single Schwartz function.
For this we fix a real cutoff $\rho \in C_c^\infty((0, \infty))$ equal to one on $\supp \psi$.
For $1 < p < \infty$ we write $q = \min\{p, \frac{p}{p - 1}\}$.
Since $G_N$ is real, duality gives the same operator norm on $L^p$ and $L^q$.
Applying $G_N(\Lop)$ to the fixed Schwartz function $K_\rho$, we obtain $K_{G_N}$, so
$\|K_{G_N}\|_q \lesssim_p \|G_N(\Lop)\|_{L^p \to L^p}$.
We now compare the lower bound with the integral over a ball. For the part outside the ball we apply \eqref{eq2.11} to each term. In view of $\|P\|_\infty \ge 1$ and $\sum_k \sqrt{\pi_k} \le \sqrt N$, we get for $\delta > 0$ and $L > Q$
\[
\int_{r > N^{1 + \delta}} |K_{G_N}| \dd g
 \lesssim_L N^{Q + \frac 3 2 - \delta(L - Q)} .
\]
For each fixed positive radius exponent we may choose $L$ to make the last bound $O(N^{-1})$.
On the other hand, as $s < \sigma_0$, the lower bound in \eqref{eq2.29} tends to infinity along $N_i$.
Thus the ball contains at least half the mass once $i$ is large enough. On this ball H\"older's inequality and the preceding test give
\[
\frac{R(N_i)}{N_i^s \sqrt{\log(2 N_i)}}
 \lesssim_{p, s, \delta} N_i^{(1 + \delta) Q(1 - \frac 1 q)} \|G_{N_i}(\Lop)\|_{L^p \to L^p} .
\]
In view of $1 - \tfrac 1 q = \min\{\frac 1 p, 1 - \frac 1 p\}$, the operator norms tend to infinity whenever
$s + Q \min\{\frac 1 p, 1 - \frac 1 p\} < \sigma_0$. Indeed, the strict inequality allows us to choose $\delta$ so small that the gain in the power absorbs the logarithm.

The radius chosen in this argument may depend on $p$. The multipliers themselves work for all the indicated exponents. Take $\beta > 1$ so large that the sets $\beta^i\supp \rho$ are pairwise disjoint and that every dilate of $\supp \eta$ meets at most one.
The locally finite sum
\[
F(E) = \sum_{i \ge 1} G_{N_i}(\beta^{-i} E)
\]
is then smooth, bounded and real-valued and vanishes near the origin.
For every $a > 0$ the localized multiplier $\eta F(a\,\cdot)$ contains at most one summand, with dilation parameter $a \beta^{-i}$.
The uniform estimates in \eqref{eq2.29} give $N_s(F) + \mathscr B_s(F) < \infty$.
The separation also lets us recover each individual summand. If $F(\Lop)$ were bounded on $L^p$ for any one of the exponents in question, the operators
\[
\rho(\beta^{-i} \Lop) F(\Lop) = G_{N_i}(\beta^{-i} \Lop)
\]
would be uniformly bounded there by \eqref{eq2.2} and Young's inequality,
whereas by dilation their norms are those of $G_{N_i}(\Lop)$, which tend to infinity.
Thus $F(\Lop)$ is unbounded on every $L^p$ in the stated range, which includes all $p > 1$ sufficiently close to one.
This also excludes weak type $(1, 1)$ since interpolation with the $L^2$ bound would give boundedness for such $p$.
We have proved the second assertion of Theorem \ref{Thm1.1} with $\sigma_0$ in place of $s_*$. The construction also gives $\varsigma_- \ge \sigma_0$, and the three infima agree by \eqref{eq1.4}.

\section{A family of sub-Laplacians on a fixed group}\label{Sec3}

We now construct the group of Theorem \ref{Thm1.2} by giving the map $\J$ in \eqref{eq1.11}. Only three blocks depend on $A$.
The integers $k, M, P$, with $P \ge 4$ even, will be chosen in this order, independently of $A$, in Section \ref{Sub4.6}.

\subsection{The commutator matrices}

Let $J_2 = \left(\begin{smallmatrix} 0&1\\-1&0\end{smallmatrix}\right)$ and let $J_P$ be the matrix of size $P$ obtained by taking the direct sum of copies of this matrix. The coordinates in $\mathfrak g_2$ will be dual to the coordinates
\[
\mu = (a, L, d_0, \mathbf s, \tau) \in
\R \times \R^{P \times 2} \times \R \times \R^k \times \R .
\]
For rectangular matrices we use the full trace pairing, so that the corresponding term in $\mu(z)$ is $\tr(L^\tp z_L)$. For $a \ne 0$ we put
\[
\Theta = \frac L a, \qquad \sigma = \frac{\mathbf s}{a}, \qquad t = \frac{\tau}{a}, \qquad
h_0(\Theta) = \Theta_1^\tp J_P \Theta_2 .
\]
Subscripts on $\Theta$ denote columns. Since $t = \tfrac{\tau}{a}$ is now a coordinate, we write $t'$ for time in \eqref{eq1.5}. Put
\begin{equation}\label{eq3.1}
F_1(\sigma, t) = |\sigma|^2(t^{13} - |\sigma|^4), \qquad
F_2(\sigma, t) = |\sigma|^8 .
\end{equation}
With respect to an orthonormal basis in the first layer, $J_\mu$ will be the direct sum of the following matrices.
\begin{enumerate}
\item The first block and its Schur complement are given by
\begin{equation}\label{eq3.2}
M_0 = \begin{pmatrix} aJ_P&L\\-L^\tp&d_0 J_2\end{pmatrix}, \qquad
D_0 J_2 = (d_0 - a h_0(\Theta)) J_2 .
\end{equation}
\item We take $M$ copies of each matrix $M_i$, $i = 1, 2$. For $a \ne 0$ the upper left block is invertible, the lower right block on the two bottom axes vanishes and the Schur complement is $a F_i(\sigma, t) J_2$.
\item On the three additional planes the blocks are $A_j \tau J_2$, $1 \le j \le 3$.
\end{enumerate}

To get the Schur complements in (ii) from linear entries, expand \eqref{eq3.1} without collecting like terms.
Consider first a single term $c \prod_{j = 1}^l \big(\tfrac{v_j}{a} \big)$, the $v_j$ being coordinates of $(\mathbf s, \tau)$. Let $B$ be the upper bidiagonal matrix of order $l - 1$ with $a$ on the diagonal and $v_2, \ldots, v_{l - 1}$ immediately above it.
Form the skew-symmetric matrix
\[
D = \begin{pmatrix} 0&B\\-B^\tp&0\end{pmatrix}.
\]
We also associate to this term a matrix $C$ with two columns. We put $v_1$ in the first row of the lower half of the first column and $(-1)^{l - 2} c v_l$ in the last row of the upper half of the second column. All other entries are zero.
For each of the two polynomials we now take the direct sum of the corresponding matrices $D$. We keep the same two bottom axes for all the summands, i.e., we place the pairs of columns just described one above the other. Denoting the two resulting matrices again by $D, C$, respectively, we obtain the following formulas.
\[
M_i = \begin{pmatrix} D&C\\-C^\tp&0\end{pmatrix}, \qquad
G_i = -D^{-1} C, \qquad C^\tp D^{-1} C = aF_i J_2 .
\]
To verify the assertion about the Schur complement observe that on each summand
\[
D^{-1} = \begin{pmatrix} 0&-B^{-\tp}\\ B^{-1}&0\end{pmatrix}, \qquad
(B^{-1})_{1, l - 1} = (-1)^{l - 2} a^{1 - l} v_2\cdots v_{l - 1},
\]
so that the sign in this last formula cancels with the one introduced in the second column, leaving us with $a$ times the signed monomial as the contribution to the $(1, 2)$ entry of $C^\tp D^{-1} C$.
The graph map has a simple interpretation. For fixed bottom coordinates $Y$ the upper rows of $M_i$ annihilate $(X, Y)$ if and only if $X = G_iY$.
The corresponding graph map for $M_0$ is $G_0 = J_P \Theta$.

We shall need the first two entries of the first column on each summand. Its upper half is $v_1B^{-\tp} e_1$ and its lower half is zero, so these entries are $\tfrac{v_1}{a}$ and $-\tfrac{v_1v_2}{a^2}$. The upper half of the second column is zero.

This explains our choice of the order of the factors. In a term involving $\tau$ we put one coordinate of $\mathbf s$ first, then the thirteen factors $\tau$ and then the remaining coordinates of $\mathbf s$. In this way the first and last factors both come from $\mathbf s$.
For instance the term $s_j^2 \tau^{13}$ gives two rows of $G_1$ with first entries $\sigma_j, -t \sigma_j$ and second entries zero.
It is by means of these rows that in Section \ref{Sec5} we recover $\sigma$ and then $t$ from the horizontal coordinates, assuming $\sigma_1 \ne 0$ and that the corresponding bottom coordinate is nonzero.

The rank of $J_\mu$ varies on $\mathfrak g_2^*\setminus \{0\}$. In fact it is two if only $d_0$ is nonzero, whereas the first block already has rank $P$ if only $a$ is nonzero.
On the other hand we know $a, L, d_0$ from the first block and $\tau$ from any of the last three. Taking also the columns belonging to $s_j^8$ we recover $\mathbf s$ and hence the whole covector.
This proves injectivity, which by \eqref{eq1.11} amounts to $[\mathfrak g_1, \mathfrak g_1] = \mathfrak g_2$.

We may therefore take the bracket corresponding to $A = (1, 1, 1)$, with integer structure constants, and vary the scalar product alone.
In the $j$-th additional plane we give the two basis vectors squared length $\tfrac 1 {A_j}$. We keep the basis orthogonal and the remaining vectors of length one.
Normalizing the two vectors multiplies each by the square root of the corresponding parameter, so by bilinearity we recover precisely the block $A_j \tau J_2$.

Let $f$ denote the sum of the dimensions of the upper blocks, including that of the first matrix and counting each copy of a repeated matrix separately. Counting also the two bottom axes of each matrix and the three additional planes we get
\begin{equation}\label{eq3.3}
n = f + 4 M + 8, \qquad m = 2 P + k + 3, \qquad Q = f + 4 M + 4 P + 2 k + 14 .
\end{equation}
Of these $f$ upper coordinates, $P$ come from the first matrix. The others depend on $k$ and $M$ alone. In particular $f - P$ is independent of $P$.

\subsection{The choice of scales}

We now explain the choice of the power $13$ in \eqref{eq3.1}.
Given a large time $T$ let $b = T^{-1}$. Consider the region in which $F_2 \asymp b$. Here $|\sigma| \asymp U = b^{1/8}$, and if we further require $|F_1| \lesssim b$ we get
\[
t^{13} = |\sigma|^4 + O(U^6).
\]
In particular $t \asymp H = U^{4/13}$. Furthermore, for fixed $\sigma$ the mean value theorem shows that $t$ lies in an interval of length $O \big(\tfrac{U^6}{H^{12}} \big) = O(HU^2)$.
We use $U$ and $H$ in both kernel estimates. Put
\begin{equation}\label{eq3.4}
\begin{gathered}
b = T^{-1}, \qquad U = b^{1/8}, \qquad H = U^{4/13}, \qquad R = H^{-1}, \\
K = U^{-2}, \qquad W = \frac H K, \qquad w = UW, \qquad \Delta = \frac U H .
\end{gathered}
\end{equation}
In powers of $R$ these quantities are as follows.
\[
\begin{array}{c|ccccccc}
 & b& U& H& K& W& w&\Delta\\ \hline
\text{power of } R&-26&-\frac{13}{4}&-1&\frac{13}{2}&-\frac{15}{2}&-\frac{43}{4}&-\frac 9 4
\end{array}.
\]

To see where the scale $\Delta = \tfrac U H$ enters, compare the radial derivative of $\tfrac{F_1}{b}$ in the $\sigma$ variables with the derivative in $t$.
Their absolute values here are comparable to $\tfrac K U$ and $\tfrac K H$, respectively.
If we vary the common factor of the two components of the phase gradient by order $\tfrac U K$, the first changes by order one and the second by order $\tfrac U H$.
As the oscillator energy $\ell = A \cdot k'$ enters additively in the second component, the upper estimate distinguishes values of $\ell$ at distance $\Delta$.
The precise restrictions are given in Proposition \ref{Prop4.3}.
In the lower estimate we keep this component in an interval of length $U$. Dividing by the size of the derivative then gives the time scale $w = \tfrac{UH}{K}$ in Lemma \ref{Lem5.2}.

To see when the differences of triples at this spacing must lie in a plane, take three lattice vectors of length $O(R)$ with $|A \cdot v| \lesssim \Delta$. Expansion along the normal to the slab bounds their determinant by $O_A(R^2 \Delta)$,
so if this bound tends to zero the determinant, being an integer, vanishes for all large $R$.
With $t^l$ in the first polynomial we would have $t^l \asymp U^4$ and hence $R^{1 - \frac l 4}$ for the ratio of the two scales.
The least integer $l$ giving $R^2 R^{1 - \frac l 4} \to 0$ is therefore $13$, which accounts for both $\Delta = R^{-9/4}$ and $T = R^{26}$.
The square root of $\calP_A(R)$ in the kernel estimates then gives the coefficient $\tfrac 1 {52}$ in \eqref{eq1.9}.

\subsection{The wave kernel estimates}

We denote by $x^{\mathrm{add}}$ the coordinates on the three additional planes and take $\chi$ as in Theorem \ref{Thm1.1}.
Set
\begin{equation}\label{eq3.5}
C_3 = \frac{Q - f - 8}{2} - \frac{2 k + 3 - \frac{20}{13}}{16}.
\end{equation}
Since $Q - d = 2P + k + 3$ and $f - P$ depends only on $k$ and $M$, we have
\[
2 C_3 - d = P + O_{k, M}(1).
\]
In particular, once $k$ and $M$ have been chosen, $C_3 > \tfrac d 2$ for all sufficiently large even $P$.
When the radius is understood we write $\calP_A = \calP_A(R)$. For use in the proof of the upper bound we put
\begin{equation}\label{eq3.6}
\B = b^{f + 8} U^{2 k + 3} H^{-5} \calP_A(R), \qquad
b^{1 - Q} \B = T^{2 C_3 - 1} \calP_A(R).
\end{equation}
For the lower bound we need a thinner slab than in \eqref{eq1.8}. Fix $C_{\mathrm{box}} \ge 2$ and put
\begin{equation}\label{eq3.7}
V_R = \operatorname{span}_{\R}
\{v \in (2 \Z)^3: |v| \le C_{\mathrm{box}} R,\ |A \cdot v| \le R^{-6}\}.
\end{equation}

\begin{theorem}\label{Thm3.1}
Let $\chi$ be as in \eqref{eq1.5}. For every $\eps > 0$ and all sufficiently large $T$ we have
\begin{equation}\label{eq3.8}
A_\chi(T) \lesssim_\eps T^{C_3 - \frac 1 2 + \eps} \sqrt{\calP_A(R)} .
\end{equation}
The constants and the lower bound on time are uniform for $A$ in compact subsets of $(0, \infty)^3$.

For each fixed $A$ one can find constants $0 < c < C$ such that, on putting
\[
E_T = \{(x, z): cT \le r(x, z) \le CT, \quad cR \le |x^{\mathrm{add}}| \le CR\},
\]
we have
\begin{equation}\label{eq3.9}
\sup_{\|h\|_2 = 1} \int_{E_T} |K^\chi_{T, h}(g)| \dd g
 \gtrsim T^{C_3 - \frac 1 2} \sqrt{\calP_A(R)}
\end{equation}
for all large $R$ with $\dim V_R \le 1$. If $A$ has rational direction the bound holds for all large $R$.
\end{theorem}

In Section \ref{Sec4} we prove the upper estimate in the equivalent form $A_\chi(T) \lesssim_\eps T^\eps \sqrt{b^{1 - Q} \B}$. Section \ref{Sec5} is devoted to the proof of \eqref{eq3.9}.
In irrational directions Lemma \ref{Lem6.1} shows that the restriction on the radii in \eqref{eq3.9} does not affect the limsup in \eqref{eq1.8}.

We verify the count in the introduction. Up to a constant factor, $\calP_A(R)$ counts the values of $A \cdot k'$ we can separate at scale $\Delta$.
Let $B'$ be a convex body in $\R^3$ symmetric about zero. For $r \ge 1$ choose a maximal set of lattice points in $rB'$ such that no difference of distinct points lies in $B'$.
The translates of $\tfrac 1 2B'$ about these points have disjoint interiors and lie in $(r + \tfrac 1 2) B'$. By volume comparison there are at most $(2r + 1)^3$ of them.
By maximality the translates of $B'$ about the same points cover all lattice points in $rB'$.
For a translate of $rB'$ subtract one of its lattice points, if any. All the differences lie in $2rB'$.
Thus multiplying either bound in \eqref{eq1.8} by a fixed positive number changes the count by at most a constant factor.

Consider now $k' \in (2 \Z + 1)^3$ with $\tfrac{k'}{R}$ in a given open cube in the positive octant. Of the values $\ell = A \cdot k'$ we retain a maximal set with mutual distances at least $\Delta$.
Intervals of radius $\Delta$ about the values retained cover all the sums. The differences of triples over one such interval are even points in a fixed dilate of the body above, so each interval accounts for $O(R_A(R))$ triples. As their total number is $\asymp R^3$, we get the lower bound.
Conversely we take one triple for each of the values retained and add to it the even points in a sufficiently small fixed dilate of the body in \eqref{eq1.8}.
This gives us $\asymp R_A(R)$ odd triples for each value, all in a fixed enlargement of the box and with no two sets meeting, by the separation of the values.
Thus the number of values retained is comparable to $\calP_A(R)$. Starting with all $|k'| \le rR$ we obtain in the same way the upper bound $O((1 + r)^3 \calP_A(R))$.

We shall have occasion to separate still closer values in proving the lower bound. For this we use \eqref{eq3.7}.
In fact the time integration in \eqref{eq5.8} distinguishes values of $\ell$ down to the scale $R^{-57/4}$, since $\lambda w \asymp \big(\tfrac H b \big) w = R^{57/4}$.
Take the cube for $\tfrac{k'}{R}$ to have diameter less than one, so that the differences of the indices satisfy the length restriction in the definition of the slab. For indices in distinct cosets of $V_R \cap (2 \Z)^3$ it is thus the other restriction that must fail, i.e., the values of $\ell$ differ by more than $R^{-6}$.
We may therefore integrate by parts in time to separate distinct cosets, leaving an oscillatory sum to be estimated on each coset.

\section{The upper bound for the wave kernel}\label{Sec4}

We decompose the kernel dyadically in the central Fourier variables. For each piece Plancherel's theorem reduces the $L^2$ estimate to a bound on the volume of the support after radial enlargement. To pass to $L^1$ we also need to know where the piece can be appreciable in physical space, even when the rank of $J_\mu$ varies.
At the scales $U, H$ we still have to bound three central coordinates simultaneously. As the last two bounds in Proposition \ref{Prop4.3} involve the same value of $A \cdot k'$, we shall need to count the separated values only once in Section \ref{Sub4.6}.

Throughout the argument we allow $A$ to vary in a fixed compact subset $\mathcal K$ of the positive cone, with constants depending on this set, the dimensions and the cutoffs. For example, by continuity and positivity of the norm of the pencil on the product of this set with the unit sphere, we have $\|J_\mu\|_{\HS} \asymp |\mu|$ uniformly.

\subsection{Localization in the central dual}

In computing volumes we use the dilated coordinates $X = bx,\ Z = b^2z$, in which $dg = b^{-Q} \dd X \dd Z$. For any given $\eta > 0$ we allow an enlargement by the factor $B_* = b^{-\eta}$. By linearity we may assume throughout that $\|h\|_2 \le 1$.
For the moment we localize only in the second layer, by means of a smooth cutoff $m_b$ of compact support $S$ in a fixed ball. We denote by $K[m_b]$ the kernel whose partial Fourier transform in this layer is $m_b(\mu)(K^\chi_{T, h})^\mu$. The support may be of arbitrary shape, provided the cutoff satisfies $|\partial^\alpha m_b| \le C_\alpha b^{- |\alpha|}$ for every multiindex $\alpha$.
We take the adjoint $\J^*$ in \eqref{eq1.11} with respect to $\ip{ \cdot }{ \cdot }_\wedge$ on skew matrices and the ordinary scalar product in the central coordinates.
Note that if the pencil is block diagonal, the matrix $D$ in the following lemma may be taken to have the same block structure. Indeed, on setting the off-diagonal blocks equal to zero we leave $\J^*D$ unchanged, and neither $|D|$ nor $|J_\mu D|$ increases.

\begin{lemma}\label{Lem4.1}
Suppose that $\|h\|_2 \le 1$. Then the squared $L^2$ norm of $K[m_b]$ is $O(b |S^+|)$. Its $L^1$ norm outside the set of points $(X, Z)$ for which there exist $\mu \in S$ and a real matrix $D$ satisfying
\begin{equation}\label{eq4.1}
\begin{gathered}
|X| + |D| \lesssim B_*, \qquad |J_\mu X| + |J_\mu D| \lesssim B_*b, \\
D^\tp = -D, \qquad Z = \J^*D
\end{gathered}
\end{equation}
is $O_{L, \eta}(b^L)$ for every $L > 0$. Let $\M = |S^+|$. For any measurable subset $E$ of this region, let $\V$ denote its volume in the coordinates $(X, Z)$. The $L^1$ norm of the kernel on $E$ is at most
\begin{equation}\label{eq4.2}
C \sqrt{b^{1 - Q} \M\V}.
\end{equation}
\end{lemma}

\begin{proof}
By Plancherel's theorem in the central variables the first assertion follows from the second estimate in \eqref{eq2.6}, since the cutoff is bounded. Applying Schwarz's inequality on $E$ and allowing for the change of measure gives \eqref{eq4.2}.
To estimate the kernel outside this region, use \eqref{eq2.4} with $p = \tfrac v b$ and $F = F^\chi_{T, h}$. We restrict the new variable to a compact subinterval of $(0, \infty)$. Take a smooth cutoff equal to one near all points $v = \tfrac{t'}{2 \sqrt E}$, $1 \le t' \le 2$, $E \in \supp \chi$. On the complementary support we have
\[
|\partial_E(t'\sqrt E - vE)| \gtrsim 1 + |v|.
\]
Repeated integration by parts in $E$, with $\|h\|_1 \le 1$, bounds the scalar Fourier factor by $O_L(b^L(1 + |v|)^{-L})$. As in \eqref{eq2.10}, integrate by parts a fixed number of times in $\mu$. The $L^1$ norm of the inner integral then grows at most polynomially in $b^{-1}$ and $1 + |v|$. This step uses the derivative bounds for $m_b$. Taking $L$ large gives any prescribed power of $b$ in the $L^1$ norm of the omitted term. On the fixed interval we use the uniform bound for the Fourier factor and integrate in $v$ against $\tfrac{dv}{2 \pi b}$.

We next determine the directions in which we can integrate by parts in the central Fourier variables. It is important here to distinguish eigenvalues of different sizes.
Denote for the moment by $\lambda_i$ the eigenvalues of $A_\mu = \ii J_\mu$. In an orthonormal basis of eigenvectors we measure perturbations of this matrix by the norm
\begin{equation}\label{eq4.3}
p_\mu(U)^2 = \sum_{i, j} \frac{|U_{ij}|^2}{b^2 + \lambda_i^2 + \lambda_j^2},
 \qquad L_i = b + |\lambda_i|.
\end{equation}
To see that this definition is intrinsic, write \eqref{eq4.3} in the form $p_\mu(U) = |\mathfrak T_\mu^{-1/2} U|$, with the Hilbert-Schmidt norm on the right, where
\[
\mathfrak T_\mu D = b^2 D + A_\mu^2 D + DA_\mu^2 .
\]
Thus $p_\mu$ is independent of the eigenbasis, even at multiple eigenvalues. The positive operator $\mathfrak T_\mu$ preserves real matrices since $A_\mu^2 = -J_\mu^2$. For the full trace product the squared dual norm of $p_\mu$ is
\[
b^2 |D|^2 + |J_\mu D|^2 + |D J_\mu|^2,
\]
with the Hilbert-Schmidt norm, also on real matrices. If $|\mu - \mu_0| \le Cb$, the triangle inequality gives comparable dual norms at $\mu$ and $\mu_0$, hence comparable norms $p_\mu$ and $p_{\mu_0}$.

We shall prove that in any real direction $\xi$ in the central Fourier variables for which $p_\mu(\ii J_\xi) \le b$ we have
\begin{equation}\label{eq4.4}
|\partial_\xi^j\HH_{\frac v b}(\mu, x)|
 \le C_j \exp[-c(b^2 |x|^2 + |J_\mu x|^2)] .
\end{equation}
To this end let $\zeta = 1 - \ii \tfrac v b$ and write $\mathscr D, N_0, C_0$ for the three matrices $D_\zeta, \cosh(\zeta A_\mu), C_\zeta$ in \eqref{eq2.3}. For the argument $A_\mu + U$ denote the resulting matrices by $D', N', C'$. We claim that for complex perturbations satisfying $p_\mu(U) \le \delta b$, with $\delta$ sufficiently small, one has
\begin{equation}\label{eq4.5}
\|D' - \mathscr D\| + \|\mathscr D(N' - N_0)\|
+ \|\mathscr D(C' - C_0) \mathscr D\| \lesssim \delta .
\end{equation}

In applying the holomorphic functional calculus we surround the eigenvalues by discs of a common radius between $\tfrac b 4$ and $\tfrac b 2$, chosen to avoid tangencies. The oriented boundary of their union has length $O(b)$. Consider an arc of this boundary on the circle about $\lambda_r$. The denominators in the resolvent then have absolute values comparable to $d_i = b + |\lambda_i - \lambda_r|$.
Since $|\Rea(\zeta z)|$ is bounded on the arc, we can estimate $D_\zeta$ and $\cosh(\zeta\,\cdot)$ there by $\tfrac{C}{L_r}$ and $C$, respectively. For the first estimate in the range $|\lambda_r| \lesssim b$ we use the identity $D_\zeta(z) = \zeta \int_0^1 \cosh(s \zeta z) \dd s$.
By assumption $|U_{ij}| \lesssim \delta b \max\{L_i, L_j\}$. On expanding the difference of the resolvents in a Neumann series we see that each perturbation after the first contributes at most a factor $C \delta$, since $\tfrac{|U_{ij}|}{d_j} \lesssim \delta$ on our bounded frequency set. For the first perturbation we include the length of the arc in the estimate. In fact, for $L = L_i$ as well as for $L = L_r$ we have $\max\{L_i, L_j\} \le L + d_i + d_j$, so that
\[
\frac{b |U_{ij}|}{d_i d_j} \lesssim \delta \frac{b^2(L + d_i + d_j)}{d_i d_j}
 \le \delta(L + 2 b) \le 3 \delta L .
\]
For $\delta$ small this argument yields uniform convergence even if we replace $U$ by $sU$ for all $0 \le s \le 1$. Thus no eigenvalue can cross the contour in the course of the perturbation.
For $D' - \mathscr D$ the bound $\tfrac{C}{L_r}$ on the arc cancels the factor $L_r$, whereas for $\mathscr D(N' - N_0)$ we use the fact that the multiplier on row $i$ is bounded by $\tfrac{C}{L_i}$. Summing over the arcs gives the first two estimates in \eqref{eq4.5}.

Since $\|\mathscr D^{-1}\| \le 1$, the first estimate gives $\|(D')^{-1}\| \le 2$ for small perturbations. To deduce the last estimate we write
\[
\mathscr D(C' - C_0) \mathscr D
 = [\mathscr D(N' - N_0) - N_0(D' - \mathscr D)](D')^{-1} \mathscr D .
\]
The last factor $(D')^{-1} \mathscr D = I + (D')^{-1}(\mathscr D - D')$ is bounded, which proves the remaining estimate in \eqref{eq4.5}.

We now apply these estimates with $U = z \ii J_\xi$, $|z| \le \delta$. Throughout this disc $D'$ is invertible, so we can choose a bounded holomorphic branch of the reciprocal square root of its determinant by prescribing the value at the centre. On the real diameter we then recover, by continuity, the product occurring in the heat kernel formula.
The use of the two outside factors in the last estimate of \eqref{eq4.5} is now apparent. In the quadratic form we incur an error of at most $C \delta |\mathscr D^{-1} x|^2$, as $\mathscr D$ is symmetric under transposition. This is a small multiple of the real part in \eqref{eq2.8} if the perturbation is sufficiently small. Consequently we retain Gaussian decay throughout the disc. Since $|D_\zeta(\lambda_i)| \lesssim \tfrac 1 {L_i}$ gives $|\mathscr D^{-1} x| \gtrsim b |x| + |J_\mu x|$, we need only apply Cauchy's integral formula at the centre to obtain \eqref{eq4.4}.

We can use a single direction of integration by parts throughout a sufficiently small box. Take a smooth partition of unity on $O(b^{-m})$ boxes of diameter $O(b)$, with the derivative bounds imposed on the original cutoff. In each box meeting the support fix $\mu_0$ in the intersection. By local comparability of the norms $p_\mu$, \eqref{eq4.4} holds throughout the box, with a change of constants, for every direction satisfying $p_{\mu_0}(\ii J_\xi) \le b$.
In any such direction we have $|\xi| \lesssim b$, by injectivity of the pencil and boundedness of the covectors, so that the derivatives of the cutoffs are bounded at each fixed order. We may also use the chosen covector in the Gaussian since its quadratic form is comparable to $|X|^2 + \tfrac{|J_{\mu_0} X|^2}{b^2}$ throughout the box. To measure the gain from integration by parts we introduce the quantity
\[
\Lambda_{\mu_0}(Z) = b^{-2} \sup_{p_{\mu_0}(\ii J_\xi) \le b} |\xi \cdot Z|.
\]
For each fixed central vector we integrate by parts in a direction attaining the supremum, taking absolute values instead if $\Lambda_{\mu_0}(Z) < 1$. This bounds the contribution of the box by
\[
C_j b^{-1} e^{-c(|X|^2 + \frac{|J_{\mu_0} X|^2}{b^2})}
(1 + \Lambda_{\mu_0}(Z))^{-j}.
\]
To see that we have integrable decay in the central variables for sufficiently large orders, recall that $c |\xi| \le p_{\mu_0}(\ii J_\xi) = p_{\mu_0}(J_\xi) \le C \tfrac{|\xi|}{b}$ for bounded covectors by \eqref{eq4.3} and injectivity. The ball of radius $cb^2$ is thus contained in the set over which we take the supremum, whence $\Lambda_{\mu_0}(Z) \gtrsim |Z|$.
For the sharper localization in the lemma suppose now that $\Lambda_{\mu_0}(Z) \le B_*$. By homogeneity the functional $J_\xi \mapsto \xi \cdot Z$ on the real image of $\J$ then has norm at most $bB_*$ with respect to $p_{\mu_0}$.
By Hahn-Banach we extend this functional to all real matrices with the same bound. Since we represent the extension using half the trace product, the representing matrix has dual norm at most $2bB_*$ relative to the full trace product.
Transposition preserves this norm, so taking the skew part cannot increase it. For a block diagonal pencil we may also drop the off-diagonal blocks. Both operations preserve the pairing with every $J_\xi$ and hence give a matrix $D$ as in \eqref{eq4.1}.

Consequently, outside the region described in \eqref{eq4.1}, either the Gaussian gives arbitrary inverse powers of $B_*$ or we have $\Lambda_{\mu_0}(Z) > B_*$. In the second case we keep the integrable factor $(1 + c |Z|)^{-m - 1}$ and gain $O_j(B_*^{-j + m + 1})$. We may therefore gain as many powers of $B_*^{-1}$ as we please. This suffices to sum over the boxes and to take care of the factor $b^{-1}$ and the Jacobian $b^{-Q}$.
\end{proof}

\subsection{Dyadic decomposition and the first block}

In what follows we use $\lesssim_{B_*}$ to allow a fixed power of $B_*$, the exponent of which may depend on the dimensions but is independent of $\eta$. We shall denote by $C(k, M)$ exponents which are independent of $P$ and, when working in normalized variables, by $C$ exponents independent of $k, M, P$.

In view of \eqref{eq2.5} and the injectivity of the pencil we may assume, after insertion of a smooth cutoff, that $\mu$ ranges over a fixed ball. We subdivide this ball according to the dyadic scales
\begin{equation}\label{eq4.6}
\begin{split}
\alpha& \asymp \max\{b, |a|\}, \qquad u \asymp \max\{b, |\mathbf s|\}, \\
U_1 \ge U_2& \quad \text{for the singular values of $L$ with lower cutoff $\alpha$}, \\
\lambda_i& \asymp \max\{b, s_{\min}(M_i)\} \quad (i = 0, 1, 2), \qquad
l = \max\{\lambda_1, \lambda_2\}.
\end{split}
\end{equation}
We let the scales in \eqref{eq4.6} run from $b$ to $1$, including the rest of the bounded range in the last interval. By homogeneity the comparisons remain valid up to constants on the enlarged set $S^+$ of Lemma \ref{Lem4.1}. The first interval $\alpha \asymp b$ includes $a = 0$.

As the ordered singular values need not be smooth where two of them agree, we describe our choice of cutoffs. For scalar and vector variables we apply the usual dyadic partitions to $(b^2 + |\cdot|^2)^{1/2}$. For the least singular values we use instead
\[
\big(\tr[(M_i^\tp M_i + b^2 I)^{-1}] \big)^{-1/2}.
\]
For the two singular values of $L$ we take the square root of the trace of $L^\tp L + (a^2 + b^2) I_2$ and the reciprocal square root of the trace of its inverse. Each trace is comparable to its largest summand, giving the required scales. To apply the preceding lemma we must also bound the Cartesian derivatives of the cutoffs of order $j$ by $C_j b^{-j}$.
To estimate the relative change in the trace of the inverse, we write $B'$ for the matrix to be inverted at a real point and vary the coordinates in a complex ball of radius $c b$, taking transposes without conjugation. The increment of the matrix, multiplied on both sides by $(B')^{-1/2}$, has norm $O(c)$. Indeed for the linear terms we use $\|M_i(B')^{-1/2}\| \le 1$ on one side and $\|(B')^{-1/2}\| \le b^{-1}$ on the other, and for the quadratic term the latter estimate twice. Expanding the inverse in a Neumann series gives the same bound for the relative change of its trace by positivity of $(B')^{-1}$.
The desired derivative estimates now follow from Cauchy's inequalities and the chain rule, the argument for $L$ being the same on adjoining the block $aI$.

Since each scale in \eqref{eq4.6} admits only logarithmically many choices, it suffices to show that $\M\V \lesssim_{B_*} \B$ for a single dyadic piece. To locate its kernel we may subdivide the piece further into a number of sets polynomial in $b^{-1}$, in view of the rapid decay in Lemma \ref{Lem4.1}. On the union of the resulting regions in physical space we apply \eqref{eq4.2} to the full dyadic piece.

For the first block write $\Omega = Z_{d_0}$ and let $\M_0$ denote the volume of the projection of $S^+$ onto $(a, L, d_0)$. In physical space let $\V'_0$ denote the volume of the projection of the set in \eqref{eq4.1} onto $(X_0, Z_L, \Omega)$, where $X_0$ is the horizontal component for $M_0$.
With our convention of using half the trace product, $Z_L$ is the upper right submatrix of the first diagonal block $D^{(0)}$ of $D$ and $\Omega$ its entry in position $(P + 1, P + 2)$. The omission of the coordinate dual to $a$ from this projection is intentional. All the large blocks contribute to it.

\begin{lemma}\label{Lem4.2}
In the range $\alpha \lesssim b$ we have $\M\V \lesssim_{B_*} b^{2P - 2}$. In the range $|a| \asymp \alpha$ we have the estimate
\begin{equation}\label{eq4.7}
\M_0 \V'_0 \lesssim_{B_*}
b^{P + 1} \alpha^{P - 4} \left(\frac{b}{\lambda_0}\right)^{2 P + 2}.
\end{equation}
\end{lemma}

\begin{proof}
Consider first the longer of the two columns of $L$. Its length is bounded by $C U_1$ and is at least $\tfrac 1 {\sqrt2}$ times the largest singular value. Since the product of the two singular values is the area of the parallelogram spanned by the columns, the components of the shorter column perpendicular and parallel to the longer one are of lengths $O(U_2)$ and $O(U_1)$, respectively. Integrating with respect to the shorter column first we find that the volume in the $L$ variables is at most $C U_1^{P + 1} U_2^{P - 1}$.
Applying $M_0$ to a unit vector in the upper subspace annihilated by $L^\tp$ also gives $\lambda_0 \lesssim \alpha$.

Suppose $\alpha \lesssim b$. The top rows in \eqref{eq4.1} give $|L D^{(0)}_{\mathrm{bottom},*}| \lesssim B_*\alpha$. By skew symmetry the columns of $Z_L$ in a right singular basis of $L$ have lengths $O(B_*\tfrac{\alpha}{U_i})$. Below the cutoff use the size bound for $D^{(0)}$.
It follows that the singular values of $Z_L$, taken in decreasing order, are at most constant multiples of $B_*\tfrac{\alpha}{U_2}, B_*\tfrac{\alpha}{U_1}$, respectively. Applying the preceding volume estimate once more, now to these columns, we see that the product of the two volumes is bounded by $C_{B_*} \alpha^{2P} \big(\tfrac{U_1}{U_2} \big)^2 \lesssim_{B_*} \alpha^{2P - 2}$. For the remaining coordinates we need only use boundedness up to powers of $B_*$.

We turn to the case $|a| \asymp \alpha$. To bound the volume in the central dual it remains to show that $|D_0| \lesssim \lambda_0 \alpha^{-2}$.
For $D_0 \ne 0$ the block inverse formula bounds $\|M_0^{-1}\|$ by
\[
C \left(\alpha^{-1} + \frac{\alpha^{-2}}{|D_0|}\right).
\]
If $\lambda_0\ll \alpha$ with sufficiently small implicit constant, the norm is at least a constant times $\tfrac 1 {\lambda_0}$ even below the cutoff, so we may absorb the first term. Otherwise we use $|D_0| \lesssim \alpha^{-1}$.
The resulting bound on the range of $d_0$ gives
\begin{equation}\label{eq4.8}
\M_0 \lesssim U_1^{P + 1} U_2^{P - 1} \lambda_0 \alpha^{-2}.
\end{equation}

We now estimate the corresponding volume in physical space. Write $R_0 = \tfrac{b}{\lambda_0},\ \rho_0 = \tfrac{b}{\alpha}$. We observe first that $X_0, D^{(0)}$ are both $O(B_*R_0)$, by \eqref{eq4.1} and the size estimates in the case of a singular value below the cutoff. We can improve this estimate on a subspace of codimension at most two. Indeed, for every vector $v$ in the upper subspace we have $|M_0 v| \ge |a| |v|$, so that all but at most two singular values are $\gtrsim \alpha$ by the minimax principle. Recall also that the singular values occur in pairs, by skew symmetry.
If $\lambda_0$ is sufficiently small in comparison with $\alpha$ we denote by $\Pi$ the orthogonal projection onto the plane corresponding to the two smallest singular values. It commutes with $M_0$. In the remaining case put $\Pi = 0$.
When $\Pi \ne 0$ the singular values on the orthogonal complement of this plane are $\gtrsim \alpha$. Hence by \eqref{eq4.1}, both $(I - \Pi) X_0$ and $(I - \Pi) D^{(0)}$ are bounded by $CB_*\rho_0$. For $\Pi = 0$ we obtain the same conclusion on observing that $R_0 \lesssim \rho_0$ even at the smallest scale $b$. The estimate for $D^{(0)}(I - \Pi)$ follows by skew symmetry. Thus, writing $E' = D^{(0)} - \Pi D^{(0)} \Pi$ and using commutativity, we have
\[
|X_0 - \Pi X_0| + |E'| \lesssim B_*\rho_0, \qquad
|M_0 E'| \lesssim B_*b .
\]
In particular, on considering the top rows we obtain $|L E'_{\mathrm{bottom},*}| \lesssim B_* b$ and $|L D^{(0)}_{\mathrm{bottom},*}| \lesssim B_*\alpha R_0$.

In a right singular basis of $L$ multiply the columns of $Z_L$ by $c_i = \tfrac{U_i}{\alpha}$. The rescaled matrix has norm $O(B_*R_0)$ and replacing $D^{(0)}$ by $\Pi D^{(0)} \Pi$ gives an error of $O(B_*\rho_0)$. Below the cutoff use the bounds before rescaling.
We must allow for the fact that the basis varies. To this end take an $\alpha$-net in $O(2)$ consisting of $O(\alpha^{-1})$ points. Denote the matrix of right singular vectors by $O$ and choose a nearest point $\widetilde O$ of the net. With $C_L = \diag(c_1, c_2)$ we have
\[
\|C_L^{-1} O^\tp \widetilde O C_L - I\|
 \lesssim \alpha \frac{U_1}{U_2} \lesssim 1.
\]
We may therefore replace $O$ by $\widetilde O$ before rescaling, at the expense of a constant in both estimates. We make the same orthogonal change in the two bottom coordinates of $X_0$, multiplying $\Omega$ by the determinant of this change of basis.

Put $Y = \Pi X_0 = (Y', \beta_1, \beta_2)$ and $D' = \Pi D^{(0)} \Pi$ in the new coordinates. Write $B_i'$ for the upper part of the column of $D'$ corresponding to the bottom axis $i$ and let $\Omega' = D'_{P + 1, P + 2}$. Now $Y$ and $D'$ are supported on the same plane. Hence, if we identify skew matrices with exterior forms, $Y\wedge D' = 0$. Taking one upper and both bottom indices in this identity we obtain
\[
C' = [Y', c_1 B_1', c_2 B_2'], \quad
w' = (\Omega', \beta_2, -\beta_1)^\tp, \quad T_c = \diag(1, \frac 1 {c_1}, \frac 1 {c_2})
 \quad \Longrightarrow \quad C'T_cw' = 0 .
\]
The columns of $C'$ lie in the projection of the same plane onto the upper subspace. In particular $\rank C' \le 2$. Recall also that the original transformed data, arranged in the same way as a $P \times 3$ matrix and a triple, differ from $C', w'$ by only $O(B_*\rho_0)$.

We must approximate a direction and its image under the diagonal map simultaneously. For $\delta = \tfrac{\rho_0}{R_0} < 1$ we claim that the pairs $(\omega, \tfrac{T_c \omega}{|T_c \omega|})$, $\omega \in S^2$, can be covered by $O(\delta^{-2})$ products of two balls of radius $C \delta$ with a constant independent of $c_i$. In particular we need no bound for the ratio of the largest to the smallest diagonal entry. To see this cut the sphere by the great circles
\[
\omega_i = t_0 \omega_j, \qquad
(T_c \omega)_i = t_0(T_c \omega)_j \qquad (i \ne j)
\]
where $t_0$ ranges over a mesh in $[-1, 1]$ of step at most $\delta$ with $O(\delta^{-1})$ points, including $0, \pm 1$. Each circle we add to $r$ distinct circles gives rise to $O(1 + r)$ new arcs and faces, since there are at most $2r$ points of intersection with the previous circles. Counting also the cells of lower dimension we obtain $O(\delta^{-2})$ cells in all. On each of these divide each vector by one of its components of largest modulus. By the choice of the mesh we can keep the same component throughout the cell. The signs are fixed and the quotients vary by at most $\delta$. Normalization of the two vectors gives the desired covering.

If $w' \ne 0$ choose the pair given by $\omega = \tfrac{w'}{|w'|}$. For $w' = 0$ we may choose any unit vector in the kernel of $C'$ for the second direction, and for the first direction take its inverse image under $T_c$, normalized to have length one. We thus obtain a pair of centres $(u, v)$ at distance $O(\delta)$ from the respective directions.
Since $\|C'\| + |w'| \lesssim B_*R_0$, it follows that
$\operatorname{dist}(w', \R u) + |C'v| \lesssim B_*\delta R_0 = B_*\rho_0$.
The same inequality, with a change of constant, holds before projection. Hence for each fixed pair of centres the set of possible triples has volume $O_{B_*}(R_0 \rho_0^2)$. Completing $v$ to an orthonormal basis we see that the corresponding set of matrices has volume $O_{B_*}(\rho_0^P R_0^{2P})$. On summing over the $O\bigl((R_0/\rho_0)^2\bigr)$ pairs we obtain $O_{B_*}(\rho_0^P R_0^{2P + 3})$.
When $\rho_0 \gtrsim R_0$ each of the $3P + 3$ rescaled entries is $O(B_*R_0)$. This suffices since $R_0^{3P + 3} \lesssim \rho_0^P R_0^{2P + 3}$. The Jacobian of the change of scale in the columns is $\big(\tfrac{U_1U_2}{\alpha^2} \big)^P$. Returning to the original variables and summing over the net in $O(2)$ we obtain
\[
\V'_0 \lesssim_{B_*} \alpha^{-1}
\left(\frac{\alpha^2}{U_1 U_2}\right)^P
\rho_0^P R_0^{2 P + 3}.
\]
Multiplying by \eqref{eq4.8} and using $\tfrac{U_1}{U_2} \lesssim \alpha^{-1}$ and $\lambda_0 R_0 = b$ gives \eqref{eq4.7}.
\end{proof}

\subsection{Reduction to the scales of the repeated blocks}\label{Sub4.3}

By \eqref{eq3.6} the bound in Lemma \ref{Lem4.2} for $\alpha \lesssim b$ already gives \eqref{eq3.8} as soon as
\[
2 P - 2 > f + 8 + \frac{2 k + 3}{8},
\]
since $f - P$ is fixed before we choose $P$ and $\calP_A \gtrsim 1$.
We are thus reduced to the case $|a| \asymp \alpha$. For $i = 1, 2$ denote by $Y_i \in \R^{2M}$ the vector obtained by collecting the bottom components of $X$ in all the copies of $M_i$.
We subdivide the set in \eqref{eq4.1} according to the dyadic sizes $y_i$ of $|Y_i|$ from $b$ to $1$, including lengths below $b$ in the first interval and above $1$ in the last. All $O((1 + |\log b|)^2)$ pairs admit the same $L^2$ estimate in \eqref{eq4.2}. On each resulting set,
\begin{equation}\label{eq4.9}
y_i \lesssim B_* \frac{b}{\lambda_i}, \qquad
|D_0| \lesssim \alpha^{-2} \lambda_0, \qquad
|a F_1| + |a F_2| \lesssim \alpha^{-32} l .
\end{equation}
The first bound follows from \eqref{eq4.1} if the least singular value is at least $b$ and from $|X| \lesssim B_*$ otherwise. The second follows from the analysis of the first block. For the third, the triangular chains have order at most fourteen, so the inverse of the upper block has norm $O(\alpha^{-14})$, and for $aF_i \ne 0$ the block inverse formula gives
\[
\lambda_i^{-1} \lesssim \|M_i^{-1}\|
 \lesssim \alpha^{-14} + \frac{\alpha^{-28}}{|aF_i|}.
\]
If $\lambda_i \le c \alpha^{14}$ and $c$ is sufficiently small we can absorb the first term. In the remaining case we use $|aF_i| \lesssim \alpha^{-14}$, which follows from the degree of the polynomial. In either case we have $|aF_i| \lesssim \alpha^{-28} \lambda_i$. We have taken the exponent $32$ somewhat larger so as to include the estimates for the graph maps which follow.

The preceding bound on the inverse also tells us how closely the horizontal coordinates follow the graphs of the maps introduced in the construction. In one copy write $Y$ for the bottom vector and $D^{(i)}$ for the corresponding diagonal block of the skew matrix in \eqref{eq4.1}. Solving the top rows in \eqref{eq4.1} costs a factor $O(\alpha^{-14})$ and gives the first of the two approximations
\begin{equation}\label{eq4.10}
\begin{aligned}
X_{\mathrm{top}} &= G_iY + O(B_*b \alpha^{-32}), \\
D^{(i)} &= \binom{G_i}{I} D^{(i)}_{\mathrm{bottom},\mathrm{bottom}}
\binom{G_i}{I}^{\!\tp} + O(B_*b \alpha^{-32}).
\end{aligned}
\end{equation}
For the second estimate we solve the equations column by column and then, by skew symmetry, on the bottom rows, losing at most one more factor $O(\alpha^{-14})$. The argument applies also to the first block with graph map $G_0$. Being polynomials of degree at most fourteen, these maps are $O(\alpha^{-14})$ together with their first derivatives in the normalized variables.
To see what this implies for the central coordinates, write $B_i = \binom{G_i}{I}$. Since the top rows of $M_iB_i$ and the bottom rows of $dB_i$ vanish, the two terms involving derivatives of the graph map drop out and we obtain
\[
B_i^\tp (dM_i) B_i = d(B_i^\tp M_iB_i).
\]
Pairing the differential of the Schur complement on the right with the bottom skew matrix, we sum over the copies. Since the polynomials in \eqref{eq3.1} have radial gradients in $\sigma$, it follows that $Z_{\mathbf s}$ lies within $O(B_*b \alpha^{-32})$ of the line through the origin and $\sigma$. At $\sigma = 0$ the main term vanishes and we may use any line through the origin.

The dual variables omitted from $\M_0$ contribute at most $C u^k$. For the spatial estimate we cover $|\sigma| \lesssim \tfrac{u}{\alpha}$, $|t| \lesssim \tfrac 1 {\alpha}$ by a grid of mesh $b$ with at most $C'\alpha^{-k - 1} \big(\tfrac u b \big)^k b^{-1}$ cells. In \eqref{eq4.10} and the gradient formula for $Z_{\mathbf s}$ the derivative estimates and the bound $C B_*$ on the skew matrices allow us to use cell centres with errors of the same order.
For fixed bottom coordinates we get a factor of at most $(b \alpha^{-32})^{f - P}$ from the top coordinates in the repeated blocks. The components of $Z_{\mathbf s}$ transverse to the line contribute at most $(b \alpha^{-32})^{k - 1}$, in both cases up to powers of $B_*$. The bottom coordinates themselves contribute $O_{B_*}((y_1 y_2)^{2M})$. We shall use the bound $(y_1y_2)^M \big(\tfrac b l \big)^M$, again up to powers of $B_*$, which follows on observing that the smaller radius is $O_{B_*} \big(\tfrac b l \big)$. For the remaining variables we apply the size estimates in \eqref{eq4.1}. Taking account also of \eqref{eq4.7} we find that the total exponent of $b$ is $P + 1 + (f - P) + (k - 1) - k - 1 = f - 1$. Thus
\begin{equation}\label{eq4.11}
\M\V \lesssim_{B_*}
b^{f + 2} \alpha^{P - C(k, M)} \left(\frac{b}{\lambda_0}\right)^{2 P + 2}
u^{2 k} b^{-3} \left(\frac b l\right)^M(y_1 y_2)^M .
\end{equation}

Note the origin of the loss in powers of $\alpha^{-1}$. Besides \eqref{eq4.7} we have used the grid in $(\sigma, t)$ and the estimates of the widths of the $f - P$ upper and $k - 1$ transverse coordinates. In particular this loss is independent of $P$.

We now show how the large multiplicities of the blocks enable us to dispense with a number of ranges. We fix $\eta_0 > 0$ before choosing $k, M, P$, and postpone the choice of $\eta$ until the dimensions have been fixed. We claim that it suffices to consider
\begin{equation}\label{eq4.12}
\alpha \ge b^{\eta_0}, \qquad u \ge U b^{\eta_0}, \qquad
\lambda_0, l \le b^{1 - \eta_0}, \qquad y_1, y_2 \ge b^{\eta_0}.
\end{equation}
Indeed, on the complement we may use \eqref{eq4.11} and the lower bound $\B \gtrsim b^{f + 8} U^{2k + 3}$ to obtain
\[
\frac{\M\V}{\B} \lesssim_{B_*}
 b^{-9} U^{-3} \Big(\frac u U \Big)^{2 k}
 \alpha^{P - C(k, M)} \Big(\frac{b}{\lambda_0} \Big)^{2 P + 2} \Big(\frac b l \Big)^M(y_1 y_2)^M .
\]
Suppose first that $u < U b^{\eta_0}$. We may then estimate $\big(\tfrac u U \big)^{2k}$ by $b^{2k \eta_0}$, which takes care of $b^{-9} U^{-3}$ for large enough $k$. In the remaining cases we estimate $u$ by one, with a loss of at most $b^{-9} U^{-2k - 3}$. If $l > b^{1 - \eta_0}$ or if $y_i < b^{\eta_0}$ for some index, the gain is $b^{M \eta_0}$. If $\alpha < b^{\eta_0}$ or $\lambda_0 > b^{1 - \eta_0}$ the gain is at least $b^{(P - C(k, M)) \eta_0}$. Hence, having fixed $\eta_0$ and $k$, we need only take $M$ sufficiently large and subsequently $P$ sufficiently large. Here we have used again that $C(k, M)$ does not depend on $P$.

To describe the relations between the various scales in the remaining region we put
\begin{equation}\label{eq4.13}
D_1 = B_*\alpha^{-1} \left(\frac{\lambda_0}{b}\right) \left(\frac l b\right) \frac{\max\{1, \frac U u\}}{y_1 y_2}.
\end{equation}
Throughout the remainder of the proof of \eqref{eq3.8} the symbols $O_{D_1}$ and $\lesssim_{D_1}$ allow a factor bounded by $C'D_1^C$, where $C$ can be taken independent of $k, M, P$. Observe that the factors in $D_1$ are bounded away from zero. Moreover on the region in \eqref{eq4.12}, if $\eta < \eta_0$, we have $D_1 \lesssim b^{-7 \eta_0}$. Thus $D_1^C b^\delta = o(1)$ provided $7C \eta_0 < \delta$. Only finitely many conditions of this kind will be imposed on $\eta_0$.

Since $u \ge U b^{\eta_0} \gg b$, we now have $|\mathbf s| \asymp u$ and $|\sigma| \asymp \tfrac{u}{\alpha}$. Using the second of the polynomials in \eqref{eq3.1} together with \eqref{eq4.9} we obtain
\[
|\sigma|^8 = \frac{|aF_2|}{|a|} \lesssim \alpha^{-33} l .
\]
Recalling that $U^8 = b$ and $D_1 \gtrsim \alpha^{-1} \tfrac l b \max\{1, \frac U u\}$, we obtain
\begin{equation}\label{eq4.14}
D_1^{-1} \lesssim \frac{|\sigma|}{U}
 \lesssim \alpha^{-33/8} \left(\frac l b\right)^{1/8} \lesssim D_1^5,
 \qquad
\frac u U \lesssim \alpha^{-25/8} \left(\frac l b\right)^{1/8} .
\end{equation}
Using the first polynomial instead, we divide the bound for $aF_1$ in \eqref{eq4.9} by $|a| |\sigma|^2$. This gives the first of the three estimates
\begin{equation}\label{eq4.15}
|t^{13} - |\sigma|^4| \lesssim_{D_1} U^6, \qquad
D_1^{-1} \lesssim \frac t H \lesssim D_1^2, \qquad
|t - |\sigma|^{4/13}| \lesssim_{D_1} W .
\end{equation}
Indeed the error relative to $|\sigma|^4$ in the first estimate is $O_{D_1}(U^2) = o(1)$, so we necessarily have $t > 0$. Since $H^{13} = U^4$ we get $\tfrac t H \asymp \big(\tfrac{|\sigma|}{U} \big)^{4/13}$, and the asserted bounds on $\tfrac t H$ follow by \eqref{eq4.14}. To obtain the last estimate apply the mean value theorem and recall that $U^6H^{-12} = W$.

We may assume $a > 0$. The partial Fourier transform of the heat kernel with pole at the origin is even in the covector, so we can reverse the signs of both the covector and the central variable. For fixed $a$ the volume in $\mathbf s$ is $O(u^k)$. For fixed $a, \mathbf s$ the interval in $\tau$ has length $O_{D_1}(W)$. This gives volume $O_{D_1}(u^k W)$ even after radial enlargement since dilation preserves the normalized coordinates. On the $j$-th additional plane we also have $|X^{\mathrm{add}}_j| \lesssim_{D_1} \tfrac b H$ by \eqref{eq4.1}.

In estimating the kernel outside the region of interest we subdivide the support further in $\Theta, \sigma, t$ by means of smooth cutoffs of widths
\begin{equation}\label{eq4.16}
b \alpha^{-2}, \qquad b \alpha^{-2}, \qquad \frac b u .
\end{equation}
The normalized coordinates have Cartesian derivatives of order $j \ge 1$ bounded by $O_j(\alpha^{-j - 1})$. By \eqref{eq4.12} through \eqref{eq4.14} we have $\tfrac{u}{\alpha^2} = O_{D_1}(U) = o(1)$ for small $\eta_0$. Since $\alpha \gtrsim b$, division by the respective widths gives $O_j(b^{-j})$. The chain rule now gives the bounds in Lemma \ref{Lem4.1}.
One must take some care here with the width of the last interval. Since the off-diagonal blocks vanish for $\sigma = 0$, we have $\partial_t G_i = O(|\sigma|)$ for small normalized variables. The change in the graph due to this interval is therefore harmless since $|\sigma|\tfrac b u \lesssim \tfrac{b}{\alpha}$. Thus we may evaluate both of the last two variables in the horizontal estimate of \eqref{eq4.10} at the cell centres. In the gradients determining $Z_{\mathbf s}$ we replace only $\sigma$ by the centre of its cell. For every fixed $t$ the resulting gradients are radial, so the vector lies within $O(B_*b \alpha^{-32})$ of the line through the origin and the centre of the cell in $\sigma$.

For the first block there is a relation between two central coordinates which we have not yet used. At the covector in \eqref{eq4.1} the upper right block of $M_0D^{(0)}$ gives $aJ_PZ_L + \Omega LJ_2 = O(B_*b)$. Multiplication on the left by $-\tfrac{J_P}{a}$, in view of $-J_P \Theta J_2 = \nabla h_0(\Theta)$, gives $Z_L = -\Omega \nabla h_0(\Theta) + O(B_*\tfrac{b}{\alpha})$. As $|\Omega| \lesssim B_*$ and $\nabla h_0$ is linear, we may use the first width in \eqref{eq4.16} to conclude that
\begin{equation}\label{eq4.17}
Z_L = -\Omega \nabla h_0(\Theta) + O(B_*b \alpha^{-2})
\end{equation}
for every $\Theta$ in the cell of this covector.

Consider first the case $|\Omega| < b^{2/3}$. Here we apply the identity just before \eqref{eq4.17} at the covector in question. Taking account of $|\Theta| \lesssim \alpha^{-1}$ we obtain
\[
|Z_L| \lesssim \frac{|\Omega| + B_*b}{\alpha}
 \lesssim B_*b^{\frac 2 3 - \eta_0}
\]
uniformly in $\Theta$ throughout the dyadic piece. Thus the $2P$ coordinates of $Z_L$ alone suffice to give $\M\V \lesssim_{B_*} b^{(4/3 - 2\eta_0)P}$. Since $f - P$ does not depend on $P$, we obtain \eqref{eq3.8} in this case by taking $P$ sufficiently large.
On the remaining region let $\Theta^\circ$ be the solution of $Z_L = -\Omega \nabla h_0(\Theta^\circ)$. The Hessian of $h_0$ is constant and nonsingular, so there is exactly one such point. We shall show that
\begin{equation}\label{eq4.18}
\begin{split}
|\Theta^\circ - \Theta|& \lesssim_{D_1} \frac{b}{|\Omega|}, \\
|(\Theta^\circ - \Theta) \cdot Z_L + (h_0(\Theta^\circ) - h_0(\Theta)) \Omega|
& \lesssim_{D_1} \frac{b^2}{|\Omega|}.
\end{split}
\end{equation}
For the first inequality we use the invertibility of the Hessian. If $e = \Theta^\circ - \Theta$, the expression in the second absolute value is exactly $-\Omega h_0(e)$, as one sees by expanding at $\Theta^\circ$. Since $\tfrac{b}{|\Omega|} \le b^{1/3}$, the first error and the quotient of the second by $b$ are both bounded by $C'D_1^C b^{1/3} = o(U)$, provided $7C \eta_0 < \tfrac 5 {24}$. In this way we have obtained from the central coordinates a single point $\Theta^\circ$ which is independent of the choice of the cell in $\Theta$.

\subsection{The small spectral planes}\label{Sub4.4}

Divide each large block by $a > 0$. In each block the frequencies near zero belong to a single spectral plane. We use a signed frequency there and call the other positive frequencies of the normalized matrix high frequencies.

For the first block put $\delta = \tfrac{d_0}{a}$, $h = h_0(\Theta)$ and $z = \tfrac{D_0}{a} = \delta - h$. When $z = 0$, the kernel is the graph of $G_0 = J_P \Theta$. Restricting to the upper subspace we see that all the high frequencies are at least one. Write $E$ for the inclusion of the bottom coordinate plane and $\Pi$ for orthogonal projection onto the small spectral plane. With this notation the ordered orthonormal frame
\[
\Pi E(E^\tp\Pi E)^{-1/2}
 \quad \text{equals} \quad
\binom{G_0}{I}(I + \Theta^\tp \Theta)^{-1/2} \quad \text{at } z = 0 .
\]
In this frame the compression of $\tfrac{M_0}{a}$ is of the form $sJ_2$, with $s = f_0(\Theta, z)$. Observe that at $z = 0$ the terms in which we differentiate the frame drop out, since the frame spans the kernel there. Thus, using the identity $B^\tp J_2B = (\det B) J_2$ for any matrix $B$ of order two, we find $\partial_z f_0(\Theta, 0) = \det(I + \Theta^\tp \Theta)^{-1/2} \gtrsim \alpha^2$.

To estimate derivatives of the frame we form the Riesz projection of $\ii \tfrac{M_0}{a}$ by integrating the resolvent on the circle about zero of radius $\tfrac 1 2$. At $z = 0$ the resolvent is uniformly bounded on this circle. In a complex ball of radius $c \alpha^3$ about such a real point the normalized matrix changes by $O(c \alpha^2)$ since $|\Theta| \lesssim \alpha^{-1}$. By the Neumann series the same holds for $\Pi$. At the centre the least eigenvalue of the Gram matrix $B = E^\tp\Pi E = (I + \Theta^\tp \Theta)^{-1}$ is $\gtrsim \alpha^2$. For $c$ small enough the change in the Gram matrix thus has norm less than half this lower bound, so that the formula
\[
B^{-1/2} = \frac 1 {\pi} \int_0^\infty r^{-1/2}(rI + B)^{-1} \dd r
\]
extends the inverse square root analytically with norm $O(\alpha^{-1})$.
Taking transposes without conjugation as before, we see that the frame and $\tfrac{M_0}{a}$ have norms $O(\alpha^{-1})$ and $O(\alpha^{-2})$, respectively, whence $f_0 = O(\alpha^{-4})$.

We wish to use the signed frequency as one of our coordinates. For this purpose we solve explicitly for $\delta$. Using $(J_P - \ii sI)^{-1} = -\tfrac{J_P + \ii sI}{1 - s^2}$ and $\Theta^\tp J_P \Theta = hJ_2$ we see that the Schur complement in $\tfrac{M_0}{a} - \ii sI$ equals
\[
\left(\delta - \frac{h}{1 - s^2}\right) J_2 - \ii s \left(I + \frac{\Theta^\tp \Theta}{1 - s^2}\right).
\]
Setting the determinant equal to zero and using the sign of $\partial_z f_0(\Theta, 0)$ to choose the branch we obtain
\[
\delta(s) = \frac{h}{1 - s^2} + s\,c(s), \qquad
c(s) = \sqrt{\det \left(I + \frac{\Theta^\tp \Theta}{1 - s^2}\right)}, \qquad c(0) > 0 .
\]
For real $\Theta$ we have the identity
\[
(1 - s^2)^2 c(s)^2 = c(0)^2 - s^2 \tr(I + \Theta^\tp \Theta) + s^4
\]
which, together with $\tr(I + \Theta^\tp \Theta) \le 2c(0)^2$, gives $\tfrac{c(s)}{c(0)} = 1 + O(|s|^2)$ and $\tfrac{c'(s)}{c(0)} = O(|s|)$ for all points of a fixed small complex disc, uniformly in $\Theta$. Also $J_P \Theta_2$ is perpendicular to $\Theta_2$, whence $h^2 \le \det(\Theta^\tp \Theta) \le c(0)^2$ and $\delta'(s) = c(0)(1 + O(|s|))$. Now an increment $|\Delta \Theta| \le c \alpha^3$ in the complex domain changes $\Theta^\tp \Theta$ by $O(c \alpha^2)$. At the real centre we have a uniform bound for $(I + \tfrac{\Theta^\tp \Theta}{1 - s^2})^{-1}$. The relative change in the determinant under the square root is thus only $O(c \alpha^2)$ and we may keep the same branch.

We may thus substitute the signed frequency $z_0 = as$ of $M_0$ for the bottom entry, since $\tfrac{\partial d_0}{\partial z_0} = \delta'(s) > 0$ for small real $s$. Taylor expansion of the inverse to first order gives
\begin{equation}\label{eq4.19}
d_0 = a h_0(\Theta) + c_0(\Theta) z_0 + \Big(\frac{z_0^2}{a} \Big) c_{0, 2}(\Theta, \frac{z_0}{a}),
 \qquad |z_0| \lesssim \lambda_0 ,
\end{equation}
where $c_0 = c(0) = \det(I + \Theta^\tp \Theta)^{1/2}$.
To differentiate in the new variables we must stay in the domain of the frame. Since $\delta(s) - h = O(\alpha^{-2} |s|)$, this is the case for $|s| \le c'\alpha^5$ with $c'$ sufficiently small. Thus the identity $f_0(\Theta, \delta(s) - h) = s$ near a real point $(\Theta, 0)$ extends to the whole complex neighbourhood in $(\Theta, s)$. On slightly smaller neighbourhoods Cauchy's inequalities give a common bound for the derivatives of order $j$ of the projection, frame, signed frequency, inverse and Taylor coefficient $c_{0, 2}$, namely $C_j \alpha^{-C(j + 1)}$. This applies also to the projection and frame regarded as functions of $(\Theta, s)$.
To apply these estimates we have to check that the neighbourhoods in question cover the dyadic piece under consideration. Now $|z| \lesssim \lambda_0 \alpha^{-3} \le b^{1 - \eta_0} \alpha^{-3} = o(\alpha^3)$ by \eqref{eq4.12} and \eqref{eq4.9}, provided $\eta_0 < \tfrac 1 {16}$. In view of the spectral gap we have $|z_0| = s_{\min}(M_0) \lesssim \lambda_0$, so also $|s| \lesssim b^{1 - 2 \eta_0} = o(\alpha^5)$.
We must still verify that for these real values of $z, s$ we have chosen the correct branch of the determinant equation. If $s \ne 0$, the two roots in $\delta$ lie on opposite sides of $h$ in view of $|h| \le c(0)$. On the other hand, $s = f_0(\Theta, z)$ cannot change sign on either side of $z = 0$, since $M_0$ is invertible there. This proves the assertion.

We turn to the repeated blocks. Before division by the normalizing factor the signed frequency is $a f_i$, where
\begin{equation}\label{eq4.20}
f_i(\sigma, t) = F_i(\sigma, t)\,c_i(\sigma, t), \qquad
c_i = 1 + O(|\sigma|^2) \quad (i = 1, 2).
\end{equation}
In order to prove this we temporarily insert the block $\delta J_2$ in the bottom corner of the normalized matrix. Write $p_i(\delta, \sigma, t)$ for the signed coefficient of the compression. As the upper block is invertible near the origin we obtain analytic frames by the preceding construction. Now the Schur complement is zero for $\delta = -F_i$. Thus $p_i(-F_i, \sigma, t) = 0$, and by the fundamental theorem of calculus
\[
p_i(0, \sigma, t) = F_i(\sigma, t)
\int_0^1 \partial_\delta p_i(-\theta F_i, \sigma, t) \dd \theta .
\]
Recall that for $\sigma = 0$ both off-diagonal blocks are zero. Hence the upper part of the frame is $O(|\sigma|)$ and the lower part is $I + O(|\sigma|^2)$. For the latter assertion one uses the identity $\Pi^2 = \Pi$, which on differentiation gives $\Pi(\partial \Pi) \Pi = 0$. In particular $p_i(\delta, 0, t) = \delta$. The first derivatives of the compression coefficient in $\sigma$ vanish at this point for all sufficiently small $\delta, t$. The integral therefore gives the analytic factor $c_i$ in \eqref{eq4.20}, with $\partial_t^j(c_i - 1) = O_j(|\sigma|^2)$ for each fixed $j \ge 0$.

\subsection{Simultaneous restrictions on the central coordinates}

To obtain the factor $\calP_A(R)$ it is essential that we impose the restrictions on the remaining central coordinates at one and the same point of the frequency support.

Let $v$ be as in the proof of Lemma \ref{Lem4.1} and put $\rho = av$.
For $i = 1, 2$ denote by $V_i$ the orthogonal projection of $X$ onto the direct sum of the small planes in the copies of $M_i$.
This projection depends on $\mu$ only through $(\sigma, t)$.
Set
\begin{equation}\label{eq4.21}
g_0(z) = -z \cot z, \qquad
S(\rho, \sigma, t;X) = \frac 1 4 \sum_{i = 1}^2 |V_i|^2 g_0 \Big(\frac{\rho f_i}{b} \Big),
\end{equation}
where $g_0(0) = -1$ by continuity. For $k' \in (2 \Z + 1)^3$ with positive entries we write $\ell = A \cdot k'$.

\begin{proposition}\label{Prop4.3}
Fix a dyadic frequency piece with $a > 0$ and spatial ranges for $|Y_1|, |Y_2|$, all satisfying \eqref{eq4.12}.
Restrict the kernel to these ranges and to $|\Omega| \ge b^{2/3}$.
Up to an error that decays rapidly in $L^1$, the kernel is supported on the set described below.
The same assertion holds uniformly for the kernel of each cell in \eqref{eq4.16}, with both covectors in the support of that cell's cutoff.

For each $(X, Z)$ in this set there are two covectors $\mu_1, \mu_2$, possibly equal, in the frequency support of the same cell in \eqref{eq4.16}.
Condition \eqref{eq4.1} holds at $\mu_1$.
With $a, \Theta, \sigma, t$ evaluated at $\mu_2$, put
\[
Q_{\mathbf s} = \frac{Z_{\mathbf s}}{b}, \qquad Q_\tau = \frac{Z_\tau}{b}, \qquad
Q_a = \frac{Z_a + \Theta \cdot Z_L + h_0(\Theta) \Omega
+\sigma \cdot Z_{\mathbf s} + tZ_\tau}{b}.
\]
We can choose $v$ in the fixed compact interval, a triple $k'$ of positive odd integers with $|k'| \lesssim D_1^3R$, and functions $E_0(\Theta), E_1(t)$ as in \eqref{eq4.29} so that, with $\rho = av$, we have simultaneously at $\mu_2$
\begin{equation}\label{eq4.22}
\begin{split}
Q_{\mathbf s} &= -\frac{S_\sigma}{\rho} + O_{D_1}(1), \\
Q_\tau &= -v(\ell + E_1'(t)) - \frac{S_t}{\rho} + O_{D_1} \Big(\frac U H \Big), \\
Q_a &= -v(E_0(\Theta) + E_1(t) + t\ell) - S_\rho + O_{D_1}(U).
\end{split}
\end{equation}
At $\mu_2$ both arguments of $g_0$ in \eqref{eq4.21} lie at least $cD_1^{-1}$ from the nonzero poles.
For fixed $\Theta$ there are at most $C'\big(\tfrac{B_*}{\alpha} \big)^{19}$ choices for the pair $E_0, E_1$.
Here $E_0$ is an integer linear combination of the ordered high frequencies at $z_0 = 0$, and $E_1$ is an integer linear combination of the analytic branches at $\sigma = 0$.
\end{proposition}

We integrate by parts in $(a, \sigma, t)$ with $\Theta, z_0, v, X, Z$ fixed. The three restrictions in \eqref{eq4.22} come from the following terms of the phase. Lemma \ref{Lem4.4} gives $\tfrac{S}{vb}$ from the small planes of the repeated blocks. On the high planes the Fourier expansion in Lemma \ref{Lem4.5} gives $E_0, E_1$. Lemma \ref{Lem4.6} accounts for the odd levels $k'$ on the three additional planes.

For the next three lemmas fix one of the cells in \eqref{eq4.16} under the assumptions of Proposition \ref{Prop4.3}. By Lemma \ref{Lem4.1} we may restrict ourselves to those points $(X, Z)$ for which \eqref{eq4.1} holds at some point $\mu_1$ of the frequency support in this cell. We may then use the graph estimates at the centres of the cells as well as \eqref{eq4.17}, as in Section \ref{Sub4.3}. Note, however, that once $X, Z$ are fixed it is immaterial which point $\mu_1$ we have chosen. We retain the full smooth cutoff in \eqref{eq2.4}. We take $v$ in the compact interval occurring in the proof of Lemma \ref{Lem4.1} and work in the coordinates $(a, \Theta, z_0, \sigma, t)$ of \eqref{eq4.19}.
Let $\nabla_*$ denote the scaled gradient with components
\begin{equation}\label{eq4.23}
\frac b U \partial_a, \qquad
b \partial_{\sigma_j}, \qquad
\frac{bH}{U} \partial_t .
\end{equation}
For each $j \ge 0$ we shall bound the result of applying any $j$ of these operators to an amplitude by
\begin{equation}\label{eq4.24}
C_j b^{-C_{\mathrm{dim}}} D_1^{C(j + 1)} .
\end{equation}
The distinction between the exponents in this estimate will be important. We allow $C_{\mathrm{dim}}$ to depend on the dimensions but not on $j$, whereas $C$ is to be independent of $k, M, P$. To see why we may do this even for a product over the $M$ copies of a block, observe that we may estimate all undifferentiated factors by a fixed power of $b^{-1}$ in view of $D_1 \lesssim b^{-7 \eta_0}$. If the orders of differentiation on the other factors are $r_1, \ldots, r_s$, all positive, the exponent of $D_1$ is at most $C \sum_{i = 1}^s(r_i + 1) = C(j + s) \le 2Cj$.

\begin{lemma}\label{Lem4.4}
There are smooth cutoffs supported where
\[
|X_{\mathrm{high}}| \lesssim B_*\frac{b}{\alpha}, \qquad
\operatorname{dist} \Big(\frac{\rho f_i}{b}, \pi \Z \setminus \{0\} \Big) \gtrsim D_1^{-1}
 \quad (i = 1, 2),
\]
whose insertion changes $\HH_{\frac v b}(\mu, x)$ by $O_L(b^L)$ for every $L > 0$ on the specified cell and spatial region.
Here $X_{\mathrm{high}}$ is the orthogonal projection of the scaled horizontal position onto the sum of the high planes. On multiplying the heat kernel factors of the small planes by the cutoffs just introduced, the frequency cutoffs and the Jacobian, we obtain $e^{\ii \frac{S}{vb}}$ times an amplitude satisfying \eqref{eq4.24}. On the support of this amplitude the phase $S$ satisfies \eqref{eq4.26} below.
\end{lemma}

\begin{proof}
We first cut off smoothly to the ball $|X_{\mathrm{high}}| \le CB_*\tfrac{b}{\alpha}$, taking the cutoff equal to one on the concentric ball of half the radius. The error is rapidly decreasing, since the high frequencies before normalization are $\gtrsim \alpha$ and we can apply \eqref{eq2.8}. Note that on the support of the new cutoff we have $|V_i| \gtrsim y_i$. Indeed, $|Y_i| \gtrsim y_i$ and $B_* \tfrac{b}{\alpha} = o(y_i)$ by \eqref{eq4.12}. For a plane with signed frequency $\lambda$ write $\phi = \tfrac{v \lambda}{b}$. The corresponding factor in the heat kernel is
\begin{equation}\label{eq4.25}
\frac{\lambda}{4 \pi \sinh(\lambda - \ii \phi)}
\exp \left(-\frac 1 4 \lambda \coth(\lambda - \ii \phi) |x_{\mathrm{plane}}|^2\right).
\end{equation}
For the real part of the quadratic coefficient we have
\[
\Rea \big(\lambda \coth(\lambda - \ii \phi) \big)
 = \frac{\lambda \sinh \lambda \cosh \lambda}
{\sinh^2 \lambda + \sin^2 \phi}
 \asymp \frac{\lambda^2}{\lambda^2 + \sin^2 \phi}
\]
for bounded $\lambda$, where we take the limit along $\phi = \tfrac{v \lambda}{b}$ at zero.
Now for $\lambda = a f_i$ the angle is the same for all copies of the block. In the range $|\phi| \ge 1$ we can cut away by means of a smooth cutoff the set where $|\sin \phi| \le c D_1^{-1}$. Indeed, here $b \lesssim |\lambda| \lesssim b^{1 - \eta_0}$. Thus, on adding the real parts of the exponents for all the copies and changing sign, we obtain on this set the lower bound
\[
c\,\frac{y_i^2}{b^2}\,
\frac{\lambda^2}{\lambda^2 + C' D_1^{-2}}
 \gtrsim y_i^2 D_1^2
\]
since $b^{1 - \eta_0} D_1 = o(1)$ if $\eta_0$ is sufficiently small. In view of $D_1 \gtrsim \tfrac{B_*}{y_i}$ this is $\gtrsim B_*^2$, which proves the asserted rapid decay. For $|\phi| \le 1$ we take the continuous extension at the origin. We may arrange for the two cutoffs to overlap well before the first nonzero pole.

We next take out the factor $\exp(\ii \tfrac{S}{vb})$ from the product corresponding to the small planes of the repeated blocks. Making the substitutions $\lambda = \tfrac{b \phi}{v}$ and $x = \tfrac X b$ in \eqref{eq4.25} we are left, for all copies of $M_i$ together, with the exponent
\[
-\frac{|V_i|^2}{4vb}
\Bigl[\phi \coth \Bigl(\bigl(\frac b v - \ii \bigr) \phi\Bigr) - \ii \phi \cot \phi \Bigr].
\]
In a neighbourhood of the origin the expression in square brackets is analytic and of order $O_j(b)$ even after $j$ differentiations in $\phi$. Outside this neighbourhood we write the expression in brackets as
\[
-\frac{b \phi^2}{v} \int_0^1 \frac{\dd r}{\sinh^2\Bigl(\bigl(\frac{rb}{v} - \ii \bigr) \phi\Bigr)} .
\]
Recall that $|\phi| \lesssim \tfrac l b \lesssim D_1$ and that the modulus of the hyperbolic sine in the denominator is at least $|\sin \phi| \gtrsim D_1^{-1}$. As its argument has bounded real part we lose at most one further power of $D_1$ at each differentiation. Thus for the derivative of order $j$ of the expression in brackets we obtain the bound $C_j bD_1^{j + 4}$. This same estimate applies to the prefactor in \eqref{eq4.25}, by cancellation at the origin and the preceding lower bound away from the origin. Observe also that the real part of the exponent left over is nonpositive.

We turn to the phase. On the support of our cutoffs we claim that
\begin{equation}\label{eq4.26}
|\partial_\rho^{j_1} \partial_\sigma^{j_2} \partial_t^{j_3} S|
 \le C_j D_1^{C(j + 1)} \Big(\frac K U \Big)^{j_2} \Big(\frac K H \Big)^{j_3},
 \qquad j = j_1 + j_2 + j_3 .
\end{equation}
Here the differentiations in $\sigma$ may be taken in any of the coordinate directions. In estimating the undifferentiated expression we use $\tfrac{F_i}{b} = O_{D_1}(1)$ from \eqref{eq4.9}, as we must retain the cancellation between the terms of $F_1$. Once we differentiate we may estimate the individual monomials. Indeed $\tfrac{U^2H^{13}}{b} = \tfrac{U^6}{b} = K$, so by \eqref{eq3.1} and \eqref{eq4.15} we have
\[
|\partial_\sigma^{j_2} \partial_t^{j_3} \Big(\frac{F_i}{b} \Big)|
 \le C_j D_1^{C(j + 1)} K U^{-j_2} H^{-j_3}, \qquad j_2 + j_3 \ge 1 .
\]
By the factorization in \eqref{eq4.20} the angles $\tfrac{\rho f_i}{b}$ satisfy the bounds on the right of \eqref{eq4.26}. The cutoffs keep the angles away from nonzero poles, giving $|g_0^{(r)}| \le C_rD_1^{C(r + 1)}$. The chain rule now gives \eqref{eq4.26} for $S$ as the projections are smooth and $|X| \lesssim B_*$. Applying any $j$ operators in \eqref{eq4.23} to either angle gives $C_j D_1^{C(j + 1)} \big(\tfrac{bK}{U} \big)^j$. The preceding angular estimates now yield \eqref{eq4.24} for the heat factors remaining in the amplitude and the cutoffs at the poles.

To differentiate the horizontal cutoff we have to gain a factor of the order of its radius from each differentiated argument. In a repeated block let $\Pi_{\mathrm{h}}$ denote the orthogonal projection onto the complement of the small plane. Its derivatives in $\sigma, t$ are bounded, and for pure derivatives in the second variable we gain a further factor by observing that $\Pi_{\mathrm{h}}(0, t)$ is constant. In fact,
\[
\Bigl\|\Bigl(\frac{bH}{U}\,\partial_t\Bigr)^j \Pi_{\mathrm{h}}\Bigr\|
 \lesssim_j \Big(\frac{bH}{U} \Big)^j |\sigma| \lesssim_{D_1} bH
 \qquad (j \ge 1).
\]
If at least one differentiation is in $\sigma$, its scale already supplies a factor $b$. Thus, also for mixed derivatives, applying any $j \ge 1$ of the operators in \eqref{eq4.23} to $\Pi_{\mathrm{h}} X$ gives the bound $C_jD_1^{C(j + 1)} b$. It is the factor $b$ here which permits differentiation of the cutoff at radius $CB_*\tfrac{b}{\alpha}$.

The first block is somewhat simpler in this respect. The signed frequency $z_0$ itself, and with it the argument $\tfrac{v z_0}{b}$ of the cotangent, is fixed in \eqref{eq4.23}. The projection onto the small plane and its frame depend on $a$ only through $\tfrac{z_0}{a}$. The first differentiation thus introduces a factor $z_0$ which all subsequent derivatives retain. By \eqref{eq4.19} and the analytic estimates for the projection and frame, the ordinary derivatives in $a$ of order $j \ge 1$ of both are bounded by $C_jD_1^{C(j + 1)} b$. As before, this proves \eqref{eq4.24} for the cutoff on the high planes. For the position on the small plane we must undo the scaling and get instead the bound $C_jD_1^{C(j + 1)}$ for the corresponding derivatives. To see why this suffices, note that the coefficient in \eqref{eq4.25} satisfies
\[
|\lambda \coth(\lambda - \ii \phi)|^2
 \lesssim \Rea(\lambda \coth(\lambda - \ii \phi))
\]
by the hyperbolic identities and continuity at zero. Whenever a differentiation of the quadratic form leaves a position factor, it also supplies the coefficient on the left before squaring. By the inequality the Gaussian absorbs their product, so we can keep the entire factor for this plane in the amplitude.

For the dyadic cutoffs, \eqref{eq4.24} calls for relative derivative bounds. Consider the trace of $(M_i^\tp M_i + b^2I)^{-1}$. The small plane contributes $\tfrac 2 {b^2 + \lambda^2}$. Dividing the denominator by its constant term reduces matters to the bounds for $\tfrac{\lambda}{b}$. In the first block we keep $z_0$ fixed as before.
To estimate the remaining trace on a fixed space we restrict $M_i^\tp M_i + b^2I$ to the high planes, where it is bounded below by $c \alpha^2 I$. We extend the restriction by the identity on the small plane and use the projection estimates in differentiating the inverse. Each differentiation introduces at most one more inverse, so the exponent of $\alpha^{-1}$ grows at most linearly with the order. This also gives relative estimates, for the trace on the high planes is bounded away from zero and the two contributions add without cancellation.
For $L = a \Theta$, we write $L^\tp L + (a^2 + b^2) I_2$ as $a^2(I_2 + \Theta^\tp \Theta) + b^2I_2$. With $\Theta$ fixed the logarithms of the eigenvalues have bounded derivatives of every positive order under $a \partial_a$. The relative increments in $a$ and $\mathbf s = a \sigma$ are $O_{D_1} \big(\tfrac b U \big)$. In \eqref{eq4.16} we keep $\Theta$ fixed and the width in $\sigma$ is at least the differentiation scale $b$. In $t$ the ratio of the corresponding differentiation scale to the width is $\tfrac{Hu}{U} = O_{D_1}(H)$.
Finally, in the Jacobian $a^{2P + k + 1} |\tfrac{\partial d_0}{\partial z_0}|$ the last factor has already been estimated in Section \ref{Sub4.4}. As for the first factor, we have
\[
\Bigl|\Bigl(\frac b U\,\partial_a\Bigr)^j a^{2 P + k + 1}\Bigr|
 \le C_j a^{2 P + k + 1} \big(\frac{b}{U \alpha} \big)^j,
\]
so that at any given order the occurrence of the dimension in the exponent affects only the constant in the estimate.
\end{proof}

\begin{lemma}\label{Lem4.5}
On the support of the cutoffs in Lemma \ref{Lem4.4} the product over the high frequencies is, up to an error of $O_L(b^L)$ for every $L > 0$, a sum of exponentials
$e^{\ii \frac{va(E_0(\Theta) + E_1(t))}{b}}$
with coefficients satisfying \eqref{eq4.24}.
For each $\Theta$ there are at most $C'\big(\tfrac{B_*}{\alpha} \big)^{19}$ choices for the reference sums in \eqref{eq4.29}.
These sums satisfy $|E_0| \lesssim_{D_1} 1$ and $|E_1^{(j)}| \le C_j \tfrac{B_*}{\alpha}$ for $j \ge 0$.
\end{lemma}

\begin{proof}
For each of the summands $M_0$, $M_1^{ \oplus M}$ and $M_2^{ \oplus M}$ we shall collect the positive high frequencies into groups. The reason for introducing groups is that we can work with a single angle and a single spectral projection for all the frequencies in one group.

Fix for the moment one such group. Choose an orthonormal frame $F$ of its positive spectral subspace and let $L_g$ be the matrix of $\ii J_\mu$ with respect to this frame. The matrix on the conjugate subspace is then $-\overline{L_g}$. We denote by $\Lambda_g$ the restriction of $|\ii J_\mu|$ to the sum of these two subspaces.
In the basis $(F, \overline F)$ its matrix is block diagonal with blocks $L_g, \overline{L_g}$.
Since $F^*F = I$ and $F^\tp F = 0$, the vectors $(\sqrt2\,\Rea F, \sqrt2\,\Ima F)$ form an orthonormal basis of the corresponding real space.
Thus, on writing $L_g = A_g + \ii B_g^0$, we obtain the real symmetric matrix
$\left(\begin{smallmatrix} A_g&B_g^0\\-B_g^0&A_g\end{smallmatrix}\right)$ for $\Lambda_g$.

We want to remove from all the angles in a group the part they have in common, leaving only the differences to be differentiated. To this end choose a real reference value $r_g$ for the normalized frequencies, to be specified presently. Introduce one independent angle $\theta_g$ for the whole group and put
\begin{equation}\label{eq4.27}
\begin{split}
B_g(\theta_g) &= \Lambda_g - \ii \frac{v(\Lambda_g - a r_g I)}{b} - \ii \theta_g I, \\
D_g' &= \sinh(B_g(\theta_g)) \Lambda_g^{-1}, \qquad
C_g' = \cosh(B_g(\theta_g))(D_g')^{-1}.
\end{split}
\end{equation}
Denote by $d_g$ the complex dimension of the positive spectral subspace. Diagonalizing $L_g$ at a single point we find that each eigenvalue $\lambda$, counted with multiplicity, contributes two equal coefficients to the real quadratic form and one factor $\tfrac{\lambda}{\sinh(\lambda - \ii \frac{v(\lambda - a r_g)}{b} - \ii \theta_g)}$ in front of the exponential. We may therefore write the product over the $d_g$ planes as
\[
(4 \pi)^{-d_g}(\det \nolimits_+ D_g')^{-1}
\exp \Bigl(-\frac{x_g^\tp C_g' x_g}{4}\Bigr)
\]
where $x_g$ gives the coordinates of the projected position in the real basis and $\det_+$ is taken on the positive complex subspace alone. If we set $\theta_g = \tfrac{va r_g}{b}$, the reference value cancels in the argument of the hyperbolic functions and we recover \eqref{eq4.25} on each plane.

For differentiation we need no regularity of the individual eigenvectors, as we may use the Riesz projection $P(z)$ onto the whole positive subspace of the group in its summand. If we denote the parameters by $z$ and project an orthonormal frame $F_*$ at the centre $z_*$ onto the varying subspace, normalization by the Gram matrix gives
\[
F(z) = P(z) F_*\big(F_*^*P(z) F_*\big)^{-1/2},
 \qquad F^\#(z) = \overline{F(\bar z)}^{\,\tp}.
\]
For $\|P(z) - P(z_*)\| < \tfrac 1 2$ the inverse square root is given by the power series about $I$, and the identity $F^\# F = I$ on the real slice extends to the complex neighbourhood by analyticity. In particular, we may continue $L_g$ by $F^\#(\ii J_\mu) F$ and $\overline{L_g}$ by $z \mapsto \overline{L_g(\bar z)}$. Half their sum and their difference divided by $2 \ii$ then give the continuations of $A_g$ and $B_g^0$, respectively.
On the real part of an overlap the change of frame is unitary and therefore orthogonal in real coordinates, so that for every angle both the determinant and the quadratic form are independent of the frame. It follows that for fixed $\Theta$ and grouping the Fourier coefficients are smooth in $(a, \sigma, t)$ on the support, without any partition of unity adapted to the frames.

To choose the groups for the normalized first block we begin at $z_0 = 0$. The columns of $\Theta$, their images under $J_P$ and the two bottom axes span an invariant subspace of dimension at most six containing the two-dimensional kernel. On its orthogonal complement the matrix acts as $J_P$, leaving at most two positive frequencies different from one. If we join consecutive high frequencies whose gap is less than $U$, the resulting groups have diameter $O(U)$ and are separated by at least $U$. For $r_g(\Theta)$ we take the first frequency of the group, which need only be measurable in $\Theta$ as this variable is fixed in \eqref{eq4.23}.

Vary $a$ in the complex disc of radius $c \alpha$. On this disc $|\tfrac{z_0}{a}| = o(\alpha^5)$, so \eqref{eq4.19} bounds the change of the normalized matrix from its value at $z_0 = 0$ by $O(\alpha^{-2} |\tfrac{z_0}{a}|) = O(bD_1^4)$. Around each group take a contour of length $O(U)$ enclosing only that group and at distance at least $cU$ from the spectrum. Both resolvents are $O(U^{-1})$ there as $bD_1^4 = o(U)$. Integrating the product in the resolvent identity over the contour leaves a single inverse power of the separation. Thus each projection changes by $O \big(\tfrac{bD_1^4}{U} \big)$.
Taking the frame at $z_0 = 0$ for $F_*$ gives the same bound for its change. The normalized matrix has norm $O(\alpha^{-2})$, so its compression changes by $O \big(\tfrac{bD_1^6}{U} \big)$. At $z_0 = 0$ this compression is constant in $a$. For positive orders we thus differentiate only the difference. Setting $E_g = \tfrac{\Lambda_g}{a} - r_g I$ and applying Cauchy's inequalities gives
\[
\|E_g\| \lesssim U + \frac{bD_1^6}{U}, \qquad
\|\partial_a^j E_g\| \le C_j D_1^{j + 6} \frac b U \quad (j \ge 1).
\]
The choice of the diameter of the groups is explained by the first scaled derivative of the remaining part of the angle,
\[
\frac b U \partial_a \big(\frac{va E_g}{b} \big)
 = \frac v U(E_g + a \partial_a E_g) = O_{D_1}(1 + \frac{b}{U^2}).
\]
Since $\tfrac{b}{U^2}\ll 1$, the scaled derivatives of positive order $j$ are all bounded by $C_jD_1^{C(j + 1)}$.

For the two repeated blocks we make the comparison at $\sigma = 0$. Recall that a string of thirteen successive entries $t$ on the superdiagonal gives rise to an isolated triangular block $I + tS_0$ of order fourteen, where $S_0$ is the upper shift. On subtracting $I$ from $(I + tS_0)^\tp(I + tS_0)$ and dividing by $t$ we get $S_0 + S_0^\tp + t S_0^\tp S_0$. At $t = 0$ we may take the $i$-th entry of the $j$-th eigenvector to be $\sin \bigl(\tfrac{ij \pi}{15}\bigr)$ for $1 \le i, j \le 14$. The corresponding eigenvalues $2 \cos \bigl(\tfrac{j \pi}{15}\bigr)$ are distinct.
It follows that the singular values of $I + tS_0$ can be chosen as analytic functions near zero with pairwise distinct nonvanishing derivatives $\cos \bigl(\tfrac{j \pi}{15}\bigr)$ at zero. The other frequencies of the upper block at $\sigma = 0$ are all one. We collect the identical branches, including the constant branch, into groups and use the common value of each group for $r_g(t)$. There is now a gap $\gtrsim t$ between successive groups, while by \eqref{eq4.15} the perturbation of the normalized matrix is $O_{D_1}(U)\ll t$. With respect to the projected frames write $\tfrac{\Lambda_g}{a} = r_g(t) I + E_g$. We shall prove that
\begin{equation}\label{eq4.28}
\|\partial_\sigma^i \partial_t^j E_g\|
 \le C_{i, j} D_1^{C(i + j + 1)} U\,U^{-i} H^{-j}.
\end{equation}
We vary $t$ in a complex disc of radius $ct$ and $\sigma$ in a complex polydisc of radius $cU$. Around each group we take a contour of length $O(t)$ at distance comparable to $t$ from all groups at the real centre. For $c$ small the Neumann series bounds the resolvents by $O(t^{-1})$, also at $\sigma = 0$ since $|\sigma|\ll t$. Writing $B$ for the normalized Hermitian block and $P_g$ for the spectral projection of the group, we have
\[
(B - r_g(t) I) P_g = \frac 1 {2 \pi \ii}
\int_{\Gamma_g}(z - r_g(t))(zI - B)^{-1} \dd z .
\]
For $\sigma = 0$ the integral on the right is zero, also for complex values of $t$ by analytic continuation. We subtract this integral and use the resolvent identity. The length of the contour together with the factor $z - r_g(t)$ compensates for the bound $O(t^{-2})$ for the product of the two resolvents. Thus we have the same estimate for the integral as for the difference of the two matrices, namely $O(D_1^5 U)$ throughout the polydisc by \eqref{eq4.14}.
In slightly smaller discs the frames obtained by projection and the analytic extensions of their adjoints are uniformly bounded. Applying Cauchy's inequalities we get \eqref{eq4.28}, in fact with $D_1^{5 + j}$ in place of $D_1^{C(i + j + 1)}$, since $t^{-1} \lesssim \tfrac{D_1}{H}$. In particular, on applying any $j \ge 1$ of the operators in \eqref{eq4.23} to $\big(\tfrac{va}{b} \big) E_g$ we obtain a bound of $C_jD_1^{C(j + 1)} \big(\tfrac b U \big)^{j - 1}$.

In estimating derivatives of $x_g$ we project $\tfrac X b$ onto the high planes before taking coordinates in the frame. This projection is $O \big(\tfrac{B_*}{\alpha} \big)$ on the support of the cutoff and we already have bounds for its scaled derivatives. Cauchy's inequalities on the preceding discs apply to the frame. Even when all derivatives fall on it, the other factor is only the high frequency projection of $\tfrac X b$.

For real angles the matrices in \eqref{eq4.27} are normal and the hyperbolic sine and cosine of the first are bounded in norm, with $\|(\sinh B_g)^{-1}\| \lesssim \alpha^{-1}$ as the real shifts are $\gtrsim \alpha$. As in the argument following \eqref{eq2.8}, differentiation of a matrix exponential gives integrals over simplices in which derivatives of the matrix alternate with exponentials. The bounds on the Hermitian parts of the exponents give uniform bounds on these exponentials. The exponent of the Gaussian has nonpositive real part.

For the determinant put $D_+ = (D'_g)|_+$. At real angles we have $\|D_+^{-1}\| \le 1$ and $|\det D_+|^{-1} \le 1$. By $\partial \log \det D_+ = \tr(D_+^{-1} \partial D_+)$ and the rule for differentiating the inverse, each derivative of order $j$ of $(\det D_+)^{-1}$ is $(\det D_+)^{-1}$ times a sum of products of traces. In any one product the derivatives on $D_+$ have total order $j$ and there are at most $j$ factors $D_+^{-1}$. Bounding each trace by $d_g$ times the operator norm puts the multiplicities in the constant $C_j$ of \eqref{eq4.24}. In particular the exponent of $D_1$ grows at most linearly in $j$, with slope independent of the dimensions. For the Gaussian the same conclusion follows by the chain rule.

We expand in $e^{\ii m_g \theta_g}$, taking normalized measure on each circle. To find the degrees contributed by a single eigenvalue we put $z = e^{-\lambda + \ii \frac{v(\lambda - a r_g)}{b} + \ii \theta_g}$. The reciprocal hyperbolic sine is then $\tfrac{2z}{1 - z^2}$ and the hyperbolic cotangent $\tfrac{1 + z^2}{1 - z^2}$. The former has only positive odd powers and the Gaussian only even powers, so that on adding the degrees over the planes of the group we obtain just the modes $m_g = d_g + 2j$, $j \ge 0$.
To bound the tail we shift the contours to $\theta_g - \ii c \alpha$. For $c > 0$ so small that $\lambda - c \alpha \ge \tfrac{\lambda}{2}$ for all high frequencies, the Gaussian exponent still has nonpositive real part and the prefactor is bounded in terms of dimension. This gives $O(\exp(-c \alpha \sum_g m_g))$ for the coefficients, hence rapid decay of the sum over terms with $m_g > C \tfrac{B_*}{\alpha}$ in at least one group, as the geometric series cost only a fixed power of $\alpha^{-1}$. For the retained coefficients we use the amplitude estimates on the real circles.
Setting $\theta_g = \tfrac{va r_g}{b}$ now gives the phase $\tfrac{va(E_0 + E_1)}{b}$, where
\begin{equation}\label{eq4.29}
E_0 = \sum_{g\ \text{in the first block}} m_g r_g(\Theta), \qquad
E_1 = \sum_{g\ \text{in the repeated blocks}} m_g r_g(t).
\end{equation}
We have used the same angles for all copies of a block. Hence there are at most three groups in the first block, fifteen in the first repeated block and one in the second repeated block. As we need only retain degrees at most $C \tfrac{B_*}{\alpha}$ we obtain the required bound for the number of choices. The estimates for the two sums follow from the bound $O(\alpha^{-2})$ for the reference values of the first block and boundedness of the derivatives of the finitely many branches for the other blocks.
\end{proof}

\begin{lemma}\label{Lem4.6}
The product of the factors on the additional planes is, up to $O_L(b^L)$ for every $L > 0$, a sum of exponentials $e^{\ii \frac{vat\ell}{b}}$ with coefficients satisfying \eqref{eq4.24}.
Here $\ell = A \cdot k'$, every entry of $k'$ is positive and odd, and $|k'| \le C'D_1^3R$.
\end{lemma}

\begin{proof}
On the additional planes we can find the Fourier expansion directly. For $\lambda > 0$ we again replace $\phi$ in \eqref{eq4.25} by an independent angle $\theta$ and, writing $z = e^{\ii \theta}$, obtain
\begin{equation}\label{eq4.30}
\frac{\lambda}{2 \pi} \frac{e^{-\lambda} z}{1 - e^{-2 \lambda} z^2}
\exp \left(-\frac{\lambda |x_{\mathrm{plane}}|^2}{4}
\frac{1 + e^{-2 \lambda} z^2}{1 - e^{-2 \lambda} z^2}\right).
\end{equation}
Both factors are analytic in the disc $|z| < e^\lambda$. The prefactor is odd and the exponential even. Thus only positive odd powers occur, the linear coefficient being $\tfrac{\lambda e^{-\lambda} e^{-\frac{\lambda |x_{\mathrm{plane}}|^2}{4}}}{2 \pi}$. To bound the others we use Cauchy's inequalities on $|z| = e^{\frac{\lambda}{2}}$. The denominator there has modulus at least $1 - e^{-\lambda}$. Also the quotient in the exponent has positive real part, so the bound is uniform in $x_{\mathrm{plane}}$ and in bounded positive $\lambda$. We get for the coefficient of degree $j$ the bound $O(e^{-\frac{j \lambda}{2}})$.

For each of the three frequencies $\lambda = A_jat$ we have $\tfrac{H}{\lambda} \lesssim D_1^2$. Indeed $\tfrac t H \asymp \big(\tfrac{|\sigma|}{U} \big)^{4/13} \gtrsim D_1^{-1}$ by \eqref{eq4.14} and \eqref{eq4.15}. Outside the range $|k'| \le C'D_1^3 R$ at least one degree exceeds the indicated bound divided by the square root of three. Summing the three geometric series now costs at most a fixed power of $b^{-1}$ times $\exp(-cD_1)$, which decreases rapidly as $D_1 \gtrsim B_*$.
To differentiate the remaining coefficients we return to the unit circle, fix the angle and write $s_\lambda = |\sinh(\lambda - \ii \theta)|$. In the prefactor of \eqref{eq4.25} each Euler derivative in $\lambda$ supplies a factor of the frequency with every additional denominator, giving bounds at each fixed order as $s_\lambda \gtrsim \lambda$. For $j \ge 1$ the quadratic coefficient satisfies
\[
|(\lambda \partial_\lambda)^j(\lambda \coth(\lambda - \ii \theta))|
 \lesssim_j \frac{\lambda}{s_\lambda}, \qquad
\Rea(\lambda \coth(\lambda - \ii \theta)) \asymp \frac{\lambda^2}{s_\lambda^2} .
\]
By the second estimate we may absorb each factor $|x_{\mathrm{plane}}|^2$ arising from the exponential into the Gaussian at a cost of $O_j \big(\tfrac{s_\lambda^2}{\lambda^2} \big)$. Each such factor comes with a derivative of the quadratic coefficient, so the first estimate gives the bound $C_j \lambda^{-j}$ for $j$ Euler derivatives of the whole expression on our bounded frequency interval. On functions of $\lambda = A_jat$ both $a \partial_a$ and $t \partial_t$ act as $\lambda \partial_\lambda$. Expressing ordinary derivatives in terms of Euler derivatives we gain at each scaled differentiation a factor $\tfrac{b}{Ua}$ or $\tfrac{bH}{Ut}$. Both are $O(D_1 \tfrac b U)$, giving after $j$ scaled differentiations the bound $C_j(D_1^3 \tfrac{b}{UH})^j$.
As $\tfrac{b}{UH}\ll 1$, integration over the real angles gives \eqref{eq4.24} for the coefficients after removal of the phase $\tfrac{va t\ell}{b}$. The range of summation depends only on the dyadic scales, including $y_1, y_2$, and remains fixed under the differentiations in \eqref{eq4.23}.
\end{proof}

\begin{proof}[Proof of Proposition \ref{Prop4.3}]
We now combine the estimates on the three types of planes. By Lemmas \ref{Lem4.4} to \ref{Lem4.6} each of the terms we have retained has an amplitude satisfying \eqref{eq4.24} and a phase of the form
\begin{equation}\label{eq4.31}
\frac{\mu \cdot Z}{b^2}
+\frac{va}{b}(E_0 + E_1 + t\ell)
+\frac{S}{vb}.
\end{equation}
Consider the contribution of the remainder in \eqref{eq4.19} to the first term in \eqref{eq4.31}. Its derivatives are bounded by $C_jD_1^{C(j + 1)}$ in view of $\tfrac{z_0^2}{b^2} \lesssim D_1^2$ and $|\Omega| \lesssim B_*$, so we may absorb the corresponding exponential in the amplitude. The term involving $c_0(\Theta) z_0$ is independent of $(a, \sigma, t)$.

We claim that after any $j \ge 2$ differentiations as in \eqref{eq4.23} the remaining phase is bounded by $C_jD_1^{C(j + 1)}$. For the term $\tfrac{S}{vb}$ the additional factor in \eqref{eq4.26} is at most $\tfrac{\big(\frac{bK}{U} \big)^j}{b} \le \tfrac{bK^2}{U^2} = U^2$. As for the terms involving the reference frequencies, \eqref{eq4.29} together with $\ell \lesssim_{D_1} \tfrac 1 H$ gives a factor $\tfrac{b}{U^2}$ at the second differentiation. Each further derivative in $t$ gives a factor $\tfrac{bH}{U}$, and the second derivative with respect to $a$ vanishes. To deal with the mixed derivatives of the pairing with the central variable we need the estimates
\begin{equation}\label{eq4.32}
|Z_{\mathbf s}| \lesssim_{D_1} \frac{b K}{U}, \qquad
|Z_\tau| \lesssim_{D_1} \frac{b K}{H} .
\end{equation}
Here it is important that we already have a point $\mu_1$ at which we can use \eqref{eq4.10}. Applying the differential identity following that formula in each repeated block gives, for $q \in \{s_1, \ldots, s_k, \tau\}$,
\[
\ip{\partial_q M_i}{D^{(i)}}_\wedge
 = \partial_q(aF_i)\ip{J_2}{D^{(i)}_{\mathrm{bottom},\mathrm{bottom}}}_\wedge
+O(B_*b \alpha^{-32}).
\]
The bottom block is $O(B_*)$. The derivatives $\partial_{\sigma_j} F_i, \partial_t F_i$ are bounded by $O_{D_1} \big(\tfrac{bK}{U} \big), O_{D_1} \big(\tfrac{bK}{H} \big)$, respectively, in view of \eqref{eq3.1} and \eqref{eq4.15}. On each of the additional planes the skew matrix is $O_{D_1} \big(\tfrac b H \big)$ by \eqref{eq4.1}. Summing gives \eqref{eq4.32}. Since $Z$ is fixed, we can use these bounds throughout the cell. Of the scaled second derivatives of the remaining central pairing the only ones which need be considered are
\[
\frac{Z_{\mathbf s}}{U}, \qquad \frac{H Z_\tau}{U^2},
\]
both of which are $O_{D_1} \big(\tfrac{bK}{U^2} \big)$, as required.

We are now in a position to integrate by parts. Write $\Phi_*$ for the remaining phase and fix $X, Z$ and one of the cells for which $\mu_1$ exists. Assume first that for each of the terms under consideration and each choice of $v, \Theta, z_0$ we have $|\nabla_*\Phi_*| > D_1^{C_{\mathrm{grad}}}$ on the entire support of the amplitude in $(a, \sigma, t)$. In these variables we integrate by parts using the operator
\[
\frac{\nabla_*\Phi_* \cdot \nabla_*}{\ii |\nabla_*\Phi_*|^2}.
\]
Recall that the derivatives of $\xi \mapsto \tfrac{\xi}{|\xi|^2}$ of order $r$ are bounded by $C_r |\xi|^{-1 - r}$. Thus, after $j$ integrations by parts, we have in each term $j$ factors of this kind. At most $j$ derivatives in all have fallen on the amplitude and the arguments of these factors. Take a common exponent $C_1$ for the estimates of the phase and for \eqref{eq4.24}, independent of $k, M, P$. Then a derivative of the gradient of order $r \ge 1$ is bounded by $C_rD_1^{C_1(r + 2)}$. Since the sum of $r + 2$ over all the differentiated gradients is at most $3j$, we obtain the bound
\[
C_j b^{-C_{\mathrm{dim}}} D_1^{-jC_{\mathrm{grad}} + 3 C_1 j + C_1(j + 1)} .
\]
We now take $C_{\mathrm{grad}} > 4C_1$. In view of $D_1 \gtrsim B_*$ we obtain any desired order of decay by taking $j$ sufficiently large. Note that once $v, \Theta, z_0$ are fixed, neither the scalar Fourier factor nor the grouping depends on $(a, \sigma, t)$, and the amplitudes are smooth and compactly supported as functions of these variables. The number of cells, the number of Fourier modes and the volumes of integration, including the Haar measure of the set in \eqref{eq4.1}, are all bounded by fixed powers of $b^{-1}$ independent of $j$. We thus have rapid decay of the total error in $L^1$.

It follows that we need retain only those points for which some term in our expansion admits a choice of $v, \Theta, z_0$ and a point $\mu_2$ of the support of the amplitude such that $|\nabla_*\Phi_*| \le D_1^{C_{\mathrm{grad}}}$. The important feature of this argument is that we get the three bounds on the derivatives in $\sigma, t, a$ at the same point $\mu_2$. Indeed, the three components of the scaled gradient there are
\[
a \big(Q_{\mathbf s} + \frac{S_\sigma}{\rho} \big), \qquad
\frac{a H}{U} \big(Q_\tau + v(\ell + E_1') + \frac{S_t}{\rho} \big), \qquad
\frac 1 U \big(Q_a + v(E_0 + E_1 + t\ell) + S_\rho \big).
\]
Dividing these expressions by $a, \tfrac{aH}{U}, \tfrac 1 U$ respectively, we arrive at \eqref{eq4.22} of Proposition \ref{Prop4.3}, since $a \asymp \alpha$ and $\alpha^{-1} \lesssim D_1$.

We may take the set so obtained compact. In fact we can take the closures of the spatial ranges and the supports of the cell cutoffs, admitting both choices of grouping when the gap is exactly $U$. For fixed groups, ordered indices and degrees the reference values are continuous. Thus \eqref{eq4.1} and \eqref{eq4.22}, together with the restrictions on the distances from the poles and the other conditions above, define a closed subset of a compact set. It remains only to project onto physical space and take a finite union.
\end{proof}

\subsection{Volume of the union and completion of the upper bound}\label{Sub4.6}

We come to the volume estimate for the original dyadic piece, with $y_1, y_2$ in \eqref{eq4.12} still fixed. Applying \eqref{eq4.7} separately for each cell would cost us the number of cells in the first block. We therefore fix $X_0, Z_L, \Omega$ and estimate the volume of the union in the other coordinates.

The first step is to replace $\Theta$ by $\Theta^\circ$ in $Q_a$. The linear terms in the displacement cancel and we incur an error of only $O_{D_1} \big(\tfrac{b}{|\Omega|} \big) = o(U)$ by \eqref{eq4.18}. We must make the same replacement in the ordered frequencies. When the Schur complement vanishes, the normalized first block depends quadratically on $\Theta$, so by the minimax principle each frequency varies by at most $C'\alpha^{-1} |\Theta - \Theta^\circ|$. In view of the bound for the degrees in \eqref{eq4.29} this changes $E_0$ by $O_{D_1}(b^{1/3}) = o(U)$. Thus in Proposition \ref{Prop4.3} we may take the frequencies at $\Theta^\circ$, retaining the indices in the original ordering. The number of groups is bounded independently of $P$. For a given $P$ one finite set of ordered indices now serves for all cells in $\Theta$.

In counting the remaining cells we first fix one in $\sigma$, using the mesh in \eqref{eq4.16} of width $b \alpha^{-2}$ on a ball of radius $O \big(\tfrac{u}{\alpha} \big)$. There are at most $C'(1 + \tfrac{\alpha u}{b})^k \lesssim \big(\tfrac u b \big)^k$ choices, and within a cell the variation of $|\sigma|^{4/13}$ is $O_{D_1} \big(\tfrac{bH}{U} \big)\ll W$. It follows that the number of intervals of length $\tfrac b u$ meeting the enlarged range in \eqref{eq4.15} is $O_{D_1} \big(\tfrac{UW}{b} \big)$. Here we used $\tfrac u U \lesssim_{D_1} 1$ and $\tfrac{UW}{b}\gg 1$. Multiplying the two counts, we find that the number of pairs of cells is at most
\begin{equation}\label{eq4.33}
C'\left(\frac u b\right)^k\,D_1^C \left(\frac{UW}{b}\right).
\end{equation}

To use one set of bounds in \eqref{eq4.22} for a whole cell we replace $\sigma, t$ by the cell centres, keeping $\rho, v$ fixed. The respective displacements are $O_{D_1}(b)$ and $O_{D_1} \big(\tfrac b U \big)$, so by \eqref{eq4.32} the change in $Q_a$ is $O_{D_1} \big(\tfrac{bK}{UH} \big)$. For the phase we have to check that the angles stay away from the nonzero poles during this displacement. Along the segment we still have $|\sigma| \asymp_{D_1} U$ and $t \asymp_{D_1} H$, so the monomial estimates following \eqref{eq4.26} apply to the derivatives of positive order of $\tfrac{F_i}{b}$. Integrating the first derivatives along the segment gives the bound of order zero as well. By \eqref{eq4.20} the change in either angle is then $O_{D_1} \big(\tfrac{bK}{UH} \big) = o(D_1^{-1})$. We may therefore use $cD_1^{-1}$ as a lower bound for the distance from the nonzero poles and apply \eqref{eq4.26} along the entire segment.
Applying these derivative estimates once more we find that $S_\sigma, S_t, S_\rho$ vary by at most $O_{D_1} \big(\tfrac{bK}{UH} \big)$ times $\tfrac K U, \tfrac K H, 1$ respectively. The errors are within the bounds in \eqref{eq4.22} since
\[
\frac{bK^2}{U^2 H} = U^{22/13}\ll 1 .
\]
The variations of $E_1'$ and $E_1 + t\ell$ are at most $O_{D_1} \big(\tfrac b U \big)$ and $O_{D_1} \big(\tfrac{b}{UH} \big)$ respectively, by \eqref{eq4.29} and the estimate $\ell \lesssim_{D_1} \tfrac 1 H$.

There remain three parameters to discretize. With the cell and the horizontal coordinates fixed we take nets in $\rho, v, \ell$ of respective mesh sizes
\[
\frac U K, \qquad U, \qquad \Delta = \frac U H .
\]
For each pair of reference sums the number of triples of net points is bounded by
\begin{equation}\label{eq4.34}
C'D_1^C \Big(\frac K U \Big) U^{-1} \calP_A .
\end{equation}
For the third net we used the packing estimate after Theorem \ref{Thm3.1} on the enlarged box of size $O_{D_1}(R)$. One step in $\rho$ changes the angles by $O_{D_1} \big(\tfrac U K \big)$. Their distances from the poles thus retain the same lower bounds up to constants. By \eqref{eq4.26} and $\rho \gtrsim \alpha$ the errors in $\tfrac{S_\sigma}{\rho}, \tfrac{S_t}{\rho}, S_\rho$ are bounded by $O_{D_1}(1), O_{D_1} \big(\tfrac U H \big), O_{D_1}(U)$ respectively.
Once we have fixed $\rho$, neither $v$ nor $\ell$ occurs in $S$. For the other two meshes the asserted bounds for the errors follow from $t \asymp_{D_1} H$, $\ell \lesssim_{D_1} \tfrac 1 H$ and the fact that the reference values and $E_1'$ are $O_{D_1}(1)$. The point here is that the same net in $\rho$ serves for both large derivatives of $S$, and thus costs just one factor $\tfrac K U$. Note also that $\rho$ stays comparable to $\alpha$ since $\tfrac U K = o(\alpha)$. Thus in \eqref{eq4.22} we obtain a covering by rounding the parameters $(\rho, v, \ell)$ independently to the nearest points of the respective nets.

To estimate the volume for one such choice let $\sigma^\circ \ne 0$ be the centre of the cell in $\sigma$. In the range $|\sigma|, |t| \lesssim 1$ the second derivatives of the polynomials $F_i$ are bounded. Consequently, for fixed $t$, the radial gradients change by $O(b \alpha^{-32})$ if we replace $\sigma$ by $\sigma^\circ$. Hence each of the $k - 1$ components of $Z_{\mathbf s}$ perpendicular to $\sigma^\circ$ ranges over an interval of length $O_{B_*}(b \alpha^{-32})$, by \eqref{eq4.10}. It remains to project the first equation of \eqref{eq4.22} onto the direction of $\sigma^\circ$.
For this component of $Z_{\mathbf s}$, for $Z_\tau$ and for the coordinate obtained by shearing $Z_a$ we get widths $O_{D_1}(b), O_{D_1} \big(\tfrac{bU}{H} \big), O_{D_1}(bU)$, respectively. To be precise, let $t^\circ$ be the centre of the interval in $t$. We replace $Z_a$ by
\[
Z_a + \Theta^\circ \cdot Z_L + h_0(\Theta^\circ) \Omega
+\sigma^\circ \cdot Z_{\mathbf s} + t^\circ Z_\tau .
\]
When $Z_L, \Omega$ and the cell are fixed this change of variables has determinant one. The product of the three widths gives a factor $\tfrac{b^3 U^2}{H}$. Multiplying by the transverse widths, by the bound in \eqref{eq4.34} and by the number of possible reference sums, we obtain for the volume in the remaining $k + 2$ central variables the estimate
\begin{equation}\label{eq4.35}
C_{B_*} \alpha^{-32(k - 1)} D_1^C
b^{k + 2} \Big(\frac K H \Big) \calP_A .
\end{equation}
Note that of all these widths only the last three involve powers of $D_1$. For the transverse widths the losses are just powers of $B_*$ and $\alpha^{-1}$.

Besides the factor in \eqref{eq4.7}, we have a volume of $O_{D_1}(u^k W)$ in the dual variables $(\mathbf s, \tau)$ since $|\mathbf s| \lesssim u$ in the original coordinates.
With $X_0, Z_L, \Omega$ fixed, we sum over the cells in \eqref{eq4.33}.
For each such cell the volume in the horizontal coordinates of the repeated blocks is at most
\[
C_{B_*} \alpha^{-32(f - P)} b^{f - P} \Big(\frac b l \Big)^M(y_1 y_2)^M
\]
by \eqref{eq4.10} and the bound for the bottom coordinates used in the proof of \eqref{eq4.11}. In fact, replacing $t$ by the centre of its interval changes the graph map by only $O(|\sigma|\tfrac b u) = O \big(\tfrac{b}{\alpha} \big)$. From the remaining horizontal planes we get a factor $O_{D_1}\bigl((b/H)^6\bigr)$.
Finally, with the horizontal coordinates fixed, we apply \eqref{eq4.35}
and obtain
\begin{equation}\label{eq4.36}
\begin{split}
\M\V \lesssim_{B_*} {}&
\alpha^{P - C(k, M)} \left(\frac{b}{\lambda_0}\right)^{2 P + 2} \left(\frac b l\right)^M(y_1 y_2)^M D_1^C\\
&{} \cdot b^{f + 1} u^{2 k} W \left(\frac{UW}{b}\right) \left(\frac b H\right)^6 b^2 \left(\frac K H\right) \calP_A .
\end{split}
\end{equation}
As in \eqref{eq4.11}, the powers of $\alpha^{-1}$ which do not occur in $D_1$ come from \eqref{eq4.7} and the estimates for the widths in $f - P + k - 1$ coordinates. Thus the same exponent $C(k, M)$ will do in both estimates. Using $\tfrac{W^2K}{H} = \tfrac H K = HU^2$ we may write the second line of \eqref{eq4.36} as $\B \big(\tfrac u U \big)^{2k}$.
We now estimate the losses from comparing scales. On substituting \eqref{eq4.13} for $D_1$ we acquire $C$ powers of each of $\alpha^{-1}, \tfrac{\lambda_0}{b}, \tfrac l b, (y_1y_2)^{-1}$ and $\max\{1, \frac U u\}$, apart from powers of $B_*$. In case $u \le U$ the factor $\big(\tfrac u U \big)^{2k - C}$ is bounded by one if $2k > C$. In case $u > U$ we use \eqref{eq4.14} to obtain
\[
\left(\frac u U\right)^{2 k}
 \lesssim \alpha^{-\frac{25 k}{4}} \left(\frac l b\right)^{k/4}.
\]
Thus the condition $M > C + \tfrac k 4$ suffices to deal with the factors involving $\tfrac l b$ and $y_1y_2$. With $k, M$ fixed we can then make the remaining exponents of $\alpha$ and $\tfrac{b}{\lambda_0}$ nonnegative by taking $P$ sufficiently large.

Let us specify the order in which the parameters are chosen. First take $C_{\mathrm{grad}} > 4C_1$ as in the proof of Proposition \ref{Prop4.3}. This takes care of the losses in \eqref{eq4.24} which increase with the number of integrations by parts. In comparing the scales we have required only finitely many expressions $D_1^C b^\delta$ to tend to zero. In each of these the exponent $\delta > 0$ is fixed by \eqref{eq3.4}, while the exponent of $D_1$ is independent of $k, M, P$. Choose $C$ greater than all the latter exponents and the exponent in \eqref{eq4.36}. Since $D_1 \lesssim b^{-7 \eta_0}$ we can now take $0 < \eta_0 < \tfrac 1 {16}$ so small that $7C \eta_0 < \delta$ for all these comparisons.

Next choose $k$ subject to $2k > C$ and $b^{2k \eta_0 - 9} = o(U^3)$. Having fixed $k$ we choose $M > C + \tfrac k 4$ large enough that $b^{M \eta_0 - 9} = o(U^{2k + 3})$. This takes care of the conditions on $k$ and $M$ in \eqref{eq4.11} and \eqref{eq4.36}. We may now choose an even integer $P$ so large that all the remaining requirements are met, in particular $C_3 > \tfrac d 2$. Indeed $f - P$ and $C(k, M)$ are by now fixed, whereas $(P - C(k, M)) \eta_0$, $2P - 2 - f$ and $\big(\tfrac 4 3 - 2 \eta_0 \big) P - f$ all tend to infinity with $P$.
Once the dimensions are fixed we take $0 < \eta < \eta_0$ small enough to absorb the losses in powers of $B_* = b^{-\eta}$ and the logarithmic factors from summation into $T^\eps$. We can still choose the number of integrations by parts in terms of $\eta$, the dimensions and the decay required.

To sum over the cells we use the volume of the union of the corresponding regions in physical space. For a dyadic cutoff $m_b$ supported in $S$ write $m_b = \sum_c m_{b, c}$ for the subdivision into cells and let $\mathcal O$ be the region where $|\Omega| \ge b^{2/3}$ and the two bottom radii lie in their prescribed dyadic ranges. For each cell we take the subset $E_c$ of this region given by Proposition \ref{Prop4.3} in the coordinates $(X, Z) = (bx, b^2z)$. We apply Schwarz's inequality to the full dyadic kernel on the union $E = \bigcup_c E_c$. On $\mathcal O \setminus E$ the separate error estimates hold for all cells, so that on summing we obtain
\[
\int_{(X, Z) \in \mathcal O} |K[m_b]|\,dg
 \le b^{-Q/2} |E|^{1/2} \|K[m_b]\|_2
+\sum_c \int_{(X, Z) \in \mathcal O \setminus E_c} |K[m_{b, c}]|\,dg .
\]
Here $|E|$ denotes volume in the scaled coordinates. The sum on the right still decreases rapidly, as the number of cells grows at most polynomially in $b^{-1}$. In the first term we need only apply $\|K[m_b]\|_2^2 \lesssim b |S^+|$ once, for the original dyadic cutoff. Combining \eqref{eq4.36} with the estimate for $|\Omega| < b^{2/3}$ we obtain \eqref{eq3.8} by \eqref{eq4.2}.

Finally, the estimates remain uniform as the direction approaches a rational one. Indeed $\|J_\mu\|_{\HS} \asymp |\mu|$ uniformly for $A \in \mathcal K$, so we may use a common frequency ball. The coordinate changes in \eqref{eq2.1} and their inverses are uniformly bounded, giving uniform heat kernel estimates in Lemma \ref{Lem4.1}. In the construction only the three additional planes depend on $A$. There $A_j, \tfrac 1 {A_j}$ are bounded, the relative derivatives of $A_jat$ in $a, t$ are independent of $A_j$ and $|\ell| \le |A|\, |k'|$. Moreover, the packing estimate in \eqref{eq4.34} is uniform in the direction and thickness of the convex body and requires no lower bound on the gaps between distinct levels. Both the constant and the lower bound on $T$ in \eqref{eq3.8} are therefore uniform on $\mathcal K$ even when nonzero differences $A \cdot (k' - k'')$ tend to zero.

\section{The lower bound at selected radii}\label{Sec5}

Fix $A$ and $C_{\mathrm{box}} \ge 2$ as in \eqref{eq3.7}. We prove \eqref{eq3.9} of Theorem \ref{Thm3.1} for large $R$ with $\dim V_R \le 1$. In rational directions we allow all large $R$.
The difficulty here is that two distinct triples $k'$ of odd integers may give the same value of $A \cdot k'$, or values which are very close to one another. We shall see that by integrating in the time variable we can separate the contributions from different cosets of $V_R \cap (2 \Z)^3$. On a given coset we have to take account of all the exact relations in estimating the second moment from below. For the fourth moment we use curvature to obtain an upper bound. At the end of the proof we use random signs to obtain a single function of time for which \eqref{eq3.9} holds.

\subsection{Oscillatory sums over odd levels}

In estimating the fourth moment we shall use the following lemma. The change of variables in its proof is suggested by the argument of H\"ormander \cite{Hormander1973} and the kernel estimate of Sogge \cite{Sogge2011}. For a related use of nearly equal sums in square function estimates for curves see \cite{GGPRY2021}.

\begin{lemma}\label{Lem5.1}
Let $\phi(u, y)$ be real-valued and smooth in a neighbourhood of the product of a compact interval and a compact box in $\R^3$.
Suppose that the smallest singular value of the matrix with columns $\partial_u \nabla_y \phi, \partial_u^2 \nabla_y \phi$ is bounded away from zero.
For $R \ge 1$ let $\mathcal U$ be a finite set of points in the interval separated by at least $cR^{-1/2}$. Let $a_u$ be smooth functions supported in the interior of the box in $y$, with derivatives of all orders bounded uniformly in the choice of the point. Then
\[
\left\|\sum_{u \in \mathcal U} a_u(y) e^{\ii R \phi(u, y)}\right\|_{L^4_y}
 \lesssim (\#\mathcal U)^{1/2}.
\]
With the domains and neighbourhood fixed the constant depends only on $c > 0$, the lower singular value bound and bounds for finitely many derivatives of the phase and amplitudes.
\end{lemma}

\begin{proof}
By the triangle inequality we may subdivide the interval in $u$ and insert a smooth partition of unity in $y$, with the number of pieces depending only on the constants in the lemma. On squaring the sum we have a phase for each unordered pair in the subinterval. A convenient choice of variables near the diagonal is
\[
s = \frac{u_1 + u_2}{2}, \qquad h = \frac{(u_1 - u_2)^2}{4}, \qquad
\Psi(s, h, y) = \phi(s + \sqrt h, y) + \phi(s - \sqrt h, y).
\]
The last expression is smooth up to $h = 0$ since it is even in $\sqrt h$. In particular, writing $\gamma = \nabla_y \phi$, we have
\[
\partial_h \nabla_y\Psi(s, h, y)
 = \frac 1 2 \int_{-1}^1 \gamma_{uu}(s + v \sqrt h, y) \dd v.
\]
At $h = 0$ the differential of $\nabla_y\Psi$ with respect to $z = (s, h)$ has columns $2 \gamma_u, \gamma_{uu}$, linearly independent by hypothesis. As the phase extends beyond the endpoints, we may take our pieces so small that the parameters of all pairs in any one piece lie in a rectangle where the differential differs from a fixed injective matrix by less than half its smallest singular value. Integrating along the segment joining two points of this rectangle gives
\[
|\nabla_y(\Psi(z, y) - \Psi(\widetilde z, y))| \gtrsim |z - \widetilde z|.
\]
The same argument bounds all higher derivatives in $y$ of the phase difference by $O(|z - \widetilde z|)$.

To check separation we may assume $u_1 \le u_2$, in which case distinct pairs differ in at least one entry by $cR^{-1/2}$ or more. Neither change exceeds $|s - \widetilde s| + \sqrt{|h - \widetilde h|}$, so $|z - \widetilde z| \gtrsim R^{-1}$.
Integrating by parts in $y$ for $R |z - \widetilde z| > 1$ and using the trivial estimate otherwise, we bound the inner product in modulus by $C_L(1 + R |z - \widetilde z|)^{-L}$. A disc of radius $\tfrac{2^l}{R}$, $l \ge 0$, contains $O(2^{2l})$ points by separation, so for $L > 2$ we obtain a convergent geometric series on summing in either $\widetilde z$ or $z$. Each unordered pair occurs at most twice, and the fourth power of the norm is therefore bounded by a constant times $(\#\mathcal U)^2$, as desired.
\end{proof}

In the mixed norm estimate needed below, the centres of the amplitudes may vary with time $p$. With the notation of \eqref{eq3.4} put
\[
k' \in (2\N_0 + 1)^3, \qquad \nu = \frac{k'}{R}, \qquad
\ell = A \cdot k', \qquad s' = A \cdot \nu = H\ell ,
\]
where $\N_0 = \{0, 1, \ldots\}$.
Let $I$ be a compact interval of positive length in which $p$ varies, and let $\nu, y$ range over two compact boxes in the positive orthant, the former of diameter less than one. We take $C = C(p, s')$ with values in a compact subinterval of $(0, \infty)$ and with all its derivatives in $p, s'$ bounded. We define the angles and the phase by the equations
\begin{equation}\label{eq5.1}
\begin{split}
\sin^2 \theta_j &= \frac{CA_j y_j}{\nu_j}, \qquad 0 < \theta_j < \frac{\pi}{2}, \\
\Phi(C, \nu, y) &= \sum_{j = 1}^3(-\nu_j \theta_j - C A_j y_j \cot \theta_j).
\end{split}
\end{equation}
Assume the angles stay away from both endpoints even on slightly larger boxes.
For $\zeta = (\zeta', \zeta_0) \in \R^k \times \R$ put
\begin{equation}\label{eq5.2}
D_{k'} = \left(\zeta' - F_{\mathrm{obs}}(p),
\frac{\zeta_0 - G_{\mathrm{obs}}(p, \ell)}{U}\right).
\end{equation}
Assume both centres are continuously differentiable on the full intervals in $p, \ell$, including intervening real values of $\ell$. For some coordinate $i$ assume
\begin{equation}\label{eq5.3}
|F_{{\mathrm{obs}}, i}'| \gtrsim \frac K U, \qquad
|\partial_pG_{\mathrm{obs}}| \asymp \frac K H, \qquad
|\partial_\ell G_{\mathrm{obs}}| \asymp 1 .
\end{equation}

For real $\lambda \asymp \tfrac H b = R^{25}$ independent of $p, \nu, y, \zeta$, consider the sum
\begin{equation}\label{eq5.4}
\calS(p, \zeta, y) =
\sum_{k'} e^{\ii \lambda p\ell + \ii R \Phi(C(p, s'), \nu, y)}
a_*(p, \zeta, \nu, y),
\end{equation}
the summation being over the odd triples specified above. We assume that the amplitude is measurable in $\zeta$ and smooth in $p, \nu, y$, with compact support, for each $\zeta$, in the interior of the product of the last three domains. In stating the bounds on the amplitude we allow real values of $k' = R \nu$. We assume that
\begin{equation}\label{eq5.5}
|\D a_*| \le C_{\D, L}\ang{D_{k'}}^{-L} \qquad (L \ge 0),
\end{equation}
where $\D$ is any product, possibly empty, of $w \partial_p$, derivatives in $y$ and directional derivatives in $\nu$ along constant vectors $v'$ satisfying $|v'| \le 1$, $|A \cdot v'| \le \tfrac U R$.
The constants in this estimate may depend on the order of $\D$ and on $L$. They are uniform in the admissible directions, which may depend on $R$.

Assume there are inner boxes of positive side lengths in $p, \nu, y$ on which $|a_*| \gtrsim 1$ whenever $|D_{k'}| \le c_0$, for some $c_0 > 0$. For some $\tau_0 > 0$ with $0 < \tau_0 A_j < \tfrac{\pi}{2}$ the inner box in $y$ must contain
\begin{equation}\label{eq5.6}
y_j = \frac{\nu_j \sin^2(\tau_0 A_j)}{C A_j}
\end{equation}
at a fixed positive distance from its boundary as $p, \nu$ vary in their respective inner boxes. The box over which we integrate in $\zeta$ is assumed to contain all the corresponding sets $|D_{k'}| \le c_0$ and to have volume $O(R^{D_{\mathrm{vol}}})$ for some $D_{\mathrm{vol}} \ge 0$.

\begin{lemma}\label{Lem5.2}
Let $A$ be fixed. Suppose that the intervals and boxes in $p, \nu, y$, the margins, $c_0, \tau_0, D_{\mathrm{vol}}$ and all the preceding bounds are independent of $R$.
Then
\[
\iint \left(\int_I |\calS(p, \zeta, y)|^2 \dd p\right)^{1/2} \dd \zeta \dd y
 \gtrsim \frac{UR^3}{\sqrt{w R_A(R)}}
\]
for all sufficiently large $R$ with $\dim V_R \le 1$, and for all sufficiently large $R$ if $A$ is a rational direction.
The constant is uniform for families with these bounds and margins.
\end{lemma}

\begin{proof}
If we put $f_*(\zeta, y) = (\int_I |\calS|^2 \dd p)^{1/2}$, the desired lower bound follows by interpolation from
\[
\|f_*\|_2^2 \gtrsim UR^3, \qquad
\|f_*\|_4^4 \lesssim wR_A(R) UR^3.
\]
The two estimates call for rather different uses of the decomposition into cosets. In the first we shall sum the cross terms corresponding to exact relations by Fourier inversion on a torus. In the second we estimate the sum on each coset and then determine for how long its centre can stay near a prescribed point $\zeta$.

Write $V = V_R$ and $\Lambda = V \cap (2 \Z)^3$. The advantage of confining ourselves to the radii of the lemma is that the linear form is small on the whole subspace, in the sense that
\begin{equation}\label{eq5.7}
|A \cdot v| \lesssim R^{-6} |v| \qquad (v \in V).
\end{equation}
There is nothing to prove in dimension zero. In dimension one, normalizing any nonzero vector in the defining set in \eqref{eq3.7} gives the estimate on a unit vector spanning the space. In a rational direction the values of the form on the even lattice constitute a discrete subgroup of the line. Once $R$ is large, therefore, the defining set contains only exact relations and already contains a basis of their lattice, so that $V = A^\perp$.

Group the indices according to their cosets $\mathcal C$ modulo $\Lambda$ and denote the corresponding partial sums by $\calS_{\mathcal C}$. The difference $v$ of two indices in distinct cosets is an even vector of length at most $R$, by the diameter condition on the box. Thus $v$ satisfies the length condition in \eqref{eq3.7}. If it also satisfied the other condition, it would belong to $\Lambda$ and the indices would lie in the same coset. Hence $|A \cdot v| > R^{-6}$.
We use the difference of the linear phases to integrate by parts. As $\lambda w \asymp R^{57/4}$, each integration by parts in $p$ gives the factor $(\lambda w |A \cdot v|)^{-1} \lesssim R^{-33/4}$. We can apply $w \partial_p$ repeatedly to the other factors and still obtain bounded functions, by \eqref{eq5.5} and the fact that $Rw \le 1$. There are only $O(R^6)$ pairs to sum over and hence, uniformly in $\zeta, y$,
\begin{equation}\label{eq5.8}
\int_I |\calS|^2 \dd p = \sum_{\mathcal C} \int_I |\calS_{\mathcal C}|^2 \dd p
+O_{N_1}(R^{-N_1}).
\end{equation}
Taking $N_1 > D_{\mathrm{vol}} + 12$ in \eqref{eq5.8} we see that the integral of the error term is $o(wUR^3)$, since $wUR^3 = R^{-11}$.

Consider first the lower bound
\begin{equation}\label{eq5.9}
\iiint |\calS|^2 \dd p \dd \zeta \dd y \gtrsim UR^3 .
\end{equation}
We need only examine the terms arising from two indices in the same coset. To this end observe that in differentiating a summand in \eqref{eq5.1} we can disregard the dependence of $\theta_j$ on the other variables, by stationarity. Thus for fixed $C$ we have
\begin{equation}\label{eq5.10}
\Phi_{\nu_j} = -\theta_j, \qquad
\pi_j:=\Phi_{y_j} = -CA_j \cot \theta_j, \qquad
\pi_j^2 = \frac{CA_j \nu_j}{y_j} - C^2 A_j^2 .
\end{equation}
For fixed $C$ the matrix $\partial_\nu \pi$ is diagonal and its diagonal entries $\tfrac{CA_j}{2y_j \pi_j}$ are negative and bounded away from zero.
For $k', k' + v$ in one coset join the two indices by the segment given in normalized coordinates by $\nu_s = \nu + \tfrac{sv}{R}$ and put $C_s = C(p, A \cdot \nu_s)$ for $0 \le s \le 1$. Integration along this segment gives for the difference of the gradients in $y$, with the factor $R$ included,
\[
\int_0^1 \partial_\nu \pi(C_s, \nu_s, y) v\,\dd s + O(|A \cdot v|).
\]
The error comes from differentiating $C_s$. On taking the scalar product with $v$ the diagonal terms have the same sign and absorb the error by \eqref{eq5.7} for large radii. The length of the difference is therefore $\gtrsim |v|$ for $v \ne 0$, and its derivatives in $y$ are $O_j(|v|)$.
Integrating by parts in $y$ and then integrating in $p, \zeta$ bounds the cross term by $C_L U(1 + |v|)^{-L}$. Here a high enough power of $\ang{D_{k'}}^{-1}$ has integral $O(U)$ in $\zeta$. Summing over $|v| > N \ge 1$ in the even lattice and then over all indices gives $O_L(UR^3N^{3 - L})$ for $L > 3$.

Fix $N$. For all large $R$, depending on $A, N$, the lattice $\Lambda$ agrees in the ball of radius $N$ with
\[
\Lambda_0 = \{v \in (2 \Z)^3:A \cdot v = 0\}.
\]
All exact relations in the ball belong to the set in \eqref{eq3.7}, while \eqref{eq5.7} eventually excludes each of the finitely many other even vectors there. For an exact relation the time factors cancel and $D_{k'}$ is constant along the segment from $\nu$ to $\nu + \tfrac v R$. Extending the amplitude by zero in $\nu$, we may include for each $k'$ all short exact relations, even those taking the index outside the box.
Since $\tfrac{v}{|v|}$ is an admissible direction in \eqref{eq5.5} for $v \ne 0$, the mean value theorem allows us to replace the product of amplitudes by $|a_*|^2$ with an error of $O_{N, L}(R^{-1}\ang{D_{k'}}^{-L})$. For the phase we use Taylor's formula on the slightly larger boxes and \eqref{eq5.10} to get
\[
R \big(\Phi(C, \nu + \frac v R, y) - \Phi(C, \nu, y) \big)
 = -\theta \cdot v + O_N(R^{-1}).
\]
After integration the two errors sum to $O_N(UR^2)$.

To sum the main terms we keep $p, \zeta, k'$ fixed and pass from $y$ to $\theta$, obtaining the density
\[
|a_*|^2 \prod_{j = 1}^3 \frac{\nu_j \sin(2 \theta_j)}{CA_j}.
\]
Extending by zero off the image of the box in $(0, \tfrac{\pi}{2})^3$ and periodizing on $\R^3/(2 \pi \Z)^3$, we obtain a smooth function $B_0$ whose integral in $\theta$ against $e^{-\ii \theta \cdot v}$ is $O_{L, J}(\ang{v}^{-L}\ang{D_{k'}}^{-J})$ for all $L, J$, by integration by parts. With $J > k + 1$ we may therefore complete the sum to $\Lambda_0$ at a total cost, after integration and summation over the indices, of $O_L(UR^3N^{3 - L})$.
We can now express the sum as an integral of the nonnegative density. Indeed, if $m_0$ denotes normalized Haar measure on the annihilator of $\Lambda_0$ in the torus, the absolutely convergent Fourier series of $B_0$ gives
\[
\sum_{v \in \Lambda_0} \int_{[-\pi, \pi]^3} B_0(\theta) e^{-\ii \theta \cdot v} \dd \theta
 = (2 \pi)^3 \int_{\Lambda_0^\perp} B_0 \dd m_0 .
\]
The characters with frequencies in $\Lambda_0$ integrate to one and all others to zero, even for a nonsaturated lattice. In fact, in Smith normal form we average over the $n$th roots of unity for each nonzero invariant factor $n$ and over the full circle in the remaining coordinates.

By positivity we may restrict $p, \nu$ to the inner boxes and assume $|D_{k'}| \le c_0$. The amplitude bound and \eqref{eq5.6} give a uniform positive lower bound for $B_0$ on a fixed neighbourhood of $\tau_0 A$. This point belongs to the annihilator, so the neighbourhood has positive measure there.
For each such $p$ there are $\gtrsim R^3$ indices in the inner box, each admitting a set of $\zeta$ of measure $\gtrsim U$. The resulting lower bound $c_A UR^3$ is independent of $N$. For fixed $L > 3$ we can first choose $N$ so that the two tails together account for less than half this bound, then take $R$ large enough to make the short relations exact and absorb the remaining errors, proving \eqref{eq5.9}.

For the fourth moment we first estimate the sum on a single coset. In each coset meeting the index box we take a representative $k'_{\mathcal C}$ in the box and write
\[
\nu_{\mathcal C} = \frac{k'_{\mathcal C}}{R}, \quad
D_{\mathcal C} = D_{k'_{\mathcal C}}, \quad
N_\Lambda = \#\{v \in \Lambda: |v| \le R\}.
\]
We shall show that uniformly in $p, \zeta$,
\begin{equation}\label{eq5.11}
\|\calS_{\mathcal C}\|_{L^4_y} \lesssim_L
N_\Lambda^{1/2}\ang{D_{\mathcal C}}^{-L}.
\end{equation}
For $V = \{0\}$ this is the estimate for one summand. Otherwise we let $\nu$ vary in the intersection of the box with $\nu_{\mathcal C} + V$. By \eqref{eq5.7} the variation of $\ell$ on this slice is $O(R^{-5}) = o(U)$, so that $\ang{D_{k'}} \asymp \ang{D_{\mathcal C}}$ by \eqref{eq5.3}.
We can now replace $C$ in the angular phase by $C_{\mathcal C} = C(p, A \cdot \nu_{\mathcal C})$ provided we include the exponential of
\[
\ii R \big(\Phi(C, \nu, y) - \Phi(C_{\mathcal C}, \nu, y) \big)
\]
in the amplitude.
Indeed, even on a slightly larger slice $C - C_{\mathcal C} = O(R^{-6})$, with the angles bounded away from the endpoints. Together with the bound $O(R^{-6})$ for all tangential derivatives of this difference, this shows that the exponent and all its derivatives along the slice and in $y$ are $O(R^{-5})$.
To bound the new amplitude we use the fact that every unit vector in $V$ satisfies the condition in \eqref{eq5.5} for large $R$, as $R^{-6} = o \big(\tfrac U R \big)$. After division by $\ang{D_{\mathcal C}}^{-L}$ all the indicated derivatives are uniformly bounded, whereas the modulation $e^{\ii \lambda p\ell}$ need not have this property and is kept in the phase.

For $\dim V = 1$ write $\Lambda = q e \Z$, where $e$ is a unit vector and $q > 0$. The bounds $2 \le q \le C_{\mathrm{box}} R$ following from \eqref{eq3.7} give $M' = \tfrac R q \asymp N_\Lambda$, even for $M' < 1$ when we count only the origin. On this line the angular phase is
\[
\phi(u, y) = \Phi(C_{\mathcal C}, \nu_{\mathcal C} + ue, y), \qquad u \in (M')^{-1} \Z .
\]
Recall that the Hessian of $\Phi$ with respect to $\nu$, with $C_{\mathcal C}$ held fixed, is diagonal with entries $\tfrac 1 {2 \nu_j \cot \theta_j}$. In particular $\phi_{uu} \asymp 1$. To verify the curvature hypothesis of the preceding lemma let $\pi = \nabla_y \phi$ and $n_0 = (y_j \pi_j)_j$. We obtain from \eqref{eq5.10} that $|\pi_u| \gtrsim 1$ and
\[
n_0 \cdot \pi_u = \frac 1 2 C_{\mathcal C} A \cdot e = O(R^{-6}), \qquad
n_0 \cdot \pi_{uu} = -\sum_j y_j |\partial_u \pi_j|^2 \le - c .
\]
On projecting $n_0$ orthogonally onto $\pi_u^\perp$ we change the vector by $O(R^{-6})$. The scalar product of the projection with $\pi_{uu}$ is therefore bounded away from zero. As both columns are bounded, it follows that the matrix with columns $\pi_u, \pi_{uu}$ satisfies the hypothesis of Lemma \ref{Lem5.1} concerning the smallest singular value.
If $M' \le \sqrt R$, the $O(M')$ points already have the requisite separation $R^{-1/2}$. The modulations do not depend on $y$ and Lemma \ref{Lem5.1} gives \eqref{eq5.11} directly.

If $M' > \sqrt R$, we shall apply the lemma to the sum over the dual lattice. In fact, denoting the normalized amplitude by $a(u, y)$, we obtain by Poisson summation, up to a common factor of modulus one,
\[
M'\sum_{\xi \in (2\pi M'/R)\Z - \lambda p A\cdot e}
\int e^{\ii R(\phi(u, y) - \xi u)} a(u, y) \dd u .
\]
The dual lattice is translated by the linear part of the modulation, as $\ell = A \cdot k'_{\mathcal C} + RuA \cdot e$. For $|\xi| > 2 \sup |\phi_u| + 1$ each integration by parts gains the reciprocal of $R(1 + |\xi|)$. The number of points per unit interval is $O \big(\tfrac{R}{M'} \big)$ independently of the translate. We can therefore sum the errors with rapid decay even after multiplication by $M'$.

For bounded frequencies a critical point may cross the support, so we consider the image of the support under $(u, y) \mapsto (\phi_u, y)$. As $e$ has unit length, we can extend the slice a fixed distance at either end inside the enlarged box. The bounds $\phi_{uu} \asymp 1$ and $|\partial_y \phi_u| \lesssim 1$ then give about each image point a rectangle of uniform size in $(\xi, y)$ on which $\phi_u(u_c, y) = \xi$ has a smooth solution $u_c = u_c(\xi, y)$.
Cover the image by a bounded number of the concentric rectangles of half the side lengths and take cutoffs in the original rectangles adding up to one on a fixed neighbourhood of the image. In the remaining integral $(\xi, y)$ stays a fixed distance from the image, and so $|\phi_u(u, y) - \xi| \gtrsim 1$ wherever $a(u, y) \ne 0$. This gives rapid decrease by integration by parts. On a rectangle the bound $|\phi_u - \xi| \gtrsim |u - u_c|$ holds throughout the slice. We can thus use the one-dimensional stationary phase formula \cite[Theorem 7.7.5]{HormanderI} with uniform constants even when $u_c$ crosses the boundary of the support (see \eqref{eq5.20} below).
With $\psi(\xi, y) = \phi(u_c, y) - \xi u_c$ the localized integral is therefore
\[
R^{-1/2} e^{\ii R \psi(\xi, y)} b_0(\xi, y) + O(R^{-3/2}),
\]
where stationary phase gives uniform bounds for the derivatives of $b_0$ in $y$.

The new gradient curve is a reparametrization of the old one, since by stationarity $\nabla_y \psi = \pi(u_c, y)$. The first two derivatives of the gradient in $\xi$ are
\[
\pi_u \partial_\xi u_c, \qquad
\pi_{uu}(\partial_\xi u_c)^2 + \pi_u \partial_\xi^2 u_c .
\]
Since $\partial_\xi u_c = \tfrac 1 {\phi_{uu}} \asymp 1$ and $\partial_\xi^2u_c = O(1)$, the triangular change of columns has bounded inverse and preserves the curvature bound up to a constant. The dual lattice has spacing $\tfrac{2 \pi M'}{R} > R^{-1/2}$. On each rectangle we may now apply Lemma \ref{Lem5.1} to the main terms and sum the errors in absolute value, obtaining
\[
M' R^{-1/2} \Big(\frac{R}{M'} \Big)^{1/2} + M'\Big(\frac{R}{M'} \Big) R^{-3/2} \lesssim \sqrt{M'} .
\]

In a rational direction the lattice of exact relations has rank two. Taking a basis of this fixed lattice for the columns of $B$, we have $N_\Lambda \asymp_A R^2$. In the coordinates $\nu = \nu_{\mathcal C} + Bu$ the modulation is constant and $u \in R^{-1} \Z^2$. Poisson summation in both variables gives the factor $R^2$ and phases $R \phi_\xi$, where
\[
\phi_\xi(u, y) = \Phi(C_{\mathcal C}, \nu_{\mathcal C} + Bu, y) - \xi \cdot u, \qquad
\xi \in 2 \pi \Z^2 .
\]
Large $\xi$ give rapid decay as before. For the finitely many other frequencies, uniform positive definiteness of the Hessian in $u$ implies that on each segment in the convex slice the component of the gradient along the segment increases at a uniformly positive rate. In particular the distance between any two points is bounded by a constant times the distance between their gradients, and the set where $|\nabla_u \phi_\xi| \le h$ has area $O_A(h^2)$. We use this area estimate directly for the integral over the set with $h = R^{-1/2}$.
On the remaining dyadic shells $|\nabla_u \phi_\xi| \asymp h$ the derivatives of order $j$ of the cutoff and of $\tfrac{\nabla_u \phi_\xi}{|\nabla_u \phi_\xi|^2}$ are $O_A(h^{-j})$ and $O_A(h^{-1 - j})$, respectively, giving after two integrations by parts a bound of $O_A(h^2(Rh^2)^{-2})$. Summing this geometric series gives $O_A(R^{-1})$ uniformly in $y$, which on restoring the factor $R^2$ proves \eqref{eq5.11} pointwise.

In summing the squared bounds over cosets we shall need, for fixed $L > \max\{5, k + 2\}$, the function
\[
B_1(\zeta) = N_\Lambda \sum_{\mathcal C} \int_I\ang{D_{\mathcal C}}^{-L} \dd p .
\]
We claim that
\begin{equation}\label{eq5.12}
\|B_1\|_1 \lesssim UR^3, \qquad \|B_1\|_\infty \lesssim w R_A(R).
\end{equation}
Adding the $N_\Lambda$ vectors of $\Lambda$ of length at most $R$ to each representative gives disjoint sets of odd vectors of length $O(R)$, hence $O(R^3)$ vectors in all. The first bound follows on integrating each weight in $\zeta$ at a cost of $O(U)$.

For the second estimate fix $\zeta$ and count cosets with $|D_{\mathcal C}| \le h$ for some $p$, where $h \ge 1$. Since by \eqref{eq5.3} the derivative of $F_{{\mathrm{obs}}, i}$ keeps its sign, any two such times differ by $O \big(\tfrac{h U}{K} \big)$, even for distinct cosets. The remaining two derivative bounds allow us to compare the second centres at a common time and give
\[
|\ell_1 - \ell_2| \lesssim h U + \Big(\frac K H \Big) \frac{h U}{K} \lesssim h\Delta .
\]
As each of the $N_\Lambda$ translations above changes $\ell$ by only $O(R^{-5})$ in view of \eqref{eq5.7}, the estimate holds also for the translated indices. Subtracting one of these from all the others gives even vectors of length $O(R)$ on which the form has modulus $O(h\Delta)$. The lattice point comparison in Section \ref{Sec3} applied to the body in \eqref{eq1.8} gives
\[
N_\Lambda\,\#\{\mathcal C:\min_{p \in I} |D_{\mathcal C}| \le h\} \lesssim h^3 R_A(R).
\]
For each representative the set of admissible times has length $O \big(\tfrac{h UH}{K} \big) = O(hw)$, as $\partial_p G_{\mathrm{obs}}$ has constant sign and modulus comparable to $\tfrac K H$. Multiplying by the count and the weight, we are left with the sum of $O(w R_A(R) h^{4 - L})$ over dyadic $h \ge 1$, proving \eqref{eq5.12}.

To obtain the fourth moment we take $L^2_y$ norms in \eqref{eq5.8}, apply Minkowski's inequality and use \eqref{eq5.11} to get
\[
\begin{aligned}
\|f_*(\zeta, \cdot)\|_4^2
& \le \sum_{\mathcal C} \int_I \|\calS_{\mathcal C}(p, \zeta, \cdot)\|_4^2 \dd p + O_{N_1}(R^{-N_1})\\
& \lesssim B_1(\zeta) + O_{N_1}(R^{-N_1}).
\end{aligned}
\]
We square this inequality, integrate in $\zeta$ over the prescribed box and use \eqref{eq5.12} to get
\[
\|f_*\|_4^4 \lesssim \|B_1\|_1 \|B_1\|_\infty + R^{D_{\mathrm{vol}} - 2 N_1}
 \lesssim w R_A(R) UR^3.
\]
Combining this with \eqref{eq5.9} and applying $\|f_*\|_2^6 \le \|f_*\|_1^2 \|f_*\|_4^4$ proves the lemma.
\end{proof}

\subsection{Localization of the kernel}

We return to the wave kernel with $\chi$ as in Theorem \ref{Thm3.1}. To obtain the preceding sum we shall construct a linear operator $\mathscr T_b$ such that for suitable $0 < c < C$ in \eqref{eq3.9},
\begin{equation}\label{eq5.13}
\|\mathscr T_b K^\chi_{T, h}\|_1
 \le C'\int_{E_T} |K^\chi_{T, h}(g)| \dd g + C_L b^L \|h\|_2
 \qquad (L > 0).
\end{equation}
The central frequency cutoffs and the radial cutoffs on the additional planes are independent of time.

Fix $r_* \in (1, 2)$ and a compact interval $I_*\Subset(1, 2)$ about $r_*$. Choose $\psi_1$ smooth, even and nonnegative, of $L^2$ norm one, with compact support so close to zero that its Fourier transform is positive on $\sqrt{\supp \chi}$. For $r \in I_*$ and small $b$ define unit vectors and multipliers by
\begin{equation}\label{eq5.14}
\begin{split}
H_r(t') &= b^{-1/2} \psi_1 \Big(\frac{t' - r}{b} \Big), \\
m_r(E) &= F^\chi_{T, H_r}(E)
 = \sqrt b\,\chi(E) e^{\ii \frac{r \sqrt E}{b}} \widehat{\psi_1}(-\sqrt E).
\end{split}
\end{equation}

We first choose the central frequencies so that on the high planes only the lowest levels can occur. Here we take the high frequencies of $J_\mu$ without dividing by $a$. Their sum on the positive $a$-axis is $aE_f$ with $E_f = \tfrac f 2$. We may choose $E_*$ so close to the upper end of $\supp \chi$ that $\chi(E_*) > 0$ and
\[
a_{\circ} = \frac{E_*}{E_f}, \qquad
(E_f + 2) a_{\circ} > \sup \supp \chi .
\]
Put $v_* = \tfrac{r_*}{2 \sqrt{E_*}}$ and $\rho_* = a_{\circ} v_*$. In the partial Fourier transform take a nonnegative smooth cutoff supported in a small neighbourhood of $(a_{\circ}, 0, 0, 0, 0)$ and identically one on a smaller neighbourhood. Here we require a positive lower bound for the high frequencies and, more particularly, that their sum plus twice the smallest of them exceed $\sup \supp \chi$. We take the cutoff in \eqref{eq2.4} equal to one throughout this neighbourhood.

We use the full inversion integral in \eqref{eq2.4}, where the lower bound on the high frequencies and the estimate following \eqref{eq4.30} allow termwise integration. For fixed odd degrees on the high planes we denote by $E_{\mathrm{h}}$ the sum of the high frequencies weighted by these degrees and by $p_\zeta^{\mathrm{rem}}$ the heat kernel on the remaining planes. By Lemma \ref{Lem2.1}, for fixed $\mu$ and real $s$ we have $p_{1 - \ii s}^{\mathrm{rem}} = e^{\ii sL_{\mathrm{rem}}} p_1^{\mathrm{rem}}$ in $L^2$, where $L_{\mathrm{rem}}$ is the nonnegative operator on the remaining planes, including those of frequency zero.
Put $m^\flat(E) = e^E m_r(E)$. Apart from the spatial factors on the high planes the term in question is
\[
e^{-E_{\mathrm{h}}} \frac 1 {2 \pi} \int_{\R}
\widehat{m^\flat}(s) e^{\ii sE_{\mathrm{h}}}
e^{\ii s L_{\mathrm{rem}}} p_1^{\mathrm{rem}}\,\dd s
 = e^{-E_{\mathrm{h}}} m^\flat(E_{\mathrm{h}} + L_{\mathrm{rem}}) p_1^{\mathrm{rem}}.
\]
The integral converges absolutely in $L^2$ and vanishes by the spectral theorem for $E_{\mathrm{h}} > \sup \supp \chi$, even pointwise since the bound $(4 \pi)^{-1}$ on the heat factors along the integration line gives continuity in the remaining variables. Raising any one degree from one to three puts $E_{\mathrm{h}}$ above $\supp \chi$, so only the lowest levels remain.

Return to $X = bx,\ Z = b^2z$. Let $\Theta$ vary near zero, $\omega \in \R^k$ near a small positive vector $\omega_*$ and $\xi$ near a small $\xi_* > 0$. Denote by $\sigma, t$ the centres
\begin{equation}\label{eq5.15}
\sigma = U \omega, \qquad
t = H \big(|\omega|^{4/13} + K^{-1} \xi \big).
\end{equation}
In particular $t \asymp H$. Using $H^{13} = U^4$ and $K = U^{-2}$ we obtain
\[
\frac{F_1}{b} = K |\omega|^2
\left[\big(|\omega|^{4/13} + K^{-1} \xi \big)^{13} - |\omega|^4\right].
\]
We see in particular that $\tfrac{F_1}{b}$ and $\tfrac{F_2}{b}$ tend uniformly to
\[
13 |\omega|^{74/13} \xi, \qquad |\omega|^8 ,
\]
respectively. The values of these two limits at $(\omega_*, \xi_*)$ will be denoted by $\gamma_1, \gamma_2$. We can make them as small as we please while keeping both positive.

We write $\mathcal G(\Theta, \sigma, t)$ for the direct sum of the graph maps $G_0, G_1, G_2$ of the first and repeated blocks, each counted with its multiplicity, and $Y = (Y_0, Y_1, Y_2)$ for the corresponding bottom coordinates of $X$. In choosing the intervals in Section \ref{Sub5.4} we shall arrange that the three lengths $|Y_i|$ are positive and that the first coordinate in the first copy of $Y_1$ is bounded away from zero.
In this copy let $\Pi$ project onto the first upper coordinate of each of the $k$ chains specified after \eqref{eq3.2} and onto the second upper coordinate of the first chain.
For a bounded vector $V \in \ker\Pi$ we set
\begin{equation}\label{eq5.16}
\begin{gathered}
\begin{aligned}
Z_{d_0} &= \Omega,& Z_L &= -\Omega \nabla h_0(\Theta), \\
X_{\mathrm{bottom}} &= Y,& X_{\mathrm{top}} &= \mathcal G(\Theta, \sigma, t) Y + bV, \\
x^{\mathrm{add}}_j &= 2 H^{-1} \sqrt{y_j}\,\omega'_j,&
& \quad y_j > 0, \quad \omega'_j \in \mathbb S^1, \\
Z_{\mathbf s} &= b \zeta',& Z_\tau &= b \zeta_0,
\end{aligned}\\
Z_a = b \beta - \Theta \cdot Z_L - h_0(\Theta) \Omega
-\sigma \cdot Z_{\mathbf s} - tZ_\tau .
\end{gathered}
\end{equation}
Here $x^{\mathrm{add}}_j$ denotes the unscaled horizontal coordinate on the $j$-th additional plane, and the dot between matrices stands for the full trace product.
The intervals for $\Omega, \beta$ and $y_j$ will be chosen in Section \ref{Sub5.4} so that $\Omega$ is bounded away from zero and $y_j > 0$.
For $C_4$ sufficiently large we take the box
\[
|\zeta'|_\infty \le C_4 \frac K U, \qquad
|\zeta_0| \le C_4 \frac K H .
\]

Observe that $\nabla h_0(\Theta) = (J_P \Theta_2, -J_P \Theta_1)$ is an invertible linear map. Thus $\Omega, Z_L$ determine $\Theta$ and the absolute Jacobian in the matrix variable is comparable to one on our boxes. If $Y_{1, 1}$ denotes the bottom coordinate specified above, then
\[
\Pi X_{\mathrm{top}} = Y_{1, 1}(\sigma, -t \sigma_1).
\]
In particular we can recover $\sigma, t$ from the horizontal coordinates alone. The absolute Jacobian in the preceding display is $|Y_{1, 1}|^{k + 1} |\sigma_1| \asymp U$, and the change from $\omega, \xi$ to $\sigma, t$ gives an additional factor $U^k W$. For the last $k + 2$ central coordinates we get a Jacobian $b^{k + 2}$ with respect to $\zeta, \beta$. Taking Lebesgue measure $d\omega\dd \xi$ and arc length on each circle, we conclude that the density of Haar measure in the new coordinates is comparable to
\begin{equation}\label{eq5.17}
\begin{split}
V_b &= b^{-Q} b^{f - k - 1} U^k W U \Big(\frac b H \Big)^6 b^{k + 2}\\
 &= b^{-Q + f + 1} U^{k + 1} W \Big(\frac b H \Big)^6.
\end{split}
\end{equation}
Here $f - k - 1$ is the dimension of the space in which $V$ varies. On each additional plane the passage to polar coordinates in $X$ contributes the factor $2 \big(\tfrac b H \big)^2 \dd y_j \dd \omega'_j$.

In addition to the fixed cutoff in the central frequencies we use, at each of the points in \eqref{eq5.16}, smooth nonnegative cutoffs of compact support in
\begin{equation}\label{eq5.18}
\frac{L - a \Theta}{b}, \quad
\frac{\mathbf s - a \sigma}{b}, \quad
\frac{\tau - at}{\delta}, \quad
\frac{d_0 - d_{\mathrm{lin}}(a, L)}{b} - D_*^{\,0}, \qquad \delta = \frac b U ,
\end{equation}
where
\[
d_{\mathrm{lin}}(a, L) = a h_0(\Theta)
+\nabla h_0(\Theta) \cdot (L - a \Theta).
\]
Thus we have taken the differential of $a h_0 \big(\tfrac L a \big)$ at $(1, \Theta)$. We take each of these four cutoffs equal to one near the origin. The choice of the normal displacement $D_*^{\,0}$ will be made in step (ii) of Section \ref{Sub5.4}.

Let us first verify the norm estimate for the fixed cutoff and the four cutoffs in \eqref{eq5.18}. Fourier inversion expresses the resulting kernel as an integral of the original kernel evaluated at
\[
\big(x, z + b^{-1} \mathcal M_b(x, b^2 z)\,w' + w''\big)
\]
against fixed Schwartz functions of $w', w''$, the translation by $D_*^{\,0}$ contributing a factor of modulus one.
To estimate this displacement in the central variables we recall that $\tfrac{b}{\delta} = U$ and that $x$ alone determines $\sigma, t$, while $\Theta$ depends smoothly on $\Omega, Z_L$. As $|\Omega|$ stays away from zero, $\mathcal M_b$ and its first derivatives in $Z$ are bounded uniformly in $b$. We preserve these bounds on extending the matrix by a smooth cutoff in $Z$ supported on a slightly larger box where $|\Omega|$ is still bounded away from zero.

For points in \eqref{eq5.16} we have, even on slightly enlarged positive intervals in $y_j$,
\[
|X| \asymp 1, \qquad |Z| \lesssim 1, \qquad
|x^{\mathrm{add}}| \asymp H^{-1} = R.
\]
Here the choice of bottom coordinates bounds $|X|$ from below, while the upper bound on $|Z|$ follows from $\tfrac{bK}{U} = o(1)$ and $\tfrac{bK}{H} = o(1)$.
When $|w'|, |w''| \le b^{-1/2}$ the displacement in $Z$ is $O(b^{1/2})$. The translated points then belong to $E_T$ for suitable $c, C$. With $x, w', w''$ fixed the derivative of the extended displacement in $z$ has norm $O(b^{1/2})$. For small $b$ the Lipschitz constant is consequently less than $\tfrac 1 2$. Adding the displacement to the identity gives an injective map with Jacobian bounded away from zero, and changing variables in $z$ gives the first term in \eqref{eq5.13}.
When either $|w'|$ or $|w''|$ exceeds $b^{-1/2}$ we use $\|K^\chi_{T, h}\|_\infty \lesssim \|h\|_2$ from Lemma \ref{Lem2.2}, obtaining the second term from the rapid decrease of the Schwartz functions and the polynomial bound on the volume in \eqref{eq5.16}.

We use the extra room in the intervals to convolve in $y$ while keeping all other coordinates fixed. After multiplying by a smooth cutoff supported in the enlarged intervals we extend by zero and apply
\begin{equation}\label{eq5.19}
\prod_{j = 1}^3 m_j^{\mathrm{rad}}(H D_{y_j}), \qquad
D_{y_j} = -\ii \partial_{y_j}.
\end{equation}
Here the symbols are smooth and compactly supported. After convolution we cut back to the original intervals in $y$ and extend by zero outside \eqref{eq5.16}, taking both cutoffs to be products of nonnegative functions of one variable equal to one on smaller intervals.
Varying $y$ changes only the additional horizontal coordinates and hence leaves the cutoffs in \eqref{eq5.18} unchanged. Since the density of Haar measure is comparable to $V_b$ on both products of intervals, we may integrate first in $y$ and use the uniform $L^1$ bounds for the dilates of the convolution kernels. This proves \eqref{eq5.13} for the operator $\mathscr T_b$ so defined.

\subsection{The two scales of the phase}\label{Sub5.3}

The critical angles in \eqref{eq5.1} arise at frequency $R$, while the time $p$ in \eqref{eq5.4} comes from the critical point equations at frequency $b^{-1}$. In both integrations and in the proof of Lemma \ref{Lem5.2} we use the following uniform stationary phase formula.

Let $a_0$ be a smooth function of $d'$ variables supported in a fixed compact box and let $\phi$ be a real phase with uniformly bounded derivatives on a larger open box. We assume that there is just one critical point $z_c$ in this larger box, that $z_c$ remains in a compact subset of it and that the Hessian at $z_c$ is uniformly invertible. We also assume that on the support of $a_0$ outside any fixed neighbourhood of $z_c$ the gradient of the phase has a uniform positive lower bound in modulus. Then for $L_0 \ge 1$ we have
\begin{equation}\label{eq5.20}
\begin{split}
\int e^{\ii L_0 \phi} a_0
 &= e^{\ii L_0 \phi(z_c)} L_0^{-\frac{d'}{2}}
\left(\sum_{j = 0}^{l - 1} L_0^{-j} c_j+
O_l \big(L_0^{-l} \|a_0\|_{C^{2 l + c(d')}} \big)\right), \\
c_0 &= (2 \pi)^{\frac{d'}{2}} e^{\ii \frac{\pi\,\sgn(\phi''(z_c))}{4}}
|\det \phi''(z_c)|^{-1/2} a_0(z_c).
\end{split}
\end{equation}
Here $\sgn$ denotes the signature and each $c_j$ is a linear combination of derivatives of $a_0$ up to order $2j$ at $z_c$. The coefficients are smooth functions of phase derivatives there and inherit the bounds on parameter derivatives of the data. The expansion remains uniform as $z_c$ crosses the boundary of the support.
It suffices to take $c(d') = d' + 1$. Indeed, the Hessians at $z_c$ range over a compact set of invertible matrices. Hence the Morse coordinates are defined on balls of fixed radius and the derivatives of the change of variables and its inverse are uniformly bounded. Apart from the Gaussian factor, the Taylor remainder for the multiplier is $O_l(L_0^{-l} |\xi|^{2l})$. On restoring $L_0^{-\frac{d'}{2}}$, we need only $2l + d' + 1$ derivatives of the amplitude in the new coordinates for integrability at infinity. Away from a fixed neighbourhood of $z_c$ we integrate by parts.

In \eqref{eq2.4} write the variable of Fourier inversion as $\tfrac v b$. To express the integral in the coordinates picked out by the cutoffs, make the substitutions
\begin{equation}\label{eq5.21}
\begin{gathered}
\Theta^\sharp = \Theta + b l', \qquad \sigma^\sharp = \sigma + b h', \qquad
t^\sharp = t + \delta j', \\
L = a \Theta^\sharp, \qquad \mathbf s = a \sigma^\sharp, \qquad
\tau = at^\sharp, \qquad d_0 = a h_0(\Theta^\sharp) + bD', \\
\rho = av, \qquad u_0 = \frac 1 v, \qquad \eta' = vD'.
\end{gathered}
\end{equation}
The arguments of the first three cutoffs in \eqref{eq5.18} become $a l', a h', a j'$. In the fourth we use the fact that $h_0$ is quadratic to obtain the argument $D' - D_*^{\,0} + a b h_0(l')$. The absolute Jacobian of the change in the central variables is $a^{2P + k + 1} b^{2P + k + 1} \delta$, and the map $(\rho, u_0, \eta') \mapsto (a, v, D') = (\rho u_0, \tfrac 1 {u_0}, u_0 \eta')$ has determinant $-1$.

Having isolated the lowest level on each high plane we may localize $v$ to a compact subinterval of $(0, \infty)$, as in the proof of Lemma \ref{Lem4.1}. To do so we insert a smooth cutoff equal to one near all possible stationary values. On the support of the complementary cutoff we can integrate by parts in $E$ to gain any power of $\tfrac{b}{1 + |v|}$. The lowest coefficients and the remaining heat factors in \eqref{eq4.25} are bounded, so that the resulting error is rapidly decreasing throughout the region in \eqref{eq5.16}. We are thus led to consider the integral
\[
\frac{\sqrt b}{2 \pi b} \int e^{\ii \frac{r \sqrt E - vE}{b}}
e^E \chi(E) \widehat{\psi_1}(-\sqrt E) \dd E .
\]
There is just one critical point $E = \tfrac{u_0^2r^2}{4}$ and the second derivative of the phase there is $-\tfrac{r}{4E^{3/2}}$. In particular the factor $\sqrt b$ obtained from \eqref{eq5.20} cancels the power of $b$ in front of the integral. We are left with the phase $\tfrac{u_0r^2}{4b}$ and the leading amplitude does not vanish where $\chi \big(\tfrac{u_0^2r^2}{4} \big) > 0$.

We denote by $E(\Theta^\sharp, \sigma^\sharp, t^\sharp)$ the sum of the normalized high frequencies obtained by putting the Schur complement of the first block equal to zero and leaving the repeated blocks as they are. This sum is smooth with uniformly bounded derivatives, as is seen by writing it as a trace on the spectral subspace for the positive high frequencies and using the spectral gap.
For fixed $\rho, \eta'$ and offsets, $vJ_\mu$ is independent of $u_0$. Its first block differs from that defining $\rho E$ only by $b \eta' J_2$ in the lower right corner. If $E_{\mathrm{h}}^{\,0}(\Theta^\sharp, z)$ sums the normalized high frequencies of this block with Schur complement $zJ_2$, the correction to $\tfrac{\rho E}{b}$ is
\[
\frac{\rho}{b} \big(E_{\mathrm{h}}^{\,0}(\Theta^\sharp, \frac{b \eta'}{\rho})
-E_{\mathrm{h}}^{\,0}(\Theta^\sharp, 0) \big)
 = \eta'\int_0^1 \partial_z E_{\mathrm{h}}^{\,0}(\Theta^\sharp, \frac{sb \eta'}{\rho})\,\dd s .
\]
Since this expression and all its derivatives are bounded, we include its exponential in the amplitude.

For the Gaussian factors we need bounds on the projections of $X$ onto the high spectral subspaces and their derivatives in $l', h', j', \rho, u_0, \eta'$. The graph maps for the repeated blocks vanish for all $t$ when $\sigma = 0$, so all their pure derivatives of positive order in $t$ are $O(|\sigma|)$. Hence for the given bottom coordinates the offsets in \eqref{eq5.21} move points of the graphs by only $O(b)$ in the $X$ coordinates, since $U \delta = b$.
To compare the graphs with the small spectral planes we estimate the Schur complements in terms of
\begin{equation}\label{eq5.22}
L_* = \frac{bK}{UH} = o(1).
\end{equation}
For $j_1 + j_2 \ge 1$ we obtain from the monomials in \eqref{eq3.1} the bound
\[
|\partial_\sigma^{j_1} \partial_t^{j_2} \Big(\frac{F_i}{b} \Big)| \lesssim_{j_1, j_2}
K U^{-j_1} H^{-j_2}
\]
on the enlarged boxes.
Since the increments in $\sigma, t$ have sizes $b, \delta$, respectively, every derivative of $\tfrac{F_i}{b}$ of positive order in the offsets is $O(L_*)$, so the variation of $F_i$ is $O(b L_*)$. The normalized Schur complements and their indicated derivatives are therefore $O(b)$.
Now vary just the bottom $2 \times 2$ block so that the Schur complement moves along the segment from zero to its actual value. At zero the small spectral plane is the graph. Since the gap used in Section \ref{Sub4.4} to prove \eqref{eq4.19} and \eqref{eq4.20} persists on this segment, the derivatives of the Riesz projection remain uniformly bounded. Integration shows that it differs from the graph projection by $O(b)$, even after differentiation. By \eqref{eq5.16} the projections of $\tfrac X b$ onto the high spectral subspaces are thus bounded together with their derivatives.
The product of the high frequencies is the determinant of $\ii J_\mu$ on the positive high spectral subspace. Similarly, the real coefficient in the Gaussian is the positive square root of $-J_\mu^2$ on the high spectral subspace. These descriptions give smooth dependence on the parameters even at multiple eigenvalues. By \eqref{eq4.30} the lowest levels thus contribute a smooth amplitude bounded away from zero in modulus on fixed inner boxes.

For the small planes of the repeated blocks use $S$ of \eqref{eq4.21} at $\rho, \sigma^\sharp, t^\sharp, X$. In the first block let $f_0(\Theta^\sharp, z)$ be the normalized signed frequency at $z = \tfrac{D_0}{a}$, given near zero by \eqref{eq4.19}. Put
\begin{equation}\label{eq5.23}
\begin{split}
\phi_0 &= \Big(\frac{\rho}{b} \Big) f_0(\Theta^\sharp, \frac{b \eta'}{\rho}), \\
S_d(\rho, \Theta^\sharp, \eta';X_0) &= \frac 1 4 |V_0|^2 g_0(\phi_0),
\end{split}
\end{equation}
where $V_0$ is the projection of $X_0$ onto the small plane of the first block.
By \eqref{eq4.19} the difference between $\phi_0$ and $\tfrac{\eta'}{\sqrt{\det(I + (\Theta^\sharp)^\tp \Theta^\sharp)}}$ is $O(b)$ with all derivatives of fixed order on compact subsets of $\rho > 0$. The small plane projection tends to the graph projection. Our intervals keep the angles near zero in $(-\pi, \pi)$ throughout the compact range of $\rho$ (Section \ref{Sub5.4}). By the calculation after \eqref{eq4.25} the $2M + 1$ small planes contribute
\begin{equation}\label{eq5.24}
b^{2 M + 1} e^{\ii \frac{u_0(S + S_d)}{b}}
\end{equation}
multiplied by a smooth amplitude with modulus bounded below by a positive constant. Indeed, on writing the signed frequency in the form $bu_0 \phi$ we have
\[
\phi \coth((bu_0 - \ii) \phi) - \ii \phi \cot \phi = O(b), \qquad
\left|\frac{u_0 \phi}{\sinh((bu_0 - \ii) \phi)}\right| \asymp 1 .
\]
The apparent singularity at zero is removable, and the first estimate holds also after differentiation in $u_0, \phi$. Here it is important to use the actual values of $S, S_d$ at $b > 0$. Since $|X| \lesssim 1$, the exponent which remains on taking out the factor \eqref{eq5.24} is then bounded.

We next consider the three additional planes. Put $C' = \tfrac{a t^\sharp}{H}$ and $L_j' = C'A_j$, so that the frequency on the $j$-th plane in the original variables is $H L_j'$.
As in \eqref{eq4.30}, expanding \eqref{eq4.25} in $\theta$ with normalized circle measure, we obtain for positive odd $k'_j$ the factor $e^{\ii \frac{\rho t^\sharp A_j k'_j}{b}}$. The heat factor and $e^{-\ii k'_j \theta}$ both change sign on translation by $\pi$. Thus for odd $k'_j$ we may integrate over $(0, \pi)$ with twice the normalized measure. The latter integral defines the coefficients also for real $\nu = \tfrac{k'}{R}$.

To localize all three angles we choose $\tau_0 > 0$ so small that $\tau_0 A_j$ belongs to $(0, \tfrac{\pi}{2})$ for each index. With $\nu^*$ a vector of small positive entries and $C_*$ the limiting value of $C'$ at the central critical point, we specify $\nu^*$ and $C_*$ after \eqref{eq5.29}. The intervals in $y_j$ and the symbol supports in \eqref{eq5.19} will have respective centres
\begin{equation}\label{eq5.25}
\frac{\nu_j^*\sin^2(\tau_0 A_j)}{C_* A_j},
 \qquad - C_* A_j \cot(\tau_0 A_j).
\end{equation}
We take the symbols nonnegative, supported on the negative half-line and equal to one near the indicated centres.

We may omit the degrees $k'_j > H^{-2}$, for $L_j' \asymp 1$ and their Fourier coefficients have absolute sum $O(H^{-1} e^{-\frac c H})$ by \eqref{eq4.30}. On one plane write $y = y_j$, $L = L'_j$, $m = m_j^{\mathrm{rad}}$ and $D_y = -\ii \partial_y$. On the larger positive interval in $y$ we have $|x^{\mathrm{add}}_j|^2 = 4H^{-2} y$, so the damping factor in \eqref{eq4.25} is bounded by
\[
\exp \big(-\frac{c}{H^2 + \sin^2 \theta} \big).
\]
Put $s = |\sin \theta|$. For $s \le H$ the last bound gives rapid decrease, which is preserved on applying the multiplier since its convolution kernel has uniformly bounded $L^1$ norm. For $s \ge H$ set $\xi_\theta = -L \cot \theta$ and write the heat factor, including the spatial cutoff, as $H e^{\ii \frac{\xi_\theta y}{H}} a_H(y)$. The exponent remaining in $a_H$ is $-y D_H$, where
\[
D_H = \frac L H \left(\coth(HL - \ii \theta) - \ii \cot \theta\right),
 \qquad |D_H| \lesssim s^{-2}, \qquad \Rea D_H \gtrsim s^{-2}.
\]
To obtain the upper estimate we integrate the derivative of $\coth$ along a horizontal segment, while for the lower one we use
\[
\Rea D_H = \frac{L \sinh(HL) \cosh(HL)}
{H(\sinh^2(HL) + s^2)}.
\]
On its fixed compact support $a_H$ satisfies $|\partial_y^r a_H| \le C_r s^{-1 - 2r} e^{-\frac{c'}{s^2}}$. As the exponential absorbs all negative powers of the sine arising from differentiation in $y$, we can translate the Fourier variable and expand the symbol by Taylor's formula to get
\[
m(HD_y) \big(e^{\ii \frac{\xi_\theta y}{H}} a_H \big)
 = e^{\ii \frac{\xi_\theta y}{H}}
\left(\sum_{r = 0}^{N - 1} \frac{H^r}{r!} m^{(r)}(\xi_\theta) D_y^r a_H
+O_N(H^N)\right).
\]
The Taylor remainder for $m(\xi_\theta + H \xi)$ contributes at most $C_N H^N \int |\xi|^N |\widehat a_H(\xi)| \dd \xi = O_N(H^N)$ uniformly in $\theta$, allowing absolute summation of the errors over the indices.

The finite sum can be nonzero only for $r_j:=-L_j'\cot \theta$ in $\supp m_j^{\mathrm{rad}} \subset (-\infty, 0)$. In particular $0 < \theta < \tfrac{\pi}{2}$, and when $\tfrac{C'}{C_*}$ is close to one, restricting $r_j$ to a neighbourhood of the centre in \eqref{eq5.25} confines $\theta$ to a small arc about $\tau_0 A_j$. On this arc Taylor expansion removes the singularity of $D_H$ at $H = 0$ and gives uniform bounds on all amplitude derivatives in $L, \theta, y$. Together the radial oscillation and Fourier character give at frequency $R$ the phase
\[
-\nu_j \theta - L_j' y_j \cot \theta .
\]
There the second derivative $-2L_j'y_j \csc^2 \theta \cot \theta$ is negative and bounded away from zero. In terms of the radial frequency the critical point equation is
\[
\nu_j = L_j'y_j \csc^2 \theta = y_j \big(L_j' + \frac{r_j^2}{L_j'} \big).
\]
By the choice in step (i) of Section \ref{Sub5.4} the corresponding $\nu_j$ lie strictly inside a fixed interval about $\nu_j^*$. We may insert a smooth cutoff supported there and equal to one near these values, for on the complementary support the angular derivative has modulus $\gtrsim 1 + \nu_j$ and integration by parts gives rapid decay. Even on slightly larger boxes $\tfrac{C'A_jy_j}{\nu_j}$ stays in a compact subinterval of $(0, 1)$, so we have a unique critical angle in $(0, \tfrac{\pi}{2})$ depending smoothly on the parameters.
Applying \eqref{eq5.20} in $\theta$ gives a factor $H^{3/2}$ on each plane, including the heat factor $H$. The coefficients depend smoothly on real $\nu$ in the given boxes, with leading coefficient nonzero on the inner boxes. Multiplication over the three planes gives
\begin{equation}\label{eq5.26}
H^{9/2} e^{\ii \frac{\rho t^\sharp\ell}{b} + \ii R \Phi(C', \nu, y)}
\end{equation}
times a smooth amplitude for each index in the support. There are only $O(R^6)$ triples with $k'_j \le H^{-2}$, so by expanding far enough we may sum the errors in absolute value before the central integrations and still have arbitrary decay.

\subsection{A common time parameter and the two centres}\label{Sub5.4}

On adding the contribution $\tfrac{\mu(Z)}{b^2}$ from Fourier inversion in the central variables we obtain at frequency $b^{-1}$ the phase
\begin{equation}\label{eq5.27}
\begin{split}
\rho E_\ell + u_0 \calP, \qquad
E_\ell &= E(\Theta^\sharp, \sigma^\sharp, t^\sharp) + t^\sharp\ell, \\
\calP &= \frac{r^2}{4} + \rho \beta + \Omega \eta' + S_d + S\\
& \quad + \rho \big(b h' \cdot \zeta' + \delta j'\zeta_0
+b \Omega h_0(l') \big).
\end{split}
\end{equation}
Indeed our choice $Z_L = -\Omega \nabla h_0(\Theta)$ cancels the term linear in $l'$ in the contribution of $d_0$, giving
\[
\frac{\mu(Z)}{b} = a \big(\beta + b h' \cdot \zeta' + \delta j'\zeta_0 + b \Omega h_0(l') \big) + D'\Omega .
\]
For stationary phase in $(\eta', \rho, u_0)$, we include $e^{\ii R \Phi}$ in the amplitude. With offsets fixed, $E_\ell$ is independent of $(\eta', \rho, u_0)$. Also $\calP$ is independent of $u_0, \ell, \nu, y$, since these variables enter neither $S_d$ nor $S$. This lets us solve the equations in succession.

Choose a product of compact intervals in $\eta', \rho, u_0$ containing the support in its interior and on which $\rho, u_0 > 0$. We have to solve the equations
\[
\calP_{\eta'} = 0, \qquad \calP = 0, \qquad E_\ell + u_0 \calP_\rho = 0 .
\]
Assume $\calP_{\eta'\eta'} \gtrsim 1$ and opposite signs of $\calP_{\eta'}$ at the ends of the interval in $\eta'$ for every $\rho$. Inserting the unique root of $\calP_{\eta'} = 0$ into $\calP$ gives $\calP_0(\rho)$ with derivative $\calP_\rho$ at the root. If also $-\calP_0' \gtrsim 1$, there is at most one critical point and the remaining coordinates satisfy
\begin{equation}\label{eq5.28}
\calP_0(\rho_c) = 0, \qquad
u_c = -\frac{E_\ell}{\calP_0'(\rho_c)}.
\end{equation}
Notice in particular that $\rho_c$ does not depend on the index $k'$. At any such critical point the last column of the Hessian in $(\eta', \rho, u_0)$ is $(0, \calP_0', 0)^\tp$ and its determinant is $-u_c \calP_{\eta'\eta'}(\calP_0')^2$.
Assume that the critical point exists. Consider a point of our product of intervals at which the gradient has length at most $\eps$. Then by strict convexity $\eta'$ is within $O(\eps)$ of the root corresponding to $\rho$. From the estimate for the derivative with respect to $u_0$ we get $|\calP_0(\rho)| \lesssim \eps$, whence $|\rho - \rho_c| \lesssim \eps$. The estimate for the derivative with respect to $\rho$ gives in turn $|u_0 - u_c| \lesssim \eps$. This is the bound needed in \eqref{eq5.20}.

At zero offsets $(l', h', j') = 0$, prescribe $\rho_c = p$. Solve $\calP_0(p) = 0$ for the time $r = r(p)$. Near the solution at $r = r_*$ constructed below we have $\partial_r \calP_0 = \tfrac r 2$, so
\begin{equation}\label{eq5.29}
\frac{dr}{dp} = -\frac{2 \calP_0'(p)}{r} \asymp 1 ,
\end{equation}
where the prime denotes differentiation at fixed $r$. This change of variables is independent of $\zeta, y, k'$. We keep $r(p)$ when the offsets vary.

We choose the intervals to meet both the angular and the central conditions.

\begin{enumerate}
\item
We first fix the relative widths of the angular intervals. Let $\vartheta_j = \tau_0 A_j$, $L_{j,*} = C_* A_j$ and $y_{j,*} = \tfrac{\nu_j^*\sin^2 \vartheta_j}{L_{j,*}}$. We can rewrite the equation for the critical angle just before \eqref{eq5.26} as
\[
\frac{\nu_j}{\nu_j^*}
 = \frac{y_j}{y_{j,*}} \sin^2 \vartheta_j
\left(\frac{L'_j}{L_{j,*}}
+\frac{\Big(\frac{r_j}{L_{j,*}} \Big)^2}{\frac{L'_j}{L_{j,*}}}\right).
\]
Take a small outer interval about $1$ for $\tfrac{\nu_j}{\nu_j^*}$ so that $0 < \tfrac{L'_j y_j}{\nu_j} < 1$ provided $\tfrac{C'}{C_*}$ and $\tfrac{y_j}{y_{j,*}}$ are sufficiently close to one. The expression on the right in the last display is equal to one at $\big(\tfrac{C'}{C_*}, \tfrac{y_j}{y_{j,*}}, \tfrac{r_j}{L_{j,*}} \big) = (1, 1, -\cot \vartheta_j)$. Thus we can take small intervals about the three indicated values such that at every angular critical point $\tfrac{\nu_j}{\nu_j^*}$ belongs to the interior of the outer interval. This can be done with relative widths depending only on $\vartheta_j$.

\item
Next choose $\omega_*, \xi_*$ so small that $\rho \gamma_i$ remains close to zero for all $\rho$ in the compact interval allowed by the cutoffs in $a, v$. In view of $\tfrac{t^\sharp}{H} = |\omega|^{4/13} + O(K^{-1} + \tfrac{\delta}{H})$ we can restrict $a, \omega$ to neighbourhoods of $a_{\circ}, \omega_*$ in such a way that $C' = \tfrac{a t^\sharp}{H}$ meets the requirement in (i) as long as $C_*$ is sufficiently close to $a_{\circ} |\omega_*|^{4/13}$.
Take $\eta'_*$ small but different from zero and put $D_*^{\,0} = \tfrac{\eta'_*}{v_*}$. As $g_0''(0) = \tfrac 2 3$ we may take the fourth cutoff in \eqref{eq5.18} so that $\eta' = vD'$ remains in an interval about zero on which $g_0'' > 0$. We choose the product of intervals for $(\eta', \rho, u_0)$ to contain in its interior both the support and the point $(\eta'_*, \rho_*, \tfrac 1 {v_*})$.

For $\Theta = 0$ and $(\omega, \xi) = (\omega_*, \xi_*)$ the functions $S_d, S$ have the respective limits
\[
S_{d,*}(\eta') = \frac 1 4 |Y_0|^2 g_0(\eta'), \qquad
S_*(\rho) = \frac 1 4 \sum_{i = 1}^2 |Y_i|^2 g_0(\rho \gamma_i).
\]
For now let $Y$ vary, requiring only that each $Y_i$ and the first coordinate specified before \eqref{eq5.16} be nonzero. Set
\[
\Omega_* = -S_{d,*}'(\eta'_*), \qquad
\beta_* = -\frac{\frac{r_*^2}{4} + \Omega_*\eta'_* + S_{d,*}(\eta'_*) + S_*(\rho_*)}{\rho_*}.
\]
We have $\Omega_* \ne 0$ by $g_0'(0) = 0$ and $g_0'' > 0$. With this choice, at $r = r_*$ the first two equations in the limit are satisfied at $\eta'_*, \rho_*$. Moreover, using $\tfrac{r_*^2}{4 \rho_*} = v_*E_f$ we get $\beta_* + S_*'(\rho) = -v_*E_f + O(|Y|^2)$ uniformly throughout the interval.

\item
To choose the index box we evaluate \eqref{eq5.28} at the limiting positions and obtain
\[
u_c^\infty(s') = -\frac{E_f + |\omega_*|^{4/13} s'}{\beta_* + S_*'(\rho_*)}.
\]
The critical point is easily located for small bottom coordinates. As $Y \to 0$ we have $u = u_c^\infty(0)$ tending to $\tfrac 1 {v_*}$, so we can choose $Y$ as in (ii) so small that $\rho_*u, u \eta'_*, \tfrac 1 u$ lie strictly inside the intervals on which the respective cutoffs in $a, D', v$ are one. We may at the same time require $\chi \big(\tfrac{u^2r_*^2}{4} \big) > 0$ and take $\rho_*u |\omega_*|^{4/13}$ within the range prescribed for $C_*$ in (ii). From now on the bounds for the inverse Hessian may depend on this choice of $Y$.

We now take the positive entries of $\nu^*$ so small that the outer box in (i) has diameter less than one and all the strict inequalities hold with $u = u_c^\infty(A \cdot \nu)$ throughout this box. Then $C_* = \rho_*u_c^\infty(A \cdot \nu^*) |\omega_*|^{4/13}$ fixes the centres in \eqref{eq5.25}, near which we take the spatial cutoffs and symbols equal to one, with supports as in (i).

\item
At the limiting centre $\calP_{\eta'\eta'} = \tfrac{|Y_0|^2g_0''(\eta')}{4}$ is uniformly positive throughout the interval. With zero offsets \eqref{eq4.20}, \eqref{eq5.15} and \eqref{eq5.23} give convergence in the $C^2$ norm in the stationary phase variables, uniformly on compact position boxes. For small enough boxes we retain $\calP_{\eta'\eta'} \gtrsim 1$, opposite signs and a uniform lower bound in modulus for the endpoint values of $\calP_{\eta'}$, and $-\calP_0' \gtrsim 1$.
At the root of $\calP_{\eta'} = 0$ with $\rho = p$ we solve $\calP = 0$ for $r > 0$, using $\partial_r \calP = \tfrac r 2$ and $\partial_r \calP_{\eta'} = 0$. Shrinking the position boxes keeps the solution in the interior of $I_*$ for all $p$ in a common compact interval $I$ of positive length about $\rho_*$. We take $I$ and the boxes small enough to preserve the strict inequalities in (iii) uniformly for $\nu$ in the outer box.

At the limiting centre the critical angles are $\vartheta_j$, so that the radial cutoffs are evaluated at $-L_{j,*} \cot \vartheta_j$. We first fix an inner box in $y$ on which the cutoffs at the critical points equal one for all nearby parameters. With this box fixed, we shrink the remaining inner boxes and the position boxes so that the points in \eqref{eq5.6} lie inside it at a fixed positive distance from its boundary.
\end{enumerate}

To allow for bounded offsets, observe that for fixed $C_4$ the last line of \eqref{eq5.27} is $O(L_*)$, also after differentiation in the stationary phase variables. The estimates after \eqref{eq5.22} give a change in $S, S_d, E_\ell$ of $O(L_*)$ with the same derivative bounds, as $\delta\ell = O \big(\tfrac{\delta}{H} \big) = O(L_*)$. By the lower bound on $\calP_{\eta'\eta'}$ the change is therefore $O(L_*)$ in the solution for $\eta'$ at fixed $\rho$, and likewise in $\calP_0$ and $\calP_0'$.
Consequently $\calP_0$ still has opposite signs at fixed small distances on either side of $p$, uniformly for $p \in I$. As $-\calP_0' \gtrsim 1$ we have $\rho_c = p + O(L_*)$, and by \eqref{eq5.28} the change in $u_c$ satisfies the same bound. In particular the critical point remains in the enlarged product of intervals. For every $\nu$ in the outer box the angular inequalities hold both near the support and near the critical point.

To specify the centres write $E^0 = E(\Theta, \sigma, t)$ and let $v_\ell$ be the value of $\tfrac 1 {u_c}$ at zero offsets. By \eqref{eq5.28} we have
\[
v_\ell = -\frac{\calP_0'(p)}{E^0 + t\ell}, \qquad C = \frac{pt}{Hv_\ell}.
\]
Here the prime denotes differentiation with $r$ fixed. Thus $v_\ell$ and $C$ have uniformly bounded derivatives in $p, s' = H\ell$. For the centres in \eqref{eq5.2} we take
\begin{equation}\label{eq5.30}
F_{\mathrm{obs}}(p) = -\frac{S_\sigma}{p}, \qquad
G_{\mathrm{obs}}(p, \ell) = -\frac{S_t}{p} - v_\ell(E_t^0 + \ell).
\end{equation}
Here we differentiate with $X$ fixed before setting $\rho = p$ and substituting the normalized coordinates in \eqref{eq5.15}.

We now verify \eqref{eq5.3}. We claim that for $j = \sigma_1, t$ the principal contribution to $\partial_p(-\tfrac{S_j}{p})$ is
\begin{equation}\label{eq5.31}
-\frac 1 4 |V_1|^2\, g_0''\Big(\frac{p f_1}{b} \Big)
\Big(\frac{f_1}{b} \Big) \Big(\frac{\partial_j f_1}{b} \Big).
\end{equation}
Indeed, putting $a_i = \tfrac{|V_i|^2}{4}$ and $u_i = \tfrac{f_i}{b}$ we obtain
\[
\partial_p(-\frac{S_j}{p})
 = -\sum_{i = 1}^2 a_i g_0''(p u_i) u_i \partial_j u_i
-\sum_{i = 1}^2(\partial_j a_i) \partial_p \big(\frac{g_0(pu_i)}{p} \big).
\]
The projection and angle bounds control the second sum. In the first sum the term for $i = 2$ is $O \big(\tfrac 1 U \big)$ for the derivative in $\sigma_1$ and vanishes for the derivative in $t$ since the second repeated block is independent of $t$. Differentiating in $p$ the term with $v_\ell$ in \eqref{eq5.30} gives $O \big(\tfrac 1 H \big)$. For the main term use \eqref{eq3.1}, \eqref{eq4.20} and \eqref{eq5.15} to get
\[
\frac{\partial_{\sigma_1} f_1}{b}
 = -\frac{4 |\sigma|^4 \sigma_1}{b} + o \Big(\frac K U \Big), \qquad
\frac{\partial_t f_1}{b}
 = \frac{13 |\sigma|^2 t^{12}}{b} + o \Big(\frac K H \Big).
\]
Indeed, in $\partial_{\sigma_1} \big(\tfrac{F_1}{b} \big)$ the term in which the derivative falls on $|\sigma|^2$ is only $\tfrac{2 \sigma_1 F_1}{b |\sigma|^2} = O \big(\tfrac 1 U \big)$. The leading terms remain unchanged when we pass to $f_1$, in view of $c_1 = 1 + O(U^2)$, $\partial_\sigma c_1 = O(U)$, $\partial_t c_1 = O(U^2)$ and $\tfrac{F_1}{b} = O(1)$. They are of orders $\tfrac K U$ and $\tfrac K H$, respectively, since $\tfrac{U^5}{b} = \tfrac K U$ and $\tfrac{U^2H^{12}}{b} = \tfrac K H$. Our choice of boxes ensures that the remaining factors in \eqref{eq5.31} are bounded away from zero in modulus.
For the last of the three estimates we observe that
\[
\partial_\ell G_{\mathrm{obs}}
 = -v_\ell\,\frac{E^0 - tE_t^0}{E^0 + t\ell}
\]
is comparable to one in modulus throughout the intervals, as $E^0$ stays away from zero and $tE_t^0$ tends to zero, proving \eqref{eq5.3}. The same monomial estimates in \eqref{eq5.30} give $|F_{\mathrm{obs}}| \lesssim \tfrac K U$ and $|G_{\mathrm{obs}}| \lesssim \tfrac K H$. The constants involve only the equations at zero offsets, so we can fix $C_4$ large enough that the box contains all the sets $|D_{k'}| \le 1$ in $\zeta$, and then take $b$ sufficiently small.

\subsection{Stationary phase and the mixed norm estimate}

We are now in a position to apply stationary phase at time $r(p)$ in the three variables $(\eta', \rho, u_0)$. The subsequent integration in $(l', h', j')$ will give decay away from the two centres.
Since the angular exponential is defined only where the critical angle exists, we use the intervals in Section \ref{Sub5.4} to choose a smooth cutoff in $a = \rho u_0$ equal to one near the amplitude support and the critical points and supported where $0 < \tfrac{C'A_jy_j}{\nu_j} < 1$ for each $j$. Multiplying $e^{\ii R \Phi(C', \nu, y)}$ by this cutoff and extending by zero gives a function on the full box with derivatives of order $m$ bounded by $O_m(R^m)$. Applying \eqref{eq5.20} to the phase in \eqref{eq5.27} in the variables $(\eta', \rho, u_0)$, we obtain the factor
\begin{equation}\label{eq5.32}
b^{3/2} e^{\ii \frac{\rho_c E_\ell}{b} + \ii R \Phi(C_c, \nu, y)}, \qquad
C_c = \frac{\rho_c u_c t^\sharp}{H} .
\end{equation}
The smooth leading amplitude has a uniform positive lower bound in modulus on the inner boxes at zero offsets. The term of order $j$ in \eqref{eq5.20} involves at most $2j$ derivatives of $e^{\ii R \Phi}$, so division by \eqref{eq5.32} leaves $b^j$ times a polynomial in $R$ of degree at most $2j$ with smooth coefficients having uniformly bounded derivatives. Under the same normalization the remainder after $l$ terms is $O_l(R^c(bR^2)^l)$ for fixed $c$, and outside a neighbourhood of the critical point integration by parts gives $O_l((bR)^l)$.

In integrating with respect to $l', h', j'$ we take out the exponentials of \eqref{eq5.32} with the offsets set equal to zero. Recall that at zero offsets $\rho_c E_\ell$ takes the value $p(E^0 + t\ell)$. To compute the first derivatives of the critical value we need only differentiate \eqref{eq5.27} with respect to the offsets and then evaluate at the critical point, since the other terms vanish by stationarity. At zero offsets we obtain, on dividing by $b$,
\begin{equation}\label{eq5.33}
\begin{aligned}
\partial_{l'} \colon & \quad p E_\Theta^0 + v_\ell^{-1} \partial_\Theta S_d, \\
\partial_{h'} \colon & \quad p E_\sigma^0 + \Big(\frac{p}{v_\ell} \Big)(\zeta' - F_{\mathrm{obs}}), \\
\partial_{j'} \colon & \quad \Big(\frac{p}{v_\ell} \Big) \frac{\zeta_0 - G_{\mathrm{obs}}}{U} .
\end{aligned}
\end{equation}
In the first line the derivative of $S_d$ with respect to $\Theta^\sharp$ is taken at fixed position and fixed values of the variables of stationary phase. The expressions in this line and the term $p E_\sigma^0$ in the second line are bounded.

After removing the linear terms in \eqref{eq5.33} estimate the Taylor remainder at fixed $\zeta$. Treat $s'$ and $\nu$ as independent until the final substitution. The first derivatives of \eqref{eq5.27} in the offsets are $O(L_*)$ and those of order at least two are $O_j(L_*^2 + b)$. These bounds persist after differentiation in the stationary phase variables and in $p, s', \nu, y$.
In estimating the derivatives of $S$ we have to account for the small frequencies. Differentiation in $h', j'$ gives factors of $b, \delta$, respectively, so that for $m + n \ge 1$ the monomial bounds in Section \ref{Sub5.3} following \eqref{eq5.22} give
\[
|\partial_{h'}^m \partial_{j'}^n \Big(\frac{F_i}{b} \Big)|
 \lesssim_{m, n} K \Big(\frac b U \Big)^m \Big(\frac{\delta}{H} \Big)^n
 \le L_*^{m + n}.
\]
The derivatives of order $r$ of $c_i$ and of the projections with respect to the offsets are $O_r(\delta^r)$. Since $\tfrac{F_i}{b} = O(1)$ and the angles stay in a compact subinterval of $(-\pi, \pi)$, the chain rule gives the bound $L_*^{m + n}$ also for the corresponding derivatives of $\tfrac{f_i}{b}$ and $S$, uniformly after further differentiation in $\rho$.
For the part containing $E_\ell$ note that $\delta\ell = O \big(\tfrac{b}{UH} \big)$ and write $t^\sharp\ell = \big(\tfrac{t^\sharp}{H} \big) s'$. In the central Fourier pairing the coefficients of the linear terms are $O(L_*)$ by the bounds on $\zeta$, while the quadratic term is $O(b)$. The remaining coefficients are smooth with bounded derivatives, in the case of $r(p)$ by \eqref{eq5.29} and the implicit equation at zero offsets.

The same estimates hold for the critical point and the critical value. On differentiating the critical point equations once we obtain the derivative of the critical point by applying the inverse Hessian to a vector of size $O(L_*)$. At each successive differentiation we isolate the term containing the highest derivative of the critical point. By induction each remaining term contains either two factors of size $O(L_*)$ or one of size $O_j(L_*^2 + b)$.
In $p, s', \nu, y$ alone, implicit differentiation gives uniform bounds of all orders by the phase estimates and the determinant bound in Section \ref{Sub5.4}. Differentiating the inverse matrix gives the same bounds for the inverse Hessian at the critical point.
To see what remains in the exponent after removal of the linear terms in \eqref{eq5.33}, recall that
\begin{equation}\label{eq5.34}
\frac{L_*^2}{b} = \frac{bK^2}{U^2 H^2} = o(1), \qquad
R L_* = \frac{bK}{U H^2} = o(1).
\end{equation}
In fact if we put $z' = (l', h', j')$ and $B(z') = \rho_c(z') E_\ell(z')$, Taylor's formula gives
\[
\frac{B(z') - B(0) - B'(0) z'}{b}
 = \int_0^1(1 - s)\,
\frac{{z'}^\tp B''(sz') z'}{b}\,\dd s .
\]
In obtaining the preceding bounds we may take the offsets in a fixed box about the origin and enlarge the intervals for the variables of stationary phase slightly. The estimates therefore apply on the entire segment occurring in the last integral. It follows that the integral and its derivatives in the parameters just specified are $O(|z'|^2)$. Its derivatives in the offsets are bounded uniformly.

In the angular phase all derivatives of $C_c$ of positive order in the offsets are $O(L_*)$, even after parameter differentiation. Since $C_c = C$ at zero offsets, $C_c - C = O(L_*)$ with the same derivative bounds. Integration of $\partial_C \Phi$ from $C$ to $C_c$ gives $R(\Phi(C_c, \nu, y) - \Phi(C, \nu, y)) = O(RL_*) = o(1)$, also after all the indicated differentiations.
The graph estimates after \eqref{eq5.21} bound the projections of $\tfrac X b$ onto the high spectral subspaces together with their derivatives, so the amplitudes for the lowest levels retain their derivative bounds at the critical point.

In applying Lemma \ref{Lem5.2} we fix $\Theta, \omega, \xi, Y, V, \Omega, \beta$ and the directions on the circles, so that $\lambda = \tfrac t b \asymp \tfrac H b$ is independent of $p, \zeta, y, k'$. Keeping in the phase only the two linear terms involving $D_{k'}$, we obtain from \eqref{eq5.33} the following integral in the offsets
\begin{equation}\label{eq5.35}
\int e^{\ii (p/v_\ell)(h',j')\cdot D_{k'}}
a_1(l', h', j';p, \zeta, s', \nu, y) \dd l'\dd h'\dd j' .
\end{equation}
Here we include the exponentials of the bounded terms in \eqref{eq5.33} and of the Taylor remainders in $a_1$, which has compact support in the offsets and bounded derivatives in them and in $p, s', \nu, y$, uniformly for $\zeta$ in its box.

We first differentiate the two centres. For $j \ge 1$ their derivatives in $p$ of order $j$ are $O_j \big(\tfrac K U \big)$ and $O_j \big(\tfrac K H \big)$, respectively, by \eqref{eq5.30}. This bounds $(w \partial_p)^j D_{k'}$ uniformly since $\tfrac{wK}{U} = H$ and $\tfrac{wK}{UH} = 1$.
In $\nu$ an admissible directional derivative of $\ell$ is at most $U$ in absolute value, and $\partial_\ell^j G_{\mathrm{obs}} = O_j(H^{j - 1})$ by the formula for $v_\ell$, even after differentiation in $p$. Thus $j$ such derivatives of $\tfrac{G_{\mathrm{obs}}}{U}$ give $O_j((UH)^{j - 1})$.
For each product $\D$ in \eqref{eq5.5} we now have $\bigl|\D\bigl((p/v_\ell) D_{k'}\bigr)\bigr| \lesssim_\D\ang{D_{k'}}$. Differentiating the exponential costs at most one power of the weight per derivative, but as $\tfrac{p}{v_\ell} \asymp 1$, we gain arbitrarily many powers by integrating by parts in $(h', j')$ in \eqref{eq5.35}, obtaining rapid decay in $|D_{k'}|$, as required in \eqref{eq5.5}.

For the lower bound on the inner boxes we suppose $|D_{k'}| \le c_0 \le 1$. To estimate the leading term of \eqref{eq5.35} we set aside the first three cutoffs in \eqref{eq5.18} and compare the remaining smooth factor with its value at zero offsets.
There the scalar factor is nonzero by the choice of $\chi$ in step (iii) of Section \ref{Sub5.4}, the radial symbols are one and the Gaussian and Hessian factors in \eqref{eq5.20} are bounded away from zero in modulus. By compactness we have a uniform lower bound $c > 0$ for the modulus of the smooth factor at zero.
For $|D_{k'}| \le 1$ the first derivatives of this factor with respect to the offsets are bounded independently of the widths of the three cutoffs, by \eqref{eq5.33} and \eqref{eq5.34}. This bound also holds with the exponential in \eqref{eq5.35} included. Since the arguments of the cutoffs are $(\rho_c u_c) l', (\rho_c u_c) h', (\rho_c u_c) j'$ with $\rho_c u_c \asymp 1$, we may choose the widths so small that throughout the common support the smooth factor differs from its value at zero by less than $\tfrac c 2$.
The product of the cutoffs is nonnegative and equal to one on a common smaller box. Replacing the factor by its value at zero and subtracting the absolute error, we see that the leading term has modulus at least $\tfrac c 2$ times the integral of this product. With the widths fixed the extra powers of $H$ or $bR^2$ allow us to absorb the higher terms, and the choice of inner boxes in step (iv) of Section \ref{Sub5.4} gives \eqref{eq5.6}.

For the overall factor we multiply the Jacobian in \eqref{eq5.21} by the factors in \eqref{eq5.24}, \eqref{eq5.26} and \eqref{eq5.32}, obtaining
\begin{equation}\label{eq5.36}
A_b = b^{2 P + k + 1} \delta\, b^{2 M + 1} b^{3/2} H^{9/2}.
\end{equation}
At zero offsets the phase term $\tfrac{p E^0}{b}$ is independent of the index, while $\tfrac{p t\ell}{b} = \lambda p\ell$ gives precisely the modulation in \eqref{eq5.4}. For a smooth cutoff $0 \le \kappa_0 \le 1$ supported in the interior of $I$ and equal to one on the inner interval we obtain, with $A_b$ as in \eqref{eq5.36},
\[
\kappa_0(p)(\mathscr T_b K^\chi_{T, H_{r(p)}})(g)
 = A_b e^{\ii \frac{p E^0}{b}} \big(\calS(p, \zeta, y) + O_{N_1}(R^{-N_1}) \big).
\]
For given $N_1$ we take sufficiently many terms in the scalar, radial and angular expansions in $b$ and $H$. In the subsequent stationary phase expansion in three variables the remainder can be made of arbitrarily high order, as $bR^2 = R^{-24}$. This suffices for the stated error since summation over the indices and division by $A_b$ cost only fixed powers of $R$.
The terms retained in \eqref{eq5.35}, with $s' = A \cdot \nu$ and $\ell = Rs'$, give the amplitude $a_*$ for real $\nu$. The cutoffs, in particular $\kappa_0$, ensure that its support in $p, \nu, y$ is compactly contained in the prescribed boxes. Our box in $\zeta$ contains all the sets $|D_{k'}| \le c_0$ and its volume grows at most polynomially. Extension by zero in $\zeta$ does not affect \eqref{eq5.5} since the derivatives there are taken only in $p, \nu, y$.

\subsection{Choice of a single input}

For each $g$ in the region given by \eqref{eq5.16} let $Z_g(r) = (\mathscr T_b K^\chi_{T, H_r})(g)$. As $r(I) \subset I_*$ and $0 \le \kappa_0 \le 1$ we obtain by the change of variables \eqref{eq5.29}
\[
\int_{I_*} |Z_g(r)|^2 \dd r
 \gtrsim \int_I |\kappa_0(p) Z_g(r(p))|^2 \dd p .
\]
It is important that, although we have made a change of variables depending on $g$ on the right, both the interval $I_*$ and the functions $H_r$ on the left are the same for all $g$. We hold all the coordinates in \eqref{eq5.16} except $\zeta, y$ fixed. On using the formula following \eqref{eq5.36} and the triangle inequality in $L^2(I)$ we get
\[
\|Z_g\|_{L^2(I_*)} \gtrsim
A_b \big(\|\calS(\cdot, \zeta, y)\|_{L^2(I)} - C_{N_1} R^{-N_1} \big).
\]
By Lemma \ref{Lem5.2} the integral of $\|\calS(\cdot, \zeta, y)\|_{L^2(I)}$ with respect to $\zeta, y$ is $\gtrsim \tfrac{UR^3}{\sqrt{wR_A(R)}}$ at the radii specified in Theorem \ref{Thm3.1}, with a constant independent of the other coordinates. In particular the integral is $\gtrsim UR^{3/2} w^{-1/2}$ since $R_A(R) \lesssim R^3$. On the other hand the error after integration is $O(R^{D_{\mathrm{vol}} - N_1})$ and can be absorbed by choosing $N_1$ sufficiently large. We now integrate over the remaining fixed boxes and use \eqref{eq5.17} to obtain
\begin{equation}\label{eq5.37}
\begin{split}
\int_G \left(\int_{I_*} |\mathscr T_b K^\chi_{T, H_r}(g)|^2 \dd r\right)^{1/2} \dd g
& \gtrsim V_b A_b
\frac{UR^3}{\sqrt{w R_A(R)}}\\
 &= \sqrt{b^{1 - Q} \B}.
\end{split}
\end{equation}
For the last equality we have used $\tfrac{R^3}{\sqrt{R_A(R)}} = H^{-3/2} \sqrt{\calP_A}$, $W = HU^2$ and $w = UW$. Indeed, with these substitutions we get
\[
b^{-2 P - k - 2 M - \frac 5 2} U^{k + \frac 3 2} H^{-5/2} \sqrt{\calP_A}
 = \sqrt{b^{1 - Q} \B}
\]
by \eqref{eq3.3} and \eqref{eq3.6}.

To select one function of time put $B_T = \sup_{\|h\|_2 = 1} \|\mathscr T_b K^\chi_{T, h}\|_1$, finite by \eqref{eq5.13} and Lemma \ref{Lem2.2}. Choose a real orthonormal basis $(e_j)$ of $L^2(I_*)$ and set
\[
h_j = \int_{I_*} e_j(r) H_r \dd r .
\]
The map $r \mapsto H_r$ is continuous with values in $L^2(1, 2)$, so by Parseval's identity and \eqref{eq5.14} we have $\sum_j \|h_j\|_2^2 = \int_{I_*} \|H_r\|_2^2 \dd r = |I_*|$.
Recall from the convolution identity $K_F = K_{F^\flat}*p_1$ in the proof of Lemma \ref{Lem2.2} that we can take continuous representatives with $\|K^\chi_{T, h}\|_\infty \lesssim \|h\|_2$. As the cutoff kernels have bounded total variation, $h \mapsto (\mathscr T_b K^\chi_{T, h})(g)$ is a bounded linear functional for fixed $T, g$. Applying this functional to $h_j$ we therefore obtain the Fourier coefficients of $Z_g$ with respect to the chosen basis.

We take independent random signs $\epsilon_j = \pm 1$ with equal probabilities and set $h^{(n)} = \sum_{j = 1}^n\epsilon_j h_j$. Applying the moment estimate following \eqref{eq2.17} at each point of the group and then integrating, we get
\[
\int_G \left(\sum_{j = 1}^n |(\mathscr T_b K^\chi_{T, h_j})(g)|^2\right)^{1/2} \dd g
 \lesssim \E \|\mathscr T_b K^\chi_{T, h^{(n)}}\|_1
 \le B_T \left(\sum_{j = 1}^n \|h_j\|_2^2\right)^{1/2}.
\]
The last inequality follows from the definition of $B_T$, the Cauchy-Schwarz inequality and $\E \|h^{(n)}\|_2^2 = \sum_{j = 1}^n \|h_j\|_2^2$. Applying Parseval's identity at each point of the group and passing to the limit by monotone convergence, we obtain the upper bound $C |I_*|^{1/2} B_T$ for the left hand side of \eqref{eq5.37}.
Choose a unit vector whose transformed kernel has norm at least $\tfrac{B_T}{2}$. Then \eqref{eq5.37} and \eqref{eq5.13} give \eqref{eq3.9} after absorbing the rapidly decreasing error by $\calP_A(R) \gtrsim 1$. This proves Theorem \ref{Thm3.1}.

\section{The sharp order and uniform approximation}\label{Sec6}

\subsection{The choice of radii}

To apply Theorem \ref{Thm1.1} to the group just constructed we need estimates along radii giving the limsup in \eqref{eq1.8}. In irrational directions the lower bound \eqref{eq3.9} was proved only for $\dim V_R \le 1$, whereas \eqref{eq1.8} allows all radii.

Put $\alpha_0 = \tfrac 9 4$. For a related lattice point problem in connection with the Schr\"odinger equation on irrational tori see Deng, Germain and Guth \cite{DGG2017}. The fact that $R^{2 - \alpha_0} \to 0$ does not settle the question. Even in the thinner slab in \eqref{eq3.7} there may be two linearly independent lattice points. We shall see that in this case one can pass to a smaller radius without decreasing the limit superior.

\begin{lemma}\label{Lem6.1}
Suppose that $A$ is not a rational direction. Then, with $V_R$ as in \eqref{eq3.7},
\[
\jmath(A) = \limsup_{\substack{R \to \infty\\ \dim V_R \le 1}} \log_R \calP_A(R).
\]
There are also arbitrarily large dyadic radii $R$ for which $\dim V_R \le 1$ and $\calP_A(R) \gtrsim R^2$.
\end{lemma}

\begin{proof}
For each sufficiently large $R$ we shall find $S \le R$ with $\dim V_S \le 1$, $S \to \infty$ as $R \to \infty$, and
\[
\frac{\calP_A(R)}{R} \lesssim_{A, C_{\mathrm{box}}} \frac{\calP_A(S)}{S}.
\]
We shall use this comparison again in Section \ref{Sub7.2}. To see which radii have to be considered, take three vectors in the set defining $V_R$ and expand their determinant in orthonormal coordinates with first axis in the direction $\tfrac{A}{|A|}$. The determinant is $O_{A, C_{\mathrm{box}}}(R^{-4})$ and, being an integer, must vanish for large $R$. In case $\dim V_R \le 1$ we can of course take $S = R$. It remains to consider the case in which the vectors span a plane.

Let $\mu_1 \le \mu_2$ be the successive minima of $V_R \cap (2 \Z)^3$ for the Euclidean norm, attained by independent vectors $u_1, u_2$.
Choosing independent vectors $w_1, w_2$ from the set in \eqref{eq3.7}, we have
\[
|w_i| \le C_{\mathrm{box}} R, \qquad |A \cdot w_i| \le R^{-6}, \qquad \mu_2 \le C_{\mathrm{box}} R .
\]
Write any $v \in V_R$ with $|v| \le C_{\mathrm{box}} R$ as $v = c_1w_1 + c_2w_2$.
Choose two coordinates for which the corresponding minor of the matrix with columns $w_1, w_2$ does not vanish. Being an integer it has modulus at least one. Solving for the coefficients in these two coordinates we obtain $|c_i| \lesssim R^2$ and consequently $|A \cdot v| \lesssim R^{-4}$. Applied to $u_1, u_2$ this shows that $\mu_2 \to \infty$. Indeed, if the second minimum remained bounded along a subsequence, we could pass to a further subsequence on which both vectors were fixed. They would then be two independent integral vectors perpendicular to $A$, contrary to the assumption that $A$ has irrational direction.

The estimate applies also to all the vectors $m_1u_1 + m_2u_2$ with integral coefficients $|m_i| \le \tfrac{R}{3 \mu_i}$, since their lengths do not exceed $\tfrac{2R}{3}$. Taking $R$ sufficiently large we see that the scalar product of each of these vectors with $A$ is less than $R^{-\alpha_0}$ in absolute value. Since distinct pairs of coefficients give distinct vectors, we obtain
\[
R_A(R) \gtrsim \frac{R^2}{\mu_1 \mu_2}, \qquad
\calP_A(R) \lesssim R \mu_1 \mu_2 .
\]

We choose $L_0 = 3C_{\mathrm{box}}$ and put $S = \tfrac{\mu_2}{L_0} \le \tfrac R 3$. This brings the length bound down to a third of the second minimum. The slab is now thicker, so we must still check that we have no points off the plane. For this let $v \in (2 \Z)^3$ satisfy $|v| \le C_{\mathrm{box}} S$ and $|A \cdot v| \le S^{-\alpha_0}$. Expanding the determinant as before we get
\[
|\det(v, u_1, u_2)|
 \lesssim_{A, C_{\mathrm{box}}} S^{-\alpha_0} \mu_1 \mu_2 + S \mu_2 R^{-4}
 \lesssim_{A, L_0} S^{2 - \alpha_0} + R^{-2}.
\]
This is less than one for large $R$ since $S \to \infty$ and $\alpha_0 > 2$. The determinant must be zero. Thus all the points lie in $V_R$, and those of length less than $\mu_2$ lie on one line. In particular $\dim V_S \le 1$ and the points counted by $R_A(S)$ are at least $\mu_1$ apart, giving
\[
R_A(S) \lesssim 1 + \frac{S}{\mu_1} \lesssim_{L_0} \frac{S}{\mu_1}, \qquad
\calP_A(S) \gtrsim_{L_0} S \mu_1 \mu_2 .
\]
This proves the desired comparison. To change the base of the logarithm, observe that $S \le R$ and $\mu_1 \mu_2 \ge 1$ imply
\[
\log_S \calP_A(S) \ge 1 + \log_R(\mu_1 \mu_2) - o(1)
 \ge \log_R \calP_A(R) - o(1).
\]
Taking account also of the radii at which $S = R$ we obtain the first assertion upon passage to the limit superior.

We turn to the assertion concerning dyadic radii. This time let $W_R$ be the span of the even vectors of length at most $C_{\mathrm{box}} R$ satisfying $|A \cdot v| \le R^{-\alpha_0}$. The point of using dyadic radii here is that the determinant argument applies to any three vectors in the union of the two sets defining $W_R, W_{2R}$. The bound for the determinant is now $O_{A, C_{\mathrm{box}}}(R^{2 - \alpha_0})$, whence $\dim(W_R + W_{2R}) \le 2$ for large $R$. If $W_R$ were a plane at every sufficiently large dyadic radius $R$ it would therefore be one and the same rational plane $W$.
At each such radius choose two independent vectors $b_1, b_2$ from the defining set. Since $|b_1 \times b_2| \ge 1$, the vector triple product identity gives
\[
|\operatorname{proj}_W A|
 = \frac{|A \times (b_1 \times b_2)|}{|b_1 \times b_2|}
 \le |A \cdot b_2|\, |b_1| + |A \cdot b_1|\, |b_2|
 \lesssim R^{1 - \alpha_0}.
\]
Letting $R$ tend to infinity would give $A \perp W$. This contradiction proves that $\dim W_R \le 1$ at arbitrarily large dyadic radii. There $V_R \subset W_R$, so counting on a line gives $R_A(R) \lesssim R$.
\end{proof}

For a rational direction the nonzero values of $A \cdot v$ are bounded away from zero. The count at large radii is therefore just that of a plane lattice in a disc, giving $R_A(R) \asymp_A R^2$ and $\jmath(A) = 1$. For the other directions Lemma \ref{Lem6.1} and $R_A(R) \ge 1$ yield $2 \le \jmath(A) \le 3$.

\subsection{The uniform exponent}

\begin{proposition}\label{Prop6.2}
Suppose that $A = A_1(1, x, y) \in (0, \infty)^3$ is not a rational direction. Then
\[
\jmath(A) = 2 + \min\{1, \frac{\alpha_0}{\widehat \omega(x, y)}\}.
\]
\end{proposition}

\begin{proof}
Write $\Omega_* = \widehat \omega(x, y)$ and put
\[
\psi_A(X) = \min\{|A \cdot v|:v \in (2 \Z)^3,\ 0 < |v| \le X\}, \qquad X \ge 2.
\]
We may use this minimum in defining the uniform exponent. In fact, for a nonzero integer vector $v = (p, q)$ with sufficiently small error we have $q \ne 0$ and $|p| \lesssim_A1 + |q|$. We can thus use $|v|$ in place of $|q|$ in the height bound at the cost of a fixed factor. The same applies if we multiply the form by $A_1$ and double the approximating vectors. Since we may decrease the exponent by as little as we please, $\Omega_*$ is the supremum of the $\omega > 0$ for which we have $\psi_A(X) \le X^{-\omega}$ for every sufficiently large $X$.

As $\jmath(A) \le 3$, it suffices for the upper bound to consider $\Omega_* > \alpha_0$. Fix $\alpha_0 < \omega < \Omega_*$. To match the error bound with the half width of the slab we take
\[
X = R^{\frac{\alpha_0}{\omega}}, \qquad a_0 = \frac X R, \qquad b_0 = a_0^{\frac{\omega}{1 + \omega}}.
\]
Let $\lambda_1, \lambda_2$ be the first two minima of $(2 \Z)^3$ for the norm $\max\{\frac{|v|}{R}, R^{\alpha_0} |A \cdot v|\}$, and set $\rho_0 = \min\{1, \lambda_2\}$.
Take two independent vectors attaining these minima and form their integral linear combinations with coefficients of modulus at most $\tfrac 1 {2 \lambda_i}$, respectively. By the triangle inequality each combination has norm at most one. Distinct pairs of coefficients give distinct points, so $R_A(R) \gtrsim (\lambda_1 \rho_0)^{-1}$. It remains to show that $\lambda_1 \rho_0 \le a_0$.

If $\rho_0 \le b_0$, then $\lambda_1 \rho_0 \le b_0^2 \le a_0$. Otherwise choose $b_0 < \rho < \rho_0$ and use uniform approximation at the two heights
\[
r_1 = X \rho^{-\frac 1 {\omega}}, \qquad r_2 = R \rho .
\]
We have $X \le r_1 \le r_2$ since $\rho > b_0$. The two vectors have lengths at most $r_2 = \rho R$ and errors at most $r_1^{-\omega} = \rho R^{-\alpha_0}$. Their norms are thus at most $\rho$. Since $\rho < \lambda_2$, the two vectors are linearly dependent and hence multiples of the same primitive vector of $(2 \Z)^3$. For this vector we can use the better bound in each case, namely $r_1$ for the length from the first approximation and $r_2^{-\omega}$ for the error from the second. Consequently
\[
\lambda_1 \le \max\{a_0 \rho^{-\frac 1 {\omega}}, a_0^\omega \rho^{-\omega}\} = a_0 \rho^{-\frac 1 {\omega}}
\]
since $\rho > b_0$ implies $\rho^{\omega - \frac 1 {\omega}} > a_0^{\omega - 1}$.
Letting $\rho \uparrow \rho_0$, we obtain $\lambda_1 \rho_0 \le a_0 \rho_0^{1 - \frac 1 {\omega}} \le a_0$.
In either case $R_A(R) \gtrsim \tfrac R X$, whence $\calP_A(R) \lesssim R^{2 + \frac{\alpha_0}{\omega}}$.
Letting $\omega \uparrow \Omega_*$ proves the upper bound, including the case $\Omega_* = \infty$.

For the converse we may assume $\Omega_* < \infty$, by Lemma \ref{Lem6.1}. In particular $\psi_A(X) > 0$. Given $\omega > \Omega_*$ there are heights $X \to \infty$ at which $\delta = \psi_A(X) > X^{-\omega}$. If $\delta > X^{-\alpha_0}$ for infinitely many of these heights we have $R_A(X) = 1$ along a subsequence and hence $\jmath(A) = 3$. We may thus suppose $0 < \delta \le X^{-\alpha_0}$ for all large $X$ in the sequence. We use the minimum at this height to choose a radius at which any two distinct points in the count must be farther apart than the given height. Put
\[
R = \Big(\frac 4 {\delta} \Big)^{\frac 1 {\alpha_0}}, \qquad X \le R < 4^{\frac 1 {\alpha_0}} X^{\frac{\omega}{\alpha_0}}.
\]
Choose $v$ attaining the minimum $\delta$ and let $W$ be the span of $v$ and the vectors counted by $R_A(R)$.
As before, the determinant of any three of these vectors is $O_A(R^{2 - \alpha_0})$, so that $\dim W \le 2$ for all sufficiently large $R$.
The difference $u$ of two distinct vectors in the count satisfies $|A \cdot u| \le 2R^{-\alpha_0} = \tfrac{\delta}{2}$, so $|u| > X$ by the minimality of $\delta$.
On the other hand, writing $A_W = \operatorname{proj}_W A$, we have
\[
|A_W| \ge \frac{|A \cdot v|}{|v|} \ge \frac{\delta}{X}, \qquad
\left|u \cdot \frac{A_W}{|A_W|}\right| \le \frac X 2 .
\]
These two inequalities exclude the possibility of two distinct points in the count when $W$ is a line, so that in this case we count only the origin. If $W$ is a plane, we project the points onto the line in $W$ perpendicular to $A_W$. The projections lie in an interval of length $2R$, and by Pythagoras any two are at distance greater than $\tfrac{\sqrt3 X}{2}$ from one another. In either case $R_A(R) \lesssim \tfrac R X$, which gives $\calP_A(R) \gtrsim R^2X$.
Recalling that $R < 4^{\frac 1 {\alpha_0}} X^{\frac{\omega}{\alpha_0}}$, we conclude that $\jmath(A) \ge 2 + \min\{1, \frac{\alpha_0}{\omega}\}$ in all cases.
The proposition follows on letting $\omega \downarrow \Omega_*$.
\end{proof}

\subsection{Integer bases with prescribed growth}

In irrational directions the uniform exponent determines $\jmath(A)$. At the endpoint we also need the counts at individual scales to distinguish directions with the same exponent.

For any sequence of heights starting at or above one and increasing by at least a factor of four at each step, Roy \cite[Proposition 3.2]{RoyRegular2015} constructed integral bases with the lengths of the vectors comparable to the prescribed heights. We use powers of two for the heights. This permits us to give a simple recurrence for the vectors and to estimate $\calP_A$ from above throughout each interval between successive heights and from below at a radius for which \eqref{eq3.9} holds.

We use \eqref{eq1.8} to define $R_\xi$ and $\calP_\xi$ for arbitrary nonzero $\xi \in \R^3$.
For $B \in \operatorname{GL}_3(\mathbb Q)$ let $m$ be a positive integer clearing its denominators.
The map $v \mapsto mB^\tp v$ takes the even lattice injectively into itself, changes lengths by at most a constant factor and satisfies $\xi \cdot (mB^\tp v) = m(B \xi) \cdot v$.
Applying the comparison following Theorem \ref{Thm3.1} first to $B$ and then to its inverse, we obtain $R_{B \xi}(R) \asymp_B R_\xi(R)$.

Let $(\lambda_n)_{n \ge 3}$ be any sequence of real numbers with $\lambda_n \ge \tfrac 5 4$.
Put $H_{-1} = H_0 = H_1 = 1$, choose a sufficiently large power of two $H_2$ independently of the sequence and set $H_3 = H_2^2$.
For $n \ge 3$, let $H_{n + 1}$ denote the unique power of two such that
\begin{equation}\label{eq6.1}
H_n^{\lambda_n} \le H_{n + 1} < 2 H_n^{\lambda_n}.
\end{equation}
Put
\[
g(x) = 2 + \frac{\alpha_0}{1 + x} \quad (x \ge \frac 5 4), \qquad g(\infty) = 2, \qquad
\nu_n = \min\{\lambda_{n - 1}, \lambda_n, \lambda_{n + 1}\} \quad (n \ge 4).
\]

\begin{proposition}\label{Prop6.3}
There is a unit vector $\xi$ with rationally independent coordinates such that for every $B \in \operatorname{GL}_3(\mathbb Q)$ with $A = B \xi$ in the positive cone,
\begin{equation}\label{eq6.2}
\jmath(A) = g(\liminf_n \lambda_n).
\end{equation}
In fact, for $R_n = 4(H_nH_{n + 1})^{\frac 1 {\alpha_0}}$ and all sufficiently large $n$,
\begin{align}
\calP_A(R)& \lesssim_B R^{g(\nu_n)} \qquad (H_n \le R \le H_{n + 1}),\label{eq6.3}\\
\calP_A(R_n)& \gtrsim_B R_n^{g(\lambda_n)}, \qquad \dim V_{R_n} \le 1.\label{eq6.4}
\end{align}
The constants are uniform in $\lambda_n$. The starting index for the dimension bound may also depend on $C_{\mathrm{box}}$ in \eqref{eq3.7}.
\end{proposition}

\begin{proof}
With the initial values $v_{-1} = e_3,\ v_0 = e_1,\ v_1 = e_2$, define the remaining vectors by
\begin{equation}\label{eq6.5}
v_{n + 1} = \Big(\frac{H_{n + 1}}{H_{n - 1}} \Big) v_{n - 1} + v_{n - 2}, \qquad n \ge 1.
\end{equation}
Our choice of powers of two ensures that the quotient in \eqref{eq6.5} is an integer. In passing to the next triple we add an integral multiple of one column to another and cycle the columns, so any three consecutive vectors form a unimodular basis.

In estimating the change of direction we compare every other vector. Writing $w_n = \tfrac{v_n}{H_n}$ we have by \eqref{eq6.5}
\[
w_{n + 1} - w_{n - 1} = \frac{H_{n - 2}}{H_{n + 1}} w_{n - 2}, \qquad
\sum_{n \ge 1} \frac{H_{n - 2}}{H_{n + 1}} \le \sum_{n \ge 1} H_2^{-(5/4)^{n-1}/5}.
\]
Here we used $H_{n - 2} \le H_n \le H_{n + 1}^{4/5}$ and $H_{n + 1} \ge H_2^{(5/4)^{n-1}}$ for $n \ge 1$.
The series on the right tends to zero as $H_2 \to \infty$ uniformly in the choice of the rates. For $H_2$ so large that its sum is less than one half we get $|w_n| \le 2$ by induction. Indeed, assuming the estimate up to $n$ and summing alternate differences we find that the distance of $w_{n + 1}$ from $w_0$ or $w_1$, according to the parity of $n + 1$, is at most twice the sum of the series.

In particular both subsequences converge. By taking $H_2$ sufficiently large we can keep $w_{2n}$ and $w_{2n + 1}$ so close to $e_1$ and $e_2$, respectively, that the sine of the angle between consecutive vectors is at least $\tfrac 1 2$. As all increments have nonnegative coordinates, we also have $H_n \le |v_n| \le 2H_n$.

For $n \ge 0$ let $N_n$ be the unit normal to the plane spanned by $v_n, v_{n + 1}$, chosen to have positive third coordinate.
Then $N_n$ tends to the normalized cross product $\xi$ of $\lim w_{2n}$ and $\lim w_{2n + 1}$, in that order.
By unimodularity,
\[
\sin \angle(N_n, N_{n + 1})
 = \frac{|v_{n + 1}|}{|v_n \times v_{n + 1}|\, |v_{n + 1} \times v_{n + 2}|}
 \le \frac 4 {H_nH_{n + 1} H_{n + 2}} .
\]
As the normals are all close to $e_3$, the distance between any two of them is bounded by twice the sine of the angle between them.
Summing from $n$ onwards and using $H_{j + 1} \ge 2H_j$ for $j \ge 2$ and $N_n \cdot v_n = 0$, we obtain
\begin{equation}\label{eq6.6}
|\xi - N_n| \lesssim \frac 1 {H_nH_{n + 1} H_{n + 2}}, \qquad
|\xi \cdot v_n| \lesssim \frac 1 {H_{n + 1} H_{n + 2}}.
\end{equation}

We first prove \eqref{eq6.3}. Fix $H_n \le R \le H_{n + 1}$ and put $\nu = \nu_n,\ \theta = 3 - g(\nu) = 1 - \tfrac{\alpha_0}{1 + \nu}$.
By \eqref{eq6.1} we have $H_{i + 1} \ge H_i^\nu$ for $i = n - 1, n, n + 1$.
In view of the comparison under rational changes of coordinates, it suffices to show that $R_\xi(R) \gtrsim R^\theta$.
By \eqref{eq6.6} the distinct vectors $2i v_{n - 1} + 2j v_n$ contribute whenever
\[
|i| \le c \min\{\frac{R}{H_{n - 1}}, H_nH_{n + 1} R^{-\alpha_0}\}, \qquad
|j| \le c \min\{\frac{R}{H_n}, H_{n + 1} H_{n + 2} R^{-\alpha_0}\},
\]
provided the absolute constant $c > 0$ is sufficiently small.
Since $1 + \nu - \alpha_0 \ge \theta$, we have $H_{n + 1} H_{n + 2} R^{-\alpha_0} \ge R^\theta$.
If $R \ge H_n^{\frac{1 + \nu}{\alpha_0}}$, we also have $\tfrac{R}{H_n} \ge R^\theta$, so that the multiples of $2v_n$ alone give the desired bound.
Otherwise $\tfrac{R}{H_n} < R^\theta$, and summing over both coefficients gives
\[
R_\xi(R) \gtrsim
\frac{R}{H_n} \min \bigg\{\frac{R}{H_{n - 1}}, H_nH_{n + 1} R^{-\alpha_0} \bigg\}
 \gtrsim R^\theta .
\]
For the first term in the minimum use $\tfrac{R}{H_{n - 1}} \ge R^{1 - \frac 1 {\nu}} \ge R^\theta$ and for the second use $H_{n + 1} \ge H_n^\nu > R^{\frac{\alpha_0 \nu}{1 + \nu}}$.

To prove \eqref{eq6.4} we return to the radii $R_n = 4(H_nH_{n + 1})^{\frac 1 {\alpha_0}}$. By \eqref{eq6.1} and the assumption $\lambda_n \ge \tfrac 5 4$,
\[
H_n \le R_n, \qquad \frac{R_n}{H_{n + 1}} \lesssim H_{n + 1}^{-1/5}, \qquad
H_n \asymp R_n^{\frac{\alpha_0}{1 + \lambda_n}}.
\]
Now if $v$ is counted by $R_\xi(R_n)$, we have by \eqref{eq6.6}
\[
|\det(v, v_n, v_{n + 1})|
 \le 4 H_nH_{n + 1} \big(R_n^{-\alpha_0} + R_n |\xi - N_n|\big)
 \le 4^{1 - \alpha_0} + O \Big(\frac{R_n}{H_{n + 2}} \Big) < 1
\]
for large $n$.
In the unimodular basis $v_{n - 1}, v_n, v_{n + 1}$ the coefficient of $v_{n - 1}$ must therefore vanish, so $v = i v_n + j v_{n + 1}$ for integers $i, j$.
Projecting onto $v_n^\perp$ gives $|j| \le \tfrac{2R_n}{H_{n + 1}} = o(1)$, so $v$ is a multiple of $v_n$.
This proves the rational independence of the coordinates of $\xi$. Indeed, a fixed nonzero even vector orthogonal to $\xi$ would have length at least $H_n$ for all large $n$.
Counting the multiples gives
\[
R_\xi(R_n) \lesssim \frac{R_n}{H_n}, \qquad
\calP_A(R_n) \asymp_B \calP_\xi(R_n) \gtrsim R_n^2 H_n \gtrsim R_n^{g(\lambda_n)}.
\]
We now check the dimension condition at these radii. For each even vector $v$ in the set spanning $V_{R_n}$ in \eqref{eq3.7} for the direction $A$ put $y = mB^\tp v$.
Then $|y| \lesssim_B C_{\mathrm{box}} R_n$ and $|\xi \cdot y| = m |A \cdot v| \le mR_n^{-6}$, so the same estimate gives
\[
|\det(y, v_n, v_{n + 1})| \lesssim_B R_n^{\alpha_0 - 6} + C_{\mathrm{box}} \frac{R_n}{H_{n + 2}} = o(1).
\]
The determinant, being an integer, vanishes for large indices. Projecting as above we see that the coefficient of $v_{n + 1}$ is again zero.
All the images therefore lie on a line, and so do the original vectors by invertibility of $B$. This proves \eqref{eq6.4}.

The sequences $\nu_n$ and $\lambda_n$ have the same lower limit, possibly infinite, as we took minima over three successive terms. Since $g$ is continuous and decreasing we get \eqref{eq6.2} on taking logarithms to base $R$ in \eqref{eq6.3} and using \eqref{eq6.4} for the opposite inequality.
\end{proof}

We shall need the uniform exponent itself in the proof of the endpoint result. When $\jmath = 3$, it cannot in general be read off from the index. For the vectors of Proposition \ref{Prop6.3} we have, however,
\[
\widehat \omega \Big(\frac{A_2}{A_1}, \frac{A_3}{A_1} \Big) = 1 + \liminf_n \lambda_n .
\]
For the lower bound fix $0 < \lambda < \liminf_n \lambda_n$ and let $d_B$ be a common positive denominator of the entries of $B^{-\tp}$. Then $u_n = 2d_B B^{-\tp} v_n$ are even vectors with $0 < |u_n| \le C_B H_n$. For each sufficiently large height choose the index so that $C_B H_n \le X < C_B H_{n + 1}$. By \eqref{eq6.6},
\[
|A \cdot u_n| \lesssim_B(H_{n + 1} H_{n + 2})^{-1}
 \lesssim_{B, \lambda} X^{-1 - \lambda}
\]
for large $n$, since eventually $\lambda_{n + 1} \ge \lambda$. Allowing an arbitrarily small loss in the exponent and letting $\lambda$ tend to the lower limit gives the desired bound. This settles the infinite case. If $L = \liminf_n \lambda_n < \infty$, then $1 + L \ge \alpha_0$. An exponent greater than $1 + L$ would give $\jmath(A) < g(L)$ by Proposition \ref{Prop6.2}, contrary to \eqref{eq6.2}.

\subsection{Proof of Theorem \ref{Thm1.2}}\label{Sub6.4}

Recall that $\log_T \sqrt{\calP_A(R)} = \tfrac{\log_R \calP_A(R)}{52}$ if $T = R^{26}$. Hence Theorem \ref{Thm1.1} and \eqref{eq3.8} give the upper bound in \eqref{eq1.9} on letting $\eps \downarrow 0$. It suffices to have the reverse bound for $A_\chi(T)$ along a sequence of radii realizing the limit superior. In rational directions \eqref{eq3.9} is available at all large radii, and otherwise we have just such a sequence by Lemma \ref{Lem6.1}. For the formula for $\jmath$ we appeal to Proposition \ref{Prop6.2} and the count in rational directions.

For the density assertion fix $\xi$ as in Proposition \ref{Prop6.3}. Any point in the positive cone is the image of $\xi$ by an invertible real matrix. Approximating this matrix by rational ones we see that the orbit of $\xi$ under $\operatorname{GL}_3(\mathbb Q)$ meets the cone in a dense set of triples with rationally independent coordinates. Given $2 < j \le 3$ we take $\lambda_n = \tfrac{\alpha_0}{j - 2} - 1$, so that $\jmath = j$ by \eqref{eq6.2}. Taking $\lambda_n = n$ gives $\jmath = 2$. This covers $[2, 3]$. The value $1$ occurs on the dense set of rational directions.

For use in Section \ref{Sec7} we prove a little more than the almost everywhere assertion. Denote by $\mathcal G$ the set of $A$ satisfying, for infinitely many positive integers $h$,
\[
|A \cdot v| > 2^{-\alpha_0 h} \qquad (v \in (2 \Z)^3,\ 0 < |v| \le h2^h).
\]
At each height the finitely many strict inequalities define an open set. The limsup of these sets is a $G_\delta$. In any bounded box the exceptional slabs at height $h$ have total measure
\[
 \lesssim 2^{-\alpha_0 h} \sum_{\substack{v \in (2 \Z)^3\\0 < |v| \le h2^h}} |v|^{-1}
 \lesssim h^2 2^{(2 - \alpha_0) h},
\]
since a shell of radius $l \ge 1$ and width one contains $O(l^2)$ lattice points. As $\alpha_0 > 2$, the sum over the heights converges. By the Borel-Cantelli lemma the set has full measure in each box. For $A \in \mathcal G$ we have $R_A(2^h) = 1$ infinitely often, so $\jmath(A) = 3$.

\section{Estimates at the critical order}\label{Sec7}

\subsection{A necessary condition at separated times}

At the endpoint we need a sum over scales. Let $G$ be as in Section \ref{Sec2}. For multipliers supported in a fixed compact subinterval of $(0, \infty)$ we form a square function from the dilates of their kernels along a geometric progression and integrate over one annulus in $G$.

For the deduction of square function estimates on homogeneous groups from weak type estimates for random sums see Tao \cite{Tao1999}. For the use of random signs in the Euclidean multiplier problem at the endpoint we refer to Slav\'ikov\'a \cite{Slavikova2020}.

Given a compact interval $K \subset (0, \infty)$, choose $a > 1$ so large that the intervals $a^{2l} K$, $l \in \Z$, are pairwise disjoint. We shall integrate over the annulus $B = \{1 \le r < a\}$.

\begin{proposition}\label{Prop7.1}
Suppose that $s > \tfrac 1 2$ and that at least one of \eqref{eq1.1} and \eqref{eq1.2} holds.
Then for any finite family of functions $F_i \in C_c^\infty(\R)$ supported in $K$ we have
\begin{equation}\label{eq7.1}
\int_B \left(\sum_i \sum_{l \in \Z} a^{2lQ}
|K_{F_i}(\delta_{a^l} g)|^2\right)^{1/2} \dd g
 \lesssim_{a, K, s} \left(\sum_i \|F_i\|_{H^s}^2\right)^{1/2}.
\end{equation}
\end{proposition}
\begin{proof}
We first consider a single function $F \in C_c^\infty(\R)$ supported in $K$ and put
\[
S_F(g) = \left(\sum_{l \in \Z} a^{2lQ} |K_F(\delta_{a^l} g)|^2\right)^{1/2}.
\]
We claim that $\int_B S_F \lesssim \|F\|_{H^s}$. Under the hypothesis \eqref{eq1.2} it suffices to majorize the square function by the sum of the absolute values. Indeed, since the dilates of $B$ partition $G \setminus \{e\}$, we get by \eqref{eq2.14}
\[
\int_B S_F(g) \dd g
 \le \sum_{l \in \Z} \int_B a^{lQ} |K_F(\delta_{a^l} g)| \dd g
 = \|K_F\|_1 \lesssim \|F\|_{H^s}.
\]

Suppose now that we only have \eqref{eq1.1}. We first obtain a weak type estimate for the square function on the whole group. Let $\varepsilon_l$ be independent random signs with the two values equally probable and consider the multiplier $F_n$ and its kernel
\[
F_n = \sum_{|l| \le n} \varepsilon_l F(a^{-2 l}\,\cdot), \qquad
K_{F_n}(g) = \sum_{|l| \le n} \varepsilon_l a^{lQ} K_F(\delta_{a^l} g).
\]
When we multiply a dilate of this sum by the fixed cutoff in the Sobolev condition, only a bounded number of terms remain. The dilations in these terms range over a fixed compact subset of $(0, \infty)$. Hence $N_s(F_n) \lesssim \|F\|_{H^s}$ independently of $n$ and of the signs. Now apply $F_n(\Lop)$ to a smooth nonnegative approximate identity of integral one. By Fatou's lemma we get $\|K_{F_n}\|_{1, \infty} \lesssim \|F\|_{H^s}$.

Let $S_F^{(n)}$ be the square function in which we sum only over $|l| \le n$. At each point where $S_F^{(n)} > \lambda > 0$ the moment estimate following \eqref{eq2.17} gives
$\Prob\{|K_{F_n}| > \frac{\lambda}{\sqrt2}\} \ge \tfrac 1 {12}$.
We integrate in $g$ over the set where $S_F^{(n)} > \lambda$. For each choice of signs the set where $|K_{F_n}| > \frac{\lambda}{\sqrt2}$ has measure at most $C\lambda^{-1}\|F\|_{H^s}$, so the same bound holds after averaging. Letting $n \to \infty$ we obtain by monotone convergence
$\|S_F\|_{1, \infty} \lesssim \|F\|_{H^s}$.

Shifting the index gives $S_F(\delta_a g) = a^{-Q} S_F(g)$. We compute the measure of the level set by summing over dilates of $B$. By Tonelli's theorem
\[
|\{S_F > 1\}| = \int_B \sum_{j \in \Z} a^{jQ}
\ind_{\{S_F(g) > a^{jQ}\}} \dd g \asymp_a \int_B S_F(g) \dd g .
\]
In the last step we summed the geometric series $\sum_{a^{jQ} < t} a^{jQ} \asymp_a t$ for $t \ge 0$. We can now apply the weak type estimate at level one, proving the claim.

For a finite family use independent random signs again and put $F = \sum_i\epsilon_i F_i$. At each point of the annulus apply the Hilbert space moment estimate to the vectors
$(a^{lQ} K_{F_i}(\delta_{a^l} g))_{|l| \le n}$.
Integrating and using monotone convergence we see that the left hand side of \eqref{eq7.1} is bounded by a constant times
\[
\E \int_B S_F(g) \dd g \lesssim \E \|F\|_{H^s}
 \le \left(\E \|F\|_{H^s}^2\right)^{1/2}
 = \left(\sum_i \|F_i\|_{H^s}^2\right)^{1/2},
\]
where the last equality follows from the orthogonality of the signs.
\end{proof}

For the wave kernels a ratio of two lengths separates the times even after dilation.

\begin{corollary}\label{Cor7.2}
Let $s > \tfrac 1 2$ and suppose that either \eqref{eq1.1} or \eqref{eq1.2} holds. Given $0 < c < C$ and $0 < \beta < 1$ let $\Pi$ be any orthogonal projection on the horizontal layer. For $T \ge 2$ and $\chi$ as in \eqref{eq1.5} set
\[
\begin{aligned}
E_T &= \{g = (x, z):cT \le r(g) \le CT,\ cT^\beta \le |\Pi x| \le CT^\beta\}, \\
m_s(T) &= T^{\frac 1 2 - s} \sup_{\|h\|_2 = 1} \int_{E_T} |K^\chi_{T, h}| \dd g .
\end{aligned}
\]
If the times satisfy $\tfrac{T_{i + 1}}{T_i} > \big(\tfrac C c \big)^{\frac 2 {1 - \beta}}$ then $\sum_i m_s(T_i)^2 \lesssim 1$. In particular $m_s(T) \to 0$ as $T \to \infty$.
\end{corollary}

\begin{proof}
On putting $u = \sqrt E$ and taking the Fourier transform on $\R$ of the integral in \eqref{eq1.5} with phase $Ttu$ we get $\tfrac{2 \pi}{T} h \big(\tfrac{\xi}{T} \big)$, supported in $[T, 2T]$. Hence by Plancherel's theorem, after inserting the cutoff and changing variables on $\supp \chi$, we have $\|F^\chi_{T, h}\|_{H^s} \lesssim T^{s - \frac 1 2} \|h\|_2$.

Take a compact interval $K$ containing $\supp \chi$ in its interior, and choose $a > \tfrac C c$ large enough to make the intervals $a^{2l} K$ pairwise disjoint.
For a finite set of these times we apply Proposition \ref{Prop7.1} to $F_i = \gamma_i T_i^{\frac 1 2 - s} F^\chi_{T_i, h_i}$ with $\|h_i\|_2 = 1$ and arbitrary coefficients $\gamma_i$.
The estimate just proved bounds the right hand side by a constant times $\|\gamma\|_2$.
Fix a point of the annulus and retain only the terms for which $\delta_{a^l} g \in E_{T_i}$. There is at most one such term. Indeed, the quotient $\tfrac{|\Pi x|}{r(g)}$ is invariant under dilations, so for each term retained we have
\[
\frac{c}{C} T_i^{\beta - 1} \le \frac{|\Pi x|}{r(g)} \le \frac{C}{c} T_i^{\beta - 1}.
\]
These intervals are pairwise disjoint by the assumption on the times. Thus there is at most one possible value of $i$. For this value the inequalities $cT_i \le a^l r(g) \le CT_i$ hold for at most one integer $l$, since $a > \tfrac C c$. Hence the square root in \eqref{eq7.1} is at least the sum of the absolute values of the retained terms.

Changing variables cancels the factor $a^{lQ}$. As the dilates of $B$ partition $G \setminus \{e\}$, summing gives the desired restricted integral. Taking the supremum separately in each $h_i$ we obtain $\sum_i |\gamma_i| m_s(T_i) \lesssim \|\gamma\|_2$. This proves square summability by duality. If $m_s(T)$ failed to tend to zero we could choose separated times at which the terms stay bounded away from zero.
\end{proof}

\subsection{Proof of Theorem \ref{Thm1.3}}\label{Sub7.2}

For $A$ as in Theorem \ref{Thm1.2} we apply Corollary \ref{Cor7.2} with $\beta = \tfrac 1 {26}$ and with $\Pi$ the orthogonal projection onto the sum of the three extra planes. Since $T^\beta = R$, we may choose the constants so as to get the set $E_T$ of \eqref{eq3.9}.
Suppose first that there is a sequence of radii tending to infinity along which we have both \eqref{eq3.9} and
\begin{equation}\label{eq7.2}
\calP_A(R) \gtrsim_A R^{\jmath(A)}.
\end{equation}
At these radii it follows from \eqref{eq3.9} that $m_{s_*(A)}(R^{26}) \gtrsim_A1$.
Since $s_*(A) > \tfrac 1 2$, the decay assertion in Corollary \ref{Cor7.2} then rules out both \eqref{eq1.1} and \eqref{eq1.2} at the critical order.
For $\jmath(A) = 1$ the exact relations give such a sequence, and for $\jmath(A) = 2$ we apply Lemma \ref{Lem6.1}. This proves (i).

For (ii), assume that at least one of the critical estimates holds.
By (i), $A$ is not a rational direction and $j = \jmath(A) > 2$.
For $s = s_*(A)$, \eqref{eq1.9} and \eqref{eq3.9} with $T = R^{26}$ give $m_s(T)^2 \gtrsim T^{2(C_3 - s)} \calP_A(R) = R^{-j} \calP_A(R)$ at every sufficiently large admissible radius.
For each large integer $l$ set
\[
M_l = \sup\{S^{-j} \calP_A(S): 2^l \le S < 2^{l + 1},\ \dim V_S \le 1\},
\]
where we take the supremum to be zero if the set is empty.
If $M_l > 0$, choose an admissible radius $S$ in this interval giving a value at least $\tfrac{M_l}{2}$.
Then \eqref{eq3.9} gives $M_l \lesssim m_s(S^{26})^2$.
Split the indices $l$ into residue classes modulo an integer $m_0$ so large that $2^{26(m_0 - 1)} > \big(\tfrac C c \big)^{\frac 2 {1 - \beta}}$, with the constants of Corollary \ref{Cor7.2}.
The times in each class are separated, so the corollary gives $\sum_l M_l < \infty$.

The sum so far covers only the intervals meeting the set of admissible radii. The proof of Lemma \ref{Lem6.1} shows that for each sufficiently large $R$ we can choose $S \le R$ with $\dim V_S \le 1$, $S \to \infty$ as $R \to \infty$, such that
\[
R^{-j} \calP_A(R) \lesssim \Big(\frac S R \Big)^{j - 1} S^{-j} \calP_A(S).
\]
If $2^r \le R < 2^{r + 1}$ and $2^l \le S < 2^{l + 1}$, then $l \le r$ and $\tfrac S R < 2^{1 + l - r}$. Consequently
\[
\sup_{2^r \le R < 2^{r + 1}} R^{-j} \calP_A(R)
 \lesssim \sum_{l \le r} 2^{-(r - l)(j - 1)} M_l
\]
for all large $r$, where the sum starts with the first index $l$ for which the supremum was defined. In summing this inequality in the dyadic index we lose at most the sum of a convergent geometric series, since $j > 1$. This proves \eqref{eq1.10}. In particular $\tfrac{R_A(R)}{R^{3 - j}} \to \infty$ as the radius tends to infinity through arbitrary real values.

In (iii) we use the fact that the index in Proposition \ref{Prop6.3} depends only on the lower limit of the rates. For the same limit we shall obtain \eqref{eq7.2} at admissible radii in one case and a summable upper bound in the other. Fix $2 < j \le 3$ and put
\[
\lambda_* = \frac{\alpha_0}{j - 2} - 1 \ge \frac 5 4, \qquad
s = C_3 + \frac{j}{52}.
\]
With $\lambda_n = \lambda_*$, formula \eqref{eq6.2} gives $\jmath(A) = j$ and \eqref{eq6.4} gives \eqref{eq7.2} at the radii $R_n$.
Both endpoint estimates now fail as in (i).

We next let $\lambda_n$ decrease to $\lambda_*$, slowly enough that the gain in the count absorbs the factor $T^\eps$ in \eqref{eq3.8}.
Take $\chi = \chi_0$ as in Proposition \ref{Prop2.6} and choose $c_* > 0$ such that
\[
-g'(x) = \frac{\alpha_0}{(1 + x)^2} \ge 2 c_*
 \qquad (\lambda_* \le x \le \lambda_* + 1).
\]
For each positive integer $m$ we use \eqref{eq3.8} on the box $[\tfrac 1 m, m]^3$ with $\eps = \tfrac{c_*}{52m}$.
This gives $T^\eps = R^{\frac{c_*}{2m}}$, and for large times a second factor $R^{\frac{c_*}{2m}}$ absorbs both the constant and $(1 + \log T)^{4}$.
We can thus choose $T_m \ge 2$ such that for all $T \ge T_m$ and all $A \in [\tfrac 1 m, m]^3$,
\begin{equation}\label{eq7.3}
A_\chi(T)
 \le T^{C_3 - \frac 1 2} \sqrt{\calP_A(R)}\,
R^{\frac{c_*}{m}}(1 + \log T)^{-4},
 \qquad R = T^{1/26}.
\end{equation}
We can choose $T_m$ before fixing the rates or the matrix $B$ of Proposition \ref{Prop6.3}. For any choice of rates we have $H_n \ge H_2^{(5/4)^{n-2}}$ for $n \ge 2$. Thus we can fix the rates before constructing $\xi$. Set $m_2 = 1$ and for $n \ge 3$ put
\[
m_n = \max \big(\{1\} \cup \{m \in \N:1 \le m \le n,\ T_m \le H_2^{26(5/4)^{n-2}}\} \big), \qquad
\lambda_n = \lambda_* + \frac 1 {m_{n - 1}}.
\]
The sets in the maximum are nested and eventually contain each positive integer. Hence $m_n$ is nondecreasing and tends to infinity and $\lambda_n \downarrow \lambda_*$. The shift of one index gives $\nu_n = \lambda_{n + 1} = \lambda_* + \tfrac 1 {m_n}$ for $n \ge 4$. As before every positive $A = B \xi$ in Proposition \ref{Prop6.3} satisfies $\jmath(A) = j$.

Fix such an $A$. For large $T$ choose $n$ with $H_n \le R = T^{1/26} \le H_{n + 1}$ and put $m = m_n$.
We then have $A \in [\tfrac 1 m, m]^3$ and $m > 1$, so that $T \ge H_n^{26} \ge T_m$ by the definition of $m_n$.
Since $\nu_n = \lambda_* + \tfrac 1 m$, the derivative bound gives $g(\nu_n) \le j - \tfrac{2c_*}{m}$.
Taking square roots in \eqref{eq6.3} we obtain
\[
\sqrt{\calP_A(R)} \lesssim_B R^{\frac j 2 - \frac{c_*}{m}}.
\]
The gain here is just sufficient to cancel the power $R^{\frac{c_*}{m}}$ allowed in \eqref{eq7.3}. As $R^{j/2} = T^{\frac{j}{52}}$ we are left with
\[
A_\chi(T) \lesssim_B T^{s - \frac 1 2}(1 + \log T)^{-4}.
\]
Applying \eqref{eq2.24} at times $\tfrac{7N}{4}$ and $\tfrac{5N}{2}$ yields
$R(N) \lesssim_A N^s(1 + \log N)^{-4}$.
For $N = 2^h$ the summand in \eqref{eq2.19} is thus $O_A((1 + h)^{-4})$, so Proposition \ref{Prop2.5} gives both estimates at the critical order $s$.

For either choice of the growth rates, the orbit of $\xi$ under $\operatorname{GL}_3(\mathbb Q)$ meets the positive cone in a dense set by the argument in Section \ref{Sub6.4}.
By the formula following Proposition \ref{Prop6.3} the uniform exponent is $1 + \lambda_* = \tfrac{\alpha_0}{j - 2}$ on both sets.
This completes the proof of (iii) and hence of Theorem \ref{Thm1.3}.

\begin{remark}\label{Rem7.3}
On the dense $G_\delta$ set $\mathcal G$ of full measure constructed in Section \ref{Sub6.4} we have $\jmath = 3$ and $R_A(2^h) = 1$ infinitely often. Thus \eqref{eq1.10} rules out both endpoint estimates.
Writing $A = A_1(1, x, y)$, we have
\[
\{\jmath < 3\} = \{\widehat \omega > \frac 9 4\}
 \subseteq \mathcal G^c \subseteq \{\widehat \omega \ge \frac 9 4\}.
\]
The equality follows from \eqref{eq1.9}. Suppose $A \notin \mathcal G$. For any sufficiently large height choose the integer satisfying $h2^h \le X < (h + 1) 2^{h + 1}$. Then there is a nonzero even vector $v = (p, q)$ with $|v| \le h2^h$ and $|A \cdot v| \le 2^{-\frac{9h}{4}}$.
Hence $0 < |q| \le X$ and $|p + xq_1 + yq_2| \lesssim_A(\log X)^{9/4} X^{-9/4}$, proving the last inclusion.
In particular, if $\jmath = 3$ and either endpoint estimate holds, then $\widehat \omega = \tfrac 9 4$.

For a finite exponent $\omega > 2$ put $\tau = \tfrac{\omega - 2}{2(\omega + 1)}$.
By a result of Das, Fishman, Simmons and Urba\'nski \cite[(3.1) and Theorem 3.10]{DFSU2024}, the planar level set $\{\widehat \omega = \omega\}$ has Hausdorff dimension
\begin{equation}\label{eq7.4}
f_{\mathrm{H}}(\tau) = \begin{cases}
\displaystyle \frac 4 3 - \frac 4 3 \sqrt{\tau - 6 \tau^3 + 4 \tau^4}
-2 \tau + \frac 8 3 \tau^2,
&\tau \le \tau_0 = \frac{3 \sqrt2 - 2}{14},\\[0.6em]
\displaystyle \frac{1 - 2 \tau}{1 + \tau},&\tau \ge \tau_0
\end{cases}
\end{equation}
and packing dimension $f_{\mathrm{P}}(\tau) = \max\{1, \frac{4 - 8 \tau}{3}\}$.
In the notation of that paper $(m, n) = (1, 2)$. We first omit the rational affine lines, which correspond to the trivially singular rows. On the remaining set the level at infinity has Hausdorff dimension zero and packing dimension one \cite{DFSU2024}. To compute either dimension of $\{\widehat \omega \ge \frac 9 4\}$ on this set we may take the supremum of the corresponding dimensions of the individual level sets, including the level at infinity, by \cite[Theorem 4.10]{DFSU2024}.

Throughout $0 < \tau \le \tau_0 < \tfrac 1 6$ we have $1 - 18 \tau^2 + 16 \tau^3 > 0$ and $-2 + \tfrac{16}{3} \tau < 0$. Thus the first expression in \eqref{eq7.4} is decreasing and the second is less than one, while $f_{\mathrm{P}}$ is nonincreasing.
The two suprema are therefore $f_{\mathrm{H}} \big(\tfrac 1 {26} \big) = 1$ and $f_{\mathrm{P}} \big(\tfrac 1 {26} \big) = \tfrac{16}{13}$, both attained at $\omega = \tfrac 9 4$.
Adding back the rational lines affects neither dimension. Letting $\omega \downarrow \tfrac 9 4$ through exact levels gives the same dimensions for the strict inequality. Integer translations and countable stability then give the assertion in the positive quadrant.

On compact boxes in the positive cone $(A_1, x, y) \mapsto A_1(1, x, y)$ is bi-Lipschitz. By Howroyd's product inequalities \cite{Howroyd} the interval factor adds one to each dimension.
By the inclusions above, $\{\jmath < 3\}$ and $\mathcal G^c$ both have Hausdorff dimension $2$ and packing dimension $\tfrac{29}{13}$.
Similarly, for $2 < j < 3$ the Hausdorff and packing dimensions of $\{\jmath = j\}$ are $1 + f_{\mathrm{H}}(\tau)$ and $1 + f_{\mathrm{P}}(\tau)$, respectively, with $\omega = \tfrac 9 {4(j - 2)}$.
For $j = 1, 2, 3$ both dimensions are equal to $j$.
Indeed, the first level set is a countable union of rays. The second consists of all directions with infinite uniform exponent apart from these rays and contains all the irrational directions in the plane $A_1 = A_2$. The third has full measure.
\end{remark}

\section*{Acknowledgments}
The author thanks Professors Thomas Schick and Ingo Witt for their supervision and support during his doctoral studies at the University of G\"ottingen. 

\medskip
\textbf{Funding:} This work was supported by the National Natural Science Foundation of China (12301145, 12561020, 12261107) and Yunnan Fundamental Research Projects (202401AU070123, 202601AT070048).

\medskip
\textbf{Data availability:} No new data were generated or analysed in this study.

\medskip
\textbf{Conflict of interest:} The author declares no conflict of interest.

\medskip
\textbf{AI Declaration:} The author used ChatGPT (OpenAI) for literature searches, preparation of the \LaTeX{} source and assistance in developing and checking parts of the proofs.
This assistance concerned the proofs of \eqref{eq3.8} and \eqref{eq3.9} in Sections \ref{Sec4} and \ref{Sec5}, respectively, and the calculation of $\jmath(A)$ by uniform Diophantine approximation in Section \ref{Sec6}.
All mathematical statements, proofs and references were independently checked by the author, who takes full responsibility for the content of the paper.

\end{document}